\documentclass[11pt,reqno,twoside]{amsart}
\usepackage{amsfonts,amsthm,amsmath,amssymb,amscd}
\usepackage{mathabx,mathrsfs,bm}
\usepackage{mathtools,graphicx,indentfirst}
\usepackage[T1]{fontenc}
\usepackage{microtype}
\usepackage{libertine}
\usepackage{enumitem,cases}
\usepackage{array}
\usepackage[hidelinks]{hyperref}
\usepackage[a4paper,left=1in,right=1in,top=.95in,bottom=.95in]{geometry}
\usepackage{fancyhdr}

\fancypagestyle{firstpage}{
\fancyhf{}

}
\allowdisplaybreaks[2]
\numberwithin{equation}{section}
\newtheorem{theorem}{Theorem}[section]
\newtheorem{proposition}[theorem]{Proposition}
\newtheorem{lemma}[theorem]{Lemma}
\newtheorem{corollary}[theorem]{Corollary}
\theoremstyle{definition}

\newtheorem{assumption}[theorem]{Assumption}
\theoremstyle{definition}
\newtheorem{remark}[theorem]{Remark}

\makeatletter
\renewenvironment{abstract}{
\global\setbox\abstractbox=\vbox\bgroup
\normalfont\small
\list{}{\labelwidth\z@
\leftmargin\z@ \rightmargin\z@
\listparindent\normalparindent \itemindent\z@
\parsep\z@ \@plus\p@
}
\item[\hskip\labelsep\bfseries Abstract.]
}{
\endlist\egroup
}
\renewcommand{\section}{\@startsection{section}{1}{\z@}
{1.1\linespacing\@plus.4\linespacing}{.5\linespacing}
{\normalfont\large\bfseries}}
\renewcommand{\subsection}{\@startsection{subsection}{2}{\z@}
{.55\linespacing\@plus.3\linespacing}{.3\linespacing}
{\normalfont\normalsize\bfseries}}
\renewcommand{\subsubsection}{\@startsection{subsubsection}{3}{\z@}
{.4\linespacing\@plus.2\linespacing}{.2\linespacing}
{\normalfont\normalsize\bfseries}}
\makeatother

\newcommand{\be}{\begin{equation}}
\newcommand{\ee}{\end{equation}}

\DeclareMathOperator{\Id}{Id}
\DeclareMathOperator{\Ric}{Ric}
\DeclareMathOperator{\Rm}{Rm}
\DeclareMathOperator{\Vol}{Vol}
\DeclareMathOperator{\grad}{grad}
\DeclareMathOperator{\arsinh}{arsinh}
\newcommand{\HH}{\mathbb{H}}
\newcommand{\vrh}{\varrho}

\DeclareMathOperator{\diag}{diag}

\newcommand{\vep}{\varepsilon}
\newcommand{\pp}{\partial}

\newcommand{\R}{\mathbb{R}}
\newcommand{\Ss}{\mathbb{S}}

\newcommand{\mone}{\mathbf{1}}

\newcommand{\mcd}{\mathcal{D}}

\newcommand{\mci}{\mathcal{I}}
\newcommand{\mck}{\mathcal{K}}
\newcommand{\mcl}{\mathcal{L}}
\newcommand{\mcp}{\mathcal{P}}
\newcommand{\mcr}{\mathcal{R}}
\newcommand{\mcs}{\mathcal{S}}
\newcommand{\mct}{\mathcal{T}}
\newcommand{\mcv}{\mathcal{V}}
\newcommand{\mcw}{\mathcal{W}}
\newcommand{\mcy}{\mathcal{Y}}

\newcommand{\mfa}{\mathfrak{a}}
\newcommand{\mfb}{\mathfrak{b}}
\newcommand{\mfF}{\mathfrak{F}}

\newcommand{\mscE}{\mathscr{E}}

\newcommand{\msA}{\mathsf{A}}
\newcommand{\msM}{\mathsf{M}}
\newcommand{\msT}{\mathsf{T}}
\newcommand{\msC}{\mathsf{C}}
\newcommand{\msc}{\mathsf{c}}
\newcommand{\msd}{\mathsf{d}}
\newcommand{\msK}{\mathsf{K}}
\newcommand{\msP}{\mathsf{P}}
\newcommand{\mce}{\mathcal{E}}

\newcommand{\msS}{\mathsf{S}}

\newcommand{\hP}{\hat{P}}

\newcommand{\hb}{\hat{b}}
\newcommand{\hv}{\hat{v}}
\newcommand{\hlambda}{\hat{\lambda}}
\newcommand{\hz}{\hat{z}}
\newcommand{\hu}{\hat{u}}
\newcommand{\hx}{\hat{x}}

\newcommand{\wtg}{\widetilde{g}}
\newcommand{\wtlambda}{\widetilde{\lambda}}
\newcommand{\wtzsmall}{\widetilde{z}}
\newcommand{\wtp}{\widetilde{P}}
\newcommand{\wtv}{\widetilde{V}}

\newcommand{\ch}{\mathrm{ch}}

\newcommand{\Hone}{\dot H^1(\R^n)}
\newcommand{\Hm}{\dot H^{-1}(\R^n)}

\title[Ancient Yamabe flows]{Soliton resolution and classification for ancient\\ Yamabe flows on the sphere}
\author{Haixia Chen}
\address[Haixia Chen]{School of Mathematics and Statistics, Central China Normal University, Wuhan 430079, P. R. China}
\email{hxchen@ccnu.edu.cn}
\email{chenhaixia157@gmail.com}

\author{Seunghyeok Kim}
\address[Seunghyeok Kim]{Department of Mathematics and Research Institute for Natural Sciences, College of Natural Sciences, Hanyang University, 222 Wangsimni-ro Seongdong-gu, Seoul 04763, Republic of Korea}
\email{shkim0401@hanyang.ac.kr}
\email{shkim0401@gmail.com}

\author{Monica Musso}
\address[Monica Musso]{Department of Mathematical Sciences, University of Bath, Bath BA2 7AY, United Kingdom}
\email{mm2683@bath.ac.uk}
\date{\today}
\hypersetup{
pdftitle={Soliton resolution and classification for ancient Yamabe flows on the sphere}, pdfsubject={Soliton resolution, asymptotic classification, and prescribed concentration}, pdfkeywords={Yamabe flow, ancient solutions, soliton resolution, Type I, Type II, prescribed concentration}
}
\usepackage{xcolor}
\begin{document}
\begin{abstract}
We study ancient Yamabe flows conformal to the round sphere $\Ss^n$, $n\ge3$, whose volume grows at most as fast as that of a shrinking round sphere along a sequence $t\to-\infty$.
As $t\to-\infty$, the rescaled Euclidean conformal factor approaches a sum of a fixed number $k$ of Aubin--Talenti bubbles in $\Hone$, with $C^1$ scales and centers.
Within this class the Type I flows are precisely the shrinking round spheres. For $k\ge2$, we obtain a lower bound on the growth of the rescaled curvature.
When the rescaled Euclidean conformal factor is radial, we determine the leading bubble scales of Type II flows up to a common dilation.
Without assuming radial symmetry, we classify the concentration dynamics of Type II flows under a separation condition on the centers of the spherical bubbles along a sequence of times tending to $-\infty$. This condition is automatic for two or three bubbles.
We fix a stereographic chart in which, as $t\to-\infty$, either all bubbles concentrate at distinct points or one bubble converges to a fixed bubble while the others concentrate at distinct points.
In both cases, we determine the concentration rates and derive balance equations for the concentration points and leading scale coefficients. Conversely, we construct a flow for every choice of data satisfying these equations.
In suitable fixed conformal coordinates, two concentration points are antipodal, three form an equilateral triangle on a great circle, and four have equal opposite chord lengths.
\end{abstract}
\maketitle
\thispagestyle{firstpage}

\section{Introduction}\label{sec:introduction}
Let $g(t)$ be a smooth \emph{ancient Yamabe flow} in the round conformal class on $\Ss^n$, $n\ge3$. Thus,
\[ \pp_tg=-R_gg\quad\text{for }t\in(-\infty,T), \]
where $R_g$ is the scalar curvature.
Let $\Rm_g$ denote the Riemann curvature tensor.
We call the flow \emph{Type I} if $(-t)\|\Rm_{g(t)}\|_{L^\infty(g(t))}$ stays bounded as $t\to-\infty$, and \emph{Type II} otherwise.
We call it \emph{rotationally symmetric} if there is a fixed axis through the origin in $\R^{n+1}$ such that $g(t)$ is invariant at every time under all elements of $O(n+1)$ fixing the axis pointwise.

Nonround compact Type I flows include King's explicit rotationally symmetric solutions \cite{King} and the families of Daskalopoulos, del Pino, King, and \v{S}e\v{s}um \cite{DDPKS1,DDPKS2}.
In the Type II regime, Daskalopoulos, del Pino, and \v{S}e\v{s}um \cite{DDPS} constructed rotationally symmetric flows with any prescribed number $k\ge2$ of concentric bubbles.
In these solutions, $\lambda_j/\lambda_{j+1}\to0$ as $t\to-\infty$ for the ordered scales $\lambda_1<\cdots<\lambda_k$. We call such a configuration a \emph{bubble tower}.

Chen, Kim, and Musso \cite[Theorem 1.1]{CKM26} constructed Type II flows concentrating at the vertices of coaxial regular polygons with prescribed distinct layer heights. With at least three concentration points, these flows are geometrically inequivalent to every rotationally symmetric ancient flow.
Here \emph{geometric equivalence} allows a fixed conformal diffeomorphism, a time translation, and parabolic rescaling.

These examples lead us to ask which concentration patterns can occur for ancient Yamabe flows on the sphere and to what extent the concentration points determine the leading scale coefficients.

For the energy-critical heat equation, Aryan proved continuous-in-time soliton resolution for radial $\dot H^1$-bounded solutions on their maximal forward interval \cite{AryanRadial}. Without radial symmetry, he proved convergence to the set of bubble configurations in a localized distance as time approaches the maximal forward existence time \cite{AryanGeneral}.
In the radial $\dot H^1$-bounded class, there is at most one bubble in dimensions $3, 4, 5$ \cite{TKimLow}. The scale dynamics have been classified in dimension $6$ \cite{JeongKimSix} and in higher dimensions \cite{KimMerle}.
For $n\ge7$, Collot, Merle, and Rapha\"el \cite{CMR} studied nonradial dynamics near a single ground state. Under sequential localization and noncollision assumptions, Kim and Merle \cite{KM2026} analyzed multi-bubble dynamics in the same dimensions.

The volume of a shrinking round sphere grows like $(-t)^{n/2}$ as $t\to-\infty$. We assume that the same upper estimate holds along a sequence of times tending to $-\infty$, namely,
\be\label{eq:sequential-volume-condition}
\liminf_{t\to-\infty}\frac{\Vol_{g(t)}(\Ss^n)}{(-t)^{\frac{n}{2}}}<\infty.
\ee

\subsection{Setting and main results}\label{subsec:euclidean-formulation}
Fix $t_{\mathrm{end}}<T$ and restrict the flow to $(-\infty,t_{\mathrm{end}}]$.
After a time translation, we may assume $t_{\mathrm{end}}<0$.
Let $g_0$ be the unit round metric on $\Ss^n$, and set $p:=(n+2)/(n-2)$ and $\msc_Y:=4(n-1)/(n-2)$.
Write $g(t)=\hv(\cdot,t)^{p-1}g_0$, where $\hv>0$ is its \emph{spherical conformal factor}.

Let $N:=(0,\ldots,0,1)$ be the north pole of $\Ss^n$ and $\pi:\Ss^n\setminus\{N\}\to\R^n$ the stereographic projection from $N$.
In stereographic coordinates $x=(x^1,\ldots,x^n)$, the round metric is $\phi^{p-1}|\mathrm dx|^2$, where $\phi(x):=(2/(1+|x|^2))^{(n-2)/2}$.
We define the \emph{Euclidean conformal factor} of $g(t)$ by $\hu:=\phi(\hv\circ\pi^{-1})$.
We call this factor \emph{radial} if it depends on $x$ only through $|x|$ at every time.
For a rotationally symmetric flow, projection from either endpoint of the axis makes $\hu$ radial, since rotations about the axis act as rotations of $\R^n$.
With $\Delta$ denoting the Euclidean Laplacian, the scalar curvature in stereographic coordinates is $-\msc_Y\hu^{-p}\Delta\hu$. Thus,
\[
(\pi^{-1})^*g=\hu^{p-1}|\mathrm dx|^2,\qquad \pp_t(\hu^p)=p(n-1)\Delta\hu.
\]
We introduce the \emph{normalized time} $\tau$ and the \emph{rescaled Euclidean conformal factor} $u$ by
\begin{equation}\label{eq:time-metric-normalization}
\tau:=-\frac{p}{p-1}\log(-t),\qquad
u(x,\tau):=[\msc_Y(-t)]^{-\frac{1}{p-1}}\hu(x,t).
\end{equation}
Let $\tau_0$ be the normalized time corresponding to $t_{\mathrm{end}}$. In these variables, $u$ solves
\begin{equation}\label{eq:flow}
\partial_\tau(u^p)=\Delta u+u^p\quad\text{in }\R^n\times(-\infty,\tau_0].
\end{equation}

On $\Ss^n\setminus\{N\}$, we define the \emph{rescaled spherical conformal factor} by
\[
v(\cdot,\tau):=\left(\frac{u(\cdot,\tau)}{\phi}\right)\circ\pi
=[\msc_Y(-t)]^{-\frac{1}{p-1}}\hv(\cdot,t).
\]

\begin{assumption}\label{ass:ancient-flow}
\leavevmode
\begin{enumerate}[label=(H\arabic*)]
\item $u>0$ solves \eqref{eq:flow}.
\item $v$ extends smoothly and positively to $\Ss^n$ on every compact time interval in $(-\infty,\tau_0]$.
\item There exists $0<\msM<\infty$ such that
\[
\liminf_{\tau\to-\infty}\int_{\R^n}u(x,\tau)^{p+1}\,\mathrm dx<\msM.
\]
\end{enumerate}
\end{assumption}

\begin{remark}\label{rem:normalized-volume}
Under (H1), condition (H2) is equivalent, via \eqref{eq:time-metric-normalization}, to smooth extension of $g(t)$ as a Riemannian metric across the stereographic pole.
The original and rescaled volumes satisfy
\be\label{eq:normalized-volume}
\int_{\R^n}u(x,\tau)^{p+1}\,\mathrm dx=\int_{\Ss^n}v^{p+1}\,\mathrm d\mathrm{vol}_{g_0}
=\frac{\Vol_{g(t)}(\Ss^n)}{[\msc_Y(-t)]^{\frac{n}{2}}}.
\ee
Hence, (H3) is independent of the stereographic pole and equivalent to \eqref{eq:sequential-volume-condition}.
\end{remark}

Let $\dot H^1=\Hone$ be the completion of $C_c^\infty(\R^n)$ under $\|f\|_{\dot H^1}=\|\nabla f\|_2$, with inner product $(f,\varphi)_{\dot H^1}=\int_{\R^n}\nabla f\cdot\nabla\varphi\,\mathrm dx$.
We denote its dual by $\dot H^{-1}$ and the duality pairing by $\langle F,\varphi\rangle$. The \emph{energy} is
\be\label{eq:energy-functional}
E(f):=\frac12\int_{\R^n}|\nabla f|^2\,\mathrm dx-\frac{1}{p+1}\int_{\R^n}|f|^{p+1}\,\mathrm dx.
\ee

For $\lambda>0$ and $z\in\R^n$, we define the \emph{Aubin--Talenti bubble} $U_{\lambda,z}$ of scale $\lambda$ and center $z$ by
\be\label{eq:bubble} \begin{aligned} &U(x):=\alpha_n(1+|x|^2)^{-\frac{n-2}{2}},\qquad \alpha_n:=[n(n-2)]^{\frac{n-2}{4}},\\ &U_{\lambda,z}(x):=\lambda^{-\frac{n-2}{2}}U\!\left(\frac{x-z}{\lambda}\right),\qquad U_\lambda:=U_{\lambda,0}.
\end{aligned} \ee
These functions satisfy $-\Delta U_{\lambda,z}=U_{\lambda,z}^p$.
For a family of bubbles with parameters $(\lambda_i,z_i)$, we write $U_i=U_{\lambda_i,z_i}$.
We denote the \emph{mass of a bubble} by $\msS_0:=\int_{\R^n}U^{p+1}\,\mathrm dx=\int_{\R^n}|\nabla U|^2\,\mathrm dx$, so $E(U)=\msS_0/n$.
Since $E(u(\tau))$ is nonincreasing, we set $E_-:=\lim_{\tau\to-\infty}E(u(\tau))\in\R\cup\{\infty\}$.

\subsubsection{Soliton resolution and Type I rigidity}
\begin{theorem}\label{thm:resolution-main}
Suppose that Assumption \ref{ass:ancient-flow} holds, and let $\msM$ be the volume bound in \textup{(H3)}.
There exist an integer $1\le k<\msM/\msS_0$, a time $\tau_*\le\tau_0$, and $C^1$ parameters $(\lambda_j,z_j):(-\infty,\tau_*]\to(0,\infty)\times\R^n$, $j=1,\dots,k$, such that
\begin{gather}
\left\|u(\tau)-\sum_{i=1}^kU_{\lambda_i(\tau),z_i(\tau)}\right\|_{\dot H^1}\to0\quad\text{as }\tau\to-\infty,\label{eq:general-resolution}\\
\left(u(\tau)-\sum_{i=1}^k U_{\lambda_i,z_i},\,\partial_{\lambda_j}U_{\lambda_j,z_j}\right)_{\dot H^1}=\left(u(\tau)-\sum_{i=1}^k U_{\lambda_i,z_i},\,\partial_{z_j^\alpha}U_{\lambda_j,z_j}\right)_{\dot H^1}=0.
\label{eq:resolution-orthogonality}
\end{gather}
The orthogonality conditions hold for every $\tau\le\tau_*$, $j=1,\dots,k$, and $\alpha=1,\dots,n$. They determine the parameters locally up to relabeling. As $\tau\to-\infty$,
\begin{gather}
\frac{\lambda_i}{\lambda_j}+\frac{\lambda_j}{\lambda_i}+\frac{|z_i-z_j|^2}{\lambda_i\lambda_j}\to\infty\quad\text{for }i\ne j,\label{eq:general-separation}\\
E_-=kE(U)=\frac{k\msS_0}{n},\qquad \|u(\tau)\|_{\dot H^1}^2\to k\msS_0,\qquad \|u(\tau)\|_{L^{p+1}(\R^n)}^{p+1}\to k\msS_0.\notag
\end{gather}
Moreover, $\|\Delta u(\tau)+u(\tau)^p\|_{\dot H^{-1}}\to0$ as $\tau\to-\infty$.
If $u$ is radial, then $z_j(\tau)=0$ for every $\tau\le\tau_*$ and $j=1,\dots,k$, and the scales can be ordered so that $\lambda_j/\lambda_{j+1}\to0$ as $\tau\to-\infty$ for $j=1,\dots,k-1$.
\end{theorem}

\begin{theorem}\label{thm:type-I-main}
Suppose that Assumption \ref{ass:ancient-flow} holds, and let $k$ be the number of bubbles in Theorem \ref{thm:resolution-main}.
The ancient flow $g(t)$ is of Type I if and only if $k=1$.
In this case, there exist fixed parameters $\lambda>0$, $z\in\R^n$, and an extinction time $t_{\mathrm{ext}}>t_{\mathrm{end}}$ such that
\[ u(x,\tau)=\bigl(1+t_{\mathrm{ext}}e^{\frac{(p-1)\tau}{p}}\bigr)^{\frac{1}{p-1}}U_{\lambda,z}(x).
\]

If $k\ge2$, then $(-t)\|\Rm_{g(t)}\|_{L^\infty(g(t))}\to\infty$ as $t\to-\infty$.
\end{theorem}

\begin{remark}
Suppose that (H1) and (H2) hold and $\liminf_{\tau\to-\infty}\int_{\R^n}u(x,\tau)^{p+1}\,\mathrm dx<2\msS_0$.
Taking $\msM=2\msS_0$ in (H3), we conclude from Theorems \ref{thm:resolution-main} and \ref{thm:type-I-main} that $k=1$ and the flow is round.
Every nonround compact Type I flow in the round conformal class, including those in \cite{King,DDPKS1,DDPKS2}, must violate \eqref{eq:sequential-volume-condition}. Thus $\Vol_{g(t)}(\Ss^n)/(-t)^{n/2}\to\infty$ as $t\to-\infty$.
\end{remark}

\subsubsection{Type II classification}
Set
\be\label{eq:dynamic-constants} \kappa:=\frac{(n+1)\alpha_n}{p\msS_0}\int_{\R^n}U^p,
\ee
and, for $1\le j\le k$,
\be\label{eq:Gamma-explicit} \Gamma_j:=\left(\frac{(k-j)!}{(j-1)!}\right)^{\frac{2}{n-2}}(2\kappa)^{\frac{2j-k-1}{n-2}}.
\ee
These constants satisfy $\prod_j\Gamma_j=1$.
We distinguish the \emph{projected parameters} $(\wtlambda_i,\wtzsmall_i)$ determined by \eqref{eq:resolution-orthogonality} from the \emph{modulated parameters} $(\lambda_i,z_i)$ determined by \eqref{sp-nonlinear-orth}. In the statements below, $(\lambda_i,z_i)$ may denote either choice.

\begin{theorem}\label{thm:radial-main}
Suppose that Assumption \ref{ass:ancient-flow} holds and that $u$ is radial. Let $k\ge2$ be the number of bubbles in Theorem \ref{thm:resolution-main}.
For the ordered scales $\lambda_1<\cdots<\lambda_k$, there is a common constant $L>0$ for both choices of parameters such that, for every $0<\nu<\min\{1,2/(n-2)\}$, as $\tau\to-\infty$,
\be\label{eq:lambda-main} \lambda_j(\tau)=L\Gamma_j|\tau|^{\frac{2j-k-1}{n-2}}\bigl(1+O(|\tau|^{-\nu})\bigr)\quad\text{for }j=1,\dots,k, \ee
\[
L=\lim_{\tau\to-\infty}\left(\prod_{j=1}^k\lambda_j(\tau)\right)^{1/k},\qquad
\left\|u(\tau)-\sum_{j=1}^k U_{L\Gamma_j|\tau|^{\frac{2j-k-1}{n-2}}}\right\|_{\dot H^1}=O(|\tau|^{-\nu}).
\]
In particular,
\[
\left(\frac{\lambda_j(\tau)}{\lambda_{j+1}(\tau)}\right)^{\frac{n-2}{2}}=\frac{j(k-j)}{2\kappa |\tau|}\bigl(1+O(|\tau|^{-\nu})\bigr)\quad\text{for }j=1,\dots,k-1.
\]
\end{theorem}

\begin{remark}
The scales satisfy $\lambda_j(\tau)\lambda_{k+1-j}(\tau)\to L^2$ as $\tau\to-\infty$ for every $j=1,\dots,k$. The fixed dilation $u(x,\tau)\mapsto L^{(n-2)/2}u(Lx,\tau)$ normalizes $L$ to one.
In the normalization of \cite[(1.14) and Section 7]{DDPS}, the towers are \emph{Kelvin-symmetric} about the unit sphere, meaning that $u(x,\tau)=|x|^{2-n}u(x/|x|^2,\tau)$ for $x\ne0$.
The Kelvin transform sends $U_\lambda$ to $U_{1/\lambda}$, so the paired scales in their decomposition satisfy $\lambda_j\lambda_{k+1-j}\equiv1$ for $j=1,\dots,k$.
Fixed dilations realize every $L>0$.

Under \eqref{eq:sequential-volume-condition}, a fixed M\"obius pullback preserves volume and hence $k$ by Theorem \ref{thm:resolution-main}.
If $k\ge2$ and the pullback is rotationally symmetric, \eqref{eq:lambda-main} holds after projection from either pole of its axis.
\end{remark}

We define the \emph{spherical bubble} $V_{\lambda,z}$ as the smooth extension to $\Ss^n$ of
\[
V_{\lambda,z}(\omega):=\left(\frac{U_{\lambda,z}}{\phi}\right)(\pi(\omega))\quad\text{for }\omega\in\Ss^n\setminus\{N\}.
\]
Set $\wtv_i(\cdot,\tau):=V_{\wtlambda_i(\tau),\wtzsmall_i(\tau)}$.
The bubble $V_{1,0}$ is constant, with value $\msK_n:=\alpha_n/2^{(n-2)/2}$.
When $\wtv_i(\cdot,\tau)$ is nonconstant, we call its unique maximum point $\wtp_i(\tau)\in\Ss^n$ the \emph{center of the spherical bubble}.
We call $P_i$ a \emph{concentration point} of the $i$th bubble if $\wtp_i(\tau)\to P_i$ and $\|\wtv_i(\cdot,\tau)\|_{L^\infty(\Ss^n)}\to\infty$ as $\tau\to-\infty$.
Let $d_{g_0}$ denote the round distance.
We say that the centers are \emph{separated along a sequence} if there exist times $\tau_\ell\to-\infty$ and constants $\msK_\sharp>\msK_n$ and $\msd_\sharp>0$ such that, for every $\ell$,
\be\label{eq:SC}  d_{g_0}\bigl(\wtp_i(\tau_\ell),\wtp_j(\tau_\ell)\bigr)\ge \msd_\sharp\ \text{if }i\ne j\text{ and }\min\bigl\{\|\wtv_i(\tau_\ell)\|_\infty,\|\wtv_j(\tau_\ell)\|_\infty\bigr\}\ge \msK_\sharp.
\ee

\begin{theorem}\label{thm:separated-main}
Suppose that Assumption \ref{ass:ancient-flow} holds, and let $k\ge2$ be the number of bubbles in Theorem \ref{thm:resolution-main}.
If $k\ge4$, we also assume that the centers are separated along a sequence as in \eqref{eq:SC}.
There is a fixed stereographic chart in which, after a single relabeling, exactly one of the following alternatives holds as $\tau\to-\infty$. We write $u$ for the rescaled factor in this chart.
\begin{enumerate}[label=\textup{(\roman*)}]
\item There exist distinct points $p_1,\ldots,p_k\in\R^n$, constants $L_1,\ldots,L_k>0$, and $\nu>0$ such that, for $i=1,\dots,k$,
\begin{align} &\lambda_i=L_i |\tau|^{-\frac{1}{n-2}}(1+O(|\tau|^{-\nu})),\label{eq:main-scale}\\ &z_i=p_i+O(|\tau|^{-\frac{1}{n-2}-\nu}),\\ &\left\|u(\tau)-\sum_{i=1}^kU_{L_i |\tau|^{-\frac{1}{n-2}},p_i}\right\|_{\dot H^1}=O(|\tau|^{-\nu}).\label{eq:fixed-resolution} \end{align}
The leading scale coefficients satisfy
\be\label{eq:balance} L_i^{\frac{n-2}{2}}\sum_{j\ne i}\frac{L_j^{\frac{n-2}{2}}}{|p_i-p_j|^{n-2}}=\frac1{2\kappa}\quad\text{for }i=1,\dots,k.
\ee
For each fixed configuration of $k\ge3$ distinct points, this system has a unique positive solution, whereas for $k=2$, it is equivalent to
\be\label{eq:two-product} L_1L_2=|p_1-p_2|^2(2\kappa)^{-\frac{2}{n-2}}.
\ee
\item One bubble stays at finite scale. We call it the \emph{background bubble} and index it by $0$. The remaining $m=k-1\ge2$ bubbles concentrate.
There exist $\lambda_*>0$, $z_*\in\R^n$, distinct points $p_1,\ldots,p_m\in\R^n$, and constants $L_1,\ldots,L_m,\nu>0$ such that
\begin{gather}
\lambda_0=\lambda_*+O(|\tau|^{-\nu}),\qquad z_0=z_*+O(|\tau|^{-\nu}),\label{eq:background-limit}\\
\lambda_i=L_i|\tau|^{-\frac{2}{n-2}}\bigl(1+O(|\tau|^{-\nu})\bigr),\qquad
z_i=p_i+O\bigl(|\tau|^{-\frac{2}{n-2}-\nu}\bigr)\quad\text{for }i=1,\dots,m,\label{eq:background-scales}\\
\left\|u(\tau)-U_{\lambda_*,z_*}-\sum_{i=1}^m U_{L_i|\tau|^{-\frac{2}{n-2}},p_i}\right\|_{\dot H^1}=O(|\tau|^{-\nu}).\label{eq:background-resolution}
\end{gather}
The scale coefficients in this chart are
\begin{equation}\label{eq:background-widths}
L_i=\kappa^{-\frac{2}{n-2}}\frac{\lambda_*^2+|p_i-z_*|^2}{\lambda_*}\quad\text{for }i=1,\dots,m.
\end{equation}
After translating and dilating so that $U_{\lambda_*,z_*}$ becomes $U_{1,0}$, the $m$ concentration points on $\Ss^n$ sum to zero in $\R^{n+1}$. In the fixed chart, this condition takes the form
\begin{equation}\label{eq:background-balance}
\sum_{i=1}^m\frac{p_i-z_*}{\lambda_*^2+|p_i-z_*|^2}=0,\qquad
\sum_{i=1}^m\frac{|p_i-z_*|^2-\lambda_*^2}{\lambda_*^2+|p_i-z_*|^2}=0.
\end{equation}
For $m\ge3$ distinct points, these equations have a unique solution $(\lambda_*,z_*)$.
For $m=2$, the solutions form a hyperbolic geodesic.
The background parameters of each flow converge to a single point on this geodesic as $\tau\to-\infty$,
\begin{equation}\label{eq:background-geodesic}
\lambda_*=\frac{|p_1-p_2|}{2\cosh\sigma_*},\qquad
z_*=\frac{p_1+p_2}{2}-\frac{p_2-p_1}{2}\tanh\sigma_*\quad\text{for }\sigma_*\in\R.
\end{equation}
\end{enumerate}
\end{theorem}

\begin{remark}\label{rem:sequential-separation}
Condition \eqref{eq:SC} is independent of the stereographic pole. At each selected time it concerns only bubbles with maximum at least $\msK_\sharp$. A radial tower with $k\ge4$ has at least two bubbles concentrating at each pole and violates \eqref{eq:SC} even after a fixed conformal change.
For $k=2,3$, the separation in \eqref{eq:SC} holds for all sufficiently negative times by Lemmas \ref{lem:two-profile-separation} and \ref{lem:three-profile-separation}. Thus, under \textup{(H1)} and \textup{(H2)}, the condition $E_-<4E(U)$ suffices to classify the leading profiles without any separation assumption, by Lemma \ref{lem:dissipation} and Theorems \ref{thm:resolution-main}, \ref{thm:type-I-main} and \ref{thm:separated-main}.

For $k=2$ only \textup{(i)} occurs. For fixed $p_1,p_2$, the ratio $L_1/L_2$ determines the limiting hyperbolic midpoint (Corollary \ref{geo-two-points}).
For $k=3$, the leading data in each alternative are unique up to a fixed conformal change of coordinates (Appendix \ref{sec:classification-appendix}). The normalized concentration points form an equilateral triangle on a great circle in \textup{(i)} and are antipodal in \textup{(ii)}, where the limiting background bubble is constant. Corollary \ref{cor:three-energy} distinguishes the two alternatives by their energy asymptotics.
Four concentration points normalized by \eqref{eq:background-balance} have equal opposite chord lengths (Corollary \ref{geo-four-points}).

In the chart obtained in Theorem \ref{thm:separated-main}, as $\tau\to-\infty$ we have $u(\tau)\rightharpoonup0$ in $\dot H^1$ in \textup{(i)} and $u(\tau)\rightharpoonup U_{\lambda_*,z_*}$ in $\dot H^1$ in \textup{(ii)}. The point $z_*$ may coincide with a concentration point $p_i$.
\end{remark}

\subsubsection{Existence for prescribed concentration points}

\begin{theorem}\label{thm:existence}
Let $n\ge3$.
For each choice of data in either of the following cases, there exist $\tau_*<0$, $\nu>0$, and a function $u$ satisfying Assumption \ref{ass:ancient-flow} on $(-\infty,\tau_*]$ with the stated asymptotics as $\tau\to-\infty$.
\begin{enumerate}[label=\textup{(\roman*)}]
\item
Let $k\ge2$ be an integer, let $p_1,\ldots,p_k\in\R^n$ be distinct, and let $(L_1,\ldots,L_k)$ be any positive solution of \eqref{eq:balance}.
The bubble parameters $(\lambda_i,z_i)_{i=1}^k$ satisfy \eqref{eq:main-scale}--\eqref{eq:fixed-resolution} with these prescribed points and coefficients.
\item
Let $m\ge2$ be an integer, and let $p_1,\ldots,p_m\in\R^n$ be distinct.
Choose any solution $(\lambda_*,z_*)\in(0,\infty)\times\R^n$ of \eqref{eq:background-balance} and define $L_i$ by \eqref{eq:background-widths}.
The bubble parameters $(\lambda_i,z_i)_{i=0}^m$ satisfy \eqref{eq:background-limit}--\eqref{eq:background-resolution} with these prescribed data.
\end{enumerate}
\end{theorem}

\begin{remark}\label{rem:existence-geometry}
Both constructions yield Type II flows whose projected spherical bubbles satisfy \eqref{eq:SC}.
Theorem \ref{thm:existence} also holds for prescribed distinct points of $\Ss^n$, after choosing a stereographic pole outside that set.
For two points, fixed M\"obius transforms of the towers in \cite[Theorem 1.2]{DDPS} realize all the data. The two-bubble tower yields \textup{(i)} and the three-bubble tower yields \textup{(ii)}. Dilations in coordinates sending the points to $0$ and $\infty$ vary the ratio $L_1/L_2$ in \textup{(i)} or the parameter $\sigma_*$ in \textup{(ii)}. In the original round coordinates a rotationally symmetric realization exists precisely for antipodal points.

As $\tau\to-\infty$, $v^{p+1}\,\mathrm d\mathrm{vol}_{g_0}$ converges weakly to a measure with an atom of mass $\msS_0$ at each prescribed point and no other atoms.
Indeed, \eqref{eq:fixed-resolution} and \eqref{eq:background-resolution} imply convergence of the errors in $L^{p+1}$ by Sobolev embedding. The mixed terms have total mass bounded by $C\sum_{i\ne j}\int U_i^pU_j=o(1)$ by \eqref{eq:pair-inner-product}.
Rescaling each concentrating bubble yields its point mass, while the background contributes the smooth density $V_{\lambda_*,z_*}^{p+1}$ in \textup{(ii)}.
Geometric equivalence preserves the number of atoms. A finite set invariant under rotations about a fixed axis is contained in its two poles, so three or more concentration points preclude geometric equivalence to a rotationally symmetric flow.

For the same $m\ge3$ concentration points, we have $k=m$ in \textup{(i)} and $k=m+1$ in \textup{(ii)}. The two vectors of leading scale coefficients are proportional for $m=3,4$ but need not be for $m=5$. Corollary \ref{geo-many-points} characterizes proportionality in terms of the chord lengths and bounds the geometric mean of the coefficient ratios. Equality holds precisely when the normalized points form a regular $(m-1)$-simplex, which is possible for $3\le m\le n+2$.
\end{remark}

\subsection{Outline of the proofs}\label{subsec:proof-outline}
The volume bound implies $E_-<\infty$. For $F=\Delta u+u^p$ and $D=-\frac{\mathrm d}{\mathrm d\tau}E(u)$,
\[
\frac12\frac{\mathrm d}{\mathrm d\tau}\|F\|_{\dot H^{-1}}^2=\|F\|_{\dot H^{-1}}^2-D,
\qquad
\|F(\tau)\|_{\dot H^{-1}}^2\le C\int_{\tau-1}^\tau D(\tau')\,\mathrm d\tau'\to0\quad\text{as }\tau\to-\infty.
\]
Thus $(u(\tau_\ell))$ is a Palais--Smale sequence for every $\tau_\ell\to-\infty$. In Struwe's decomposition \cite{Struwe,DengSunWei}, the identity $kE(U)=E_-$ fixes the number of bubbles.
The locally unique $C^1$ parameters determined by \eqref{eq:resolution-orthogonality} agree on overlaps after relabeling.

For $k=1$, the Yamabe quotient tends to its minimum as $t\to-\infty$. Monotonicity forces equality at all times, so the flow is round. For $k\ge2$, we normalize one spherical bubble to a constant at each time. Concentration of the others forces $\|\nabla_{g_0}(v^{-2/(n-2)})\|_\infty\to\infty$. At a maximum of the gradient norm, the Schouten tensor formula implies curvature blow-up for the rescaled metric.

Write $u=W+\psi$, where $W=\sum_i(1+b_i)U_i$. Since the time derivative acts on $u^p$, we impose orthogonality of $u^p-W^p$ to the bubbles and their parameter derivatives. This avoids estimating $\partial_\tau\psi$.
Testing $E'(u)$ against $\psi-\sum_i b_iU_i$ cancels the mixed terms in the second variation. The resulting quadratic form controls $\|\psi\|_{\dot H^1}^2+|\bm b|^2$.
A forward estimate for $E(u)-E(\sum_i U_i)$ bounds $\|\psi\|_{\dot H^1}$ in terms of $|\bm b|$ and the interactions
\[
q_{ij}=\left(\frac{\lambda_i\lambda_j}{\lambda_i^2+\lambda_j^2+|z_i-z_j|^2}\right)^{\frac{n-2}{2}},
\qquad \mci_i=\sum_{j\ne i}q_{ij},\qquad \mci=\sum_{i<j}q_{ij}.
\]
Adding a fixed multiple of $\mci_i$ to $b_i$ cancels the leading forcing in its equation. A backward estimate then shows that the corrected amplitudes are $O(\mci^{1+\delta})$ for some $\delta>0$.

The modulated scales and centers evolve to leading order along the hyperbolic gradient of the total interaction $\mci$. For $\lambda_1\le\cdots\le\lambda_k$, weighting $\lambda_i\partial_{\lambda_i}\mci$ by $k-i$ prevents cancellation. This yields $|\grad\mci|\simeq\mci$ and hence $\dot{\mci}\simeq\mci^2$, so $\mci\simeq|\tau|^{-1}$.

In a radial tower the rescaled ratios $\kappa|\tau|(\lambda_j/\lambda_{j+1})^{(n-2)/2}$ converge to $j(k-j)/2$ as $\tau\to-\infty$ by comparison at the largest and smallest relative errors.
Summing the logarithmic scale equations cancels the leading terms. The mean logarithmic scale thus has an integrable derivative, and its limit fixes the common dilation.

For two bubbles, the leading terms cancel in the velocity of their hyperbolic midpoint. The remaining velocity is integrable, so the midpoint converges.

For three bubbles, the distance equations imply $\mci_i\simeq|\tau|^{-1}$ for each $i$.
Suppose two bubbles concentrate at the same point along a sequence. Taking this point as the stereographic pole, we use a maximum estimate uniform under dilations to obtain $\lambda_i\to\infty$ and $|z_i|=o(\lambda_i)$ for $i=1,2$ along this sequence.
Thus $\lambda_1\lambda_2\ge c q_{12}^{-2/(n-2)}\ge c|\tau|^{2/(n-2)}$. Summing the logarithmic scale equations bounds $\lambda_1\lambda_2\lambda_3$ from above. Hence $\mci_3=q_{13}+q_{23}=o(|\tau|^{-1})$, a contradiction.

The total interaction $\mci\simeq|\tau|^{-1}$ is not integrable at $-\infty$. The speed of each concentrating center $\varsigma_i$, however, gains a factor of the spherical scale $\Lambda_i$. We pass to a subsequence in \eqref{eq:SC} along which all spherical scales converge. At most one limit is positive since $q_{ij}\to0$ for $i\ne j$.

If $\Lambda_0(\tau_\ell)$ has a positive limit, the repeated returns of bubble $0$ to finite scale ensure that $\Lambda_0\ge\Lambda_i$ whenever $\varsigma_0$ is close to $\varsigma_i$. This ordering and the separation of the concentrating centers fix the sign of the interactions in the scale equation. For each $i$ with $\Lambda_i(\tau_\ell)\to0$, integrating backward yields
\[
\int_{-\infty}^{\tau_\ell}|\partial_\tau\varsigma_i|_{g_0}\,\mathrm d\tau
\le C\Lambda_i(\tau_\ell)\to0\quad\text{as }\ell\to\infty.
\]
Thus the centers remain separated at all earlier times and converge to distinct points.

The two rates in Theorem \ref{thm:separated-main} arise from different interactions. With the stereographic pole away from the concentration points,
\[
\textup{(i)}\quad q_{ij}\simeq(\lambda_i\lambda_j)^{\frac{n-2}{2}},
\qquad
\textup{(ii)}\quad q_{0i}\simeq\lambda_i^{\frac{n-2}{2}}.
\]
The second estimate holds whenever the background parameters lie in a fixed compact subset of $\HH^{n+1}$. Initially we know this only along the selected sequence.

In both cases the rescaled potential decreases up to an integrable error without any compactness assumption. The interaction estimates then yield a convergent subsequence. For $k=2$, midpoint convergence also controls the scale ratio. Local convergence of the gradients and finite total dissipation imply that the limit solves the critical point equations of the limiting potential, namely the balance equations in Theorem~\ref{thm:separated-main}.

At each critical point, the kernel of the Hessian is the tangent space to the critical set. The Morse--Bott gradient inequality thus controls the length of the trajectory near the limit and ensures convergence to a single point even when the critical set has positive dimension.

Kim and Merle \cite[Section 1.3, item 2]{KimMerle} proposed combining classification estimates with shooting for the radial energy-critical heat equation. On each finite time interval, we choose the initial corrected amplitudes and the unstable geometric parameters by shooting.
If all trajectories exited early, the first exit map would retract a product of closed balls onto its boundary, contradicting Brouwer's no-retraction theorem.
A Green kernel estimate on the sphere bounds the conformal factor uniformly on compact time intervals as the initial time tends to $-\infty$. Parabolic compactness yields the desired ancient flow.

\subsection{Notation}\label{subsec:notation}
On $\R^n$, we use Lebesgue measure $\mathrm dx$ and the Laplacian $\Delta=\sum_{\alpha=1}^n\pp_{x^\alpha}^2$.
On $\Ss^n$, we use the round metric $g_0$ and its volume measure unless we specify another metric.
For $1\le q\le\infty$, we write $\|f\|_q$ for the $L^q$ norm of $f$ with respect to the corresponding measure.

In estimates, $c,C>0$ denote generic constants independent of time that may change from line to line. Arguments or subscripts indicate dependence on parameters, as in $C(n,k)>0$ or $C_\delta>0$.
For nonnegative $f, h$, we write $f\simeq h$ if $ch\le f\le Ch$.
The notation $f\propto  h$ means that $f=C h$ for some constant $C>0$.
A dot denotes differentiation with respect to $\tau$.

\section{Soliton resolution and Type I rigidity}
\label{sec:resolution-proof}

\subsection{Energy dissipation and the Palais--Smale estimate}\label{sec:dissipation}
For a time slice $g=g(t)$, we define the \emph{Yamabe quotient} by
\be\label{eq:yamabe-quotient-definition}
\mcy(g)=\frac{\int_{\Ss^n}R_g\,\mathrm d\mathrm{vol}_g}{\Vol_g(\Ss^n)^{\frac{n-2}{n}}}=\msc_Y\frac{\|\nabla u(\tau)\|_2^2}{\|u(\tau)\|_{p+1}^2}.
\ee
Under (H1) and (H2), the \emph{energy dissipation rate} is
\be\label{eq:energy-identity}
D(\tau):=p\int_{\R^n}u^{p-1}u_\tau^2\,\mathrm dx.
\ee

\begin{lemma}[Energy and normalized volume]\label{lem:dissipation}
Under \textup{(H1)} and \textup{(H2)}, $u\in C^1_{\mathrm{loc}}((-\infty,\tau_0];\dot H^1)$ and
\be\label{eq:energy-dissipation-identity}
\frac{\mathrm d}{\mathrm d\tau}E(u(\tau))=-D(\tau),\qquad
\int_{-\infty}^{\tau_0}D(\tau)\,\mathrm d\tau=E_--E(u(\tau_0)).
\ee
Condition \textup{(H3)} holds for some finite $\msM$ if and only if $E_-<\infty$. In this case,
\be\label{eq:finite-dissipation}
\lim_{\tau\to-\infty}\|\nabla u(\tau)\|_2^2
=\lim_{\tau\to-\infty}\|u(\tau)\|_{p+1}^{p+1}=nE_-\ge\msS_0.
\ee
\end{lemma}

\begin{proof}
For $u=\phi(v\circ\pi^{-1})$, stereographic projection yields
\be\label{eq:stereographic-isometry}
\int_{\R^n}|\nabla u|^2
=\int_{\Ss^n}\left(|\nabla_{g_0}v|^2+\frac{n(n-2)}4v^2\right)\,\mathrm d\mathrm{vol}_{g_0},
\qquad (\pi^{-1})^*\mathrm d\mathrm{vol}_{g_0}=\phi^{p+1}\,\mathrm dx.
\ee
By (H2), the first identity applied to time differences and derivatives proves the asserted regularity.
Since $\langle E'(u),u_\tau\rangle=-\langle\pp_\tau(u^p),u_\tau\rangle=-D$ by \eqref{eq:flow} and \eqref{eq:energy-identity}, integration yields \eqref{eq:energy-dissipation-identity} even when $E_-=\infty$.

Let $\overline R(t)$ be the mean of $R_{g(t)}$ with respect to the volume measure of $g(t)$.
Along the Yamabe flow,
\begin{align}
\frac{\mathrm d}{\mathrm dt}\Vol_{g(t)}(\Ss^n)^{\frac2n}=-\mcy(g),\quad
\frac{\mathrm d}{\mathrm dt}\mcy(g)=-\frac{n-2}{2}\Vol_{g(t)}(\Ss^n)^{-\frac{n-2}{n}}
\int_{\Ss^n}(R_g-\overline R)^2\,\mathrm d\mathrm{vol}_g.\label{eq:Yamabe-variance}
\end{align}
Since $\mcy(g(t))$ is positive and nonincreasing, its backward limit $\mcy_-$ exists in $(0,\infty]$.
By \eqref{eq:normalized-volume} and \eqref{eq:Yamabe-variance}, as $t\to-\infty$ (equivalently, $\tau\to-\infty$),
\[
\msc_Y\|u(\tau)\|_{p+1}^{p-1}
=\frac{\Vol_{g(t_{\mathrm{end}})}(\Ss^n)^{2/n}}{-t}
+\frac1{-t}\int_t^{t_{\mathrm{end}}}\mcy(g(t'))\,\mathrm dt'
\to\mcy_-.
\]
Thus (H3) is equivalent to $\mcy_-<\infty$. The integral term is at most $\mcy(g(t))$ since $t_{\mathrm{end}}<0$, so by \eqref{eq:yamabe-quotient-definition}
\[
\frac{\|\nabla u(\tau)\|_2^2}{\|u(\tau)\|_{p+1}^{p+1}}
=\frac{\mcy(g(t))}{\msc_Y\|u(\tau)\|_{p+1}^{p-1}}\ge1-o(1).
\]
If $\mcy_-=\infty$, this implies $E(u(\tau))\to\infty$ as $\tau\to-\infty$ since $1/2-1/(p+1)=1/n$.
Otherwise the ratio tends to one as $\tau\to-\infty$, and both limits in \eqref{eq:finite-dissipation} equal $(\mcy_-/\msc_Y)^{n/2}=nE_-$.
The lower bound follows from the sharp Sobolev inequality $\mcy(g)\ge\msc_Y\msS_0^{2/n}$ of Aubin \cite[Theorem 7]{AubinSobolev} and Talenti \cite[(1)]{Talenti}.
\end{proof}

\begin{proposition}[Palais--Smale estimate]
\label{prop:alltime-PS}
Suppose that Assumption \ref{ass:ancient-flow} holds.
There exists $C_{\msM}>0$, depending only on $n$ and the bound $\msM$ in (H3), such that for all sufficiently negative $\tau$,
\begin{equation}\label{eq:PS-rate}
\|\Delta u(\tau)+u(\tau)^p\|_{\dot H^{-1}}
\le C_{\msM}\sqrt{\int_{\tau-1}^{\tau}D(\tau')\,\mathrm{d}\tau'}
\to0\quad\text{as }\tau\to-\infty.
\end{equation}
\end{proposition}
\begin{proof}
Set $F=\Delta u+u^p=\partial_\tau(u^p)$.
By Lemma \ref{lem:dissipation} and Sobolev embedding, $u^p$ is locally $C^1$ in $L^{(p+1)/p}$.
Thus $F_\tau=\Delta u_\tau+F$ in $\dot H^{-1}$. Since $\langle F,u_\tau\rangle=D$, we have
\[
\frac12\frac{\mathrm d}{\mathrm d\tau}\|F\|_{\dot H^{-1}}^2
=\langle F_\tau,(-\Delta)^{-1}F\rangle
=\|F\|_{\dot H^{-1}}^2-D.
\]
In particular, $e^{-2\tau}\|F(\tau)\|_{\dot H^{-1}}^2$ is nonincreasing.
For any $\varphi\in\dot H^1$, Cauchy--Schwarz and H\"older's inequality give
\be\label{eq:residual-test}
|\langle F,\varphi\rangle|
\le\sqrt{pD}\,\|u^{(p-1)/2}\varphi\|_2
\le\sqrt{pD}\,\|u\|_{p+1}^{(p-1)/2}\|\varphi\|_{p+1}.
\ee
By (H3) and \eqref{eq:finite-dissipation}, $\|u\|_{p+1}^{p+1}<\msM$ for all sufficiently negative $\tau$.
Hence for every $\tau'\in[\tau-1,\tau]$,
\[
\|F(\tau)\|_{\dot H^{-1}}^2\le e^2\|F(\tau')\|_{\dot H^{-1}}^2\le C_{\msM}D(\tau').
\]
Integration in $\tau'$ and \eqref{eq:energy-dissipation-identity} prove \eqref{eq:PS-rate}.
\end{proof}

\subsection{Energy quantization and continuous choice of bubble parameters}\label{sec:static-compactness}
We write $\bm\Theta_i:=(\lambda_i,z_i)$ for the parameters of bubble $i$.
We use the upper half-space model $\HH^{n+1}:=(0,\infty)\times\R^n$ with metric $g_{\HH}:=\lambda^{-2}\bigl((\mathrm d\lambda)^2+|\mathrm dz|^2\bigr)$ and associated distance $d_{\HH}$.
For $i\ne j$, set
\begin{gather}
q_{ij}:=\left(\frac{\lambda_i\lambda_j}{\lambda_i^2+\lambda_j^2+|z_i-z_j|^2}\right)^{\frac{n-2}{2}}=\bigl(2\cosh d_{\HH}(\bm\Theta_i,\bm\Theta_j)\bigr)^{-\frac{n-2}{2}},\label{eq:pair-interaction-definition}\\
\mci_i:=\sum_{j\ne i}q_{ij},\qquad \mci:=\sum_{i<j}q_{ij},\qquad \sum_i\mci_i=2\mci.\label{eq:total-interaction-definition}
\end{gather}
Empty sums are zero. We use the interaction estimate of Figalli and Glaudo \cite[Proposition B.2]{FigalliGlaudo} in the form of \cite[Lemma A.3]{DengSunWei}, with exponents $p,1$ and inverse scales $1/\lambda_i$,
\be\label{eq:pair-inner-product}
(U_i,U_j)_{\dot H^1}=\int_{\R^n}U_i^p U_j\simeq q_{ij}\quad(i\ne j).
\ee

Write $Z_{\lambda,z}:=\lambda\pp_\lambda U_{\lambda,z}$ and $Z:=Z_{1,0}=-(n-2)U/2-x\cdot\nabla U$.
The tangent vectors at $U_i$ corresponding to the normalized scale and center derivatives are
\[
Z_i:=Z_{\lambda_i,z_i},\qquad X_{i,\alpha}:=\lambda_i\pp_{z_i^\alpha}U_i,\qquad 1\le\alpha\le n.
\]

\begin{lemma}[Orthogonal choice of scales and centers]
\label{lem:general-projection}
For each positive integer $k$, there exist constants $\varepsilon,C>0$ depending only on $n,k$ with the following property.
Let $u\in\dot H^1$. Suppose that the reference parameters $(\lambda_j^0,z_j^0)$, with bubbles $U_j^0$ and total interaction $\mci^0$, satisfy
\[
\mci^0+\Big\|u-\sum_j U_j^0\Big\|_{\dot H^1}<\varepsilon.
\]
There are parameters $(\lambda_j,z_j)_{j=1}^k$ depending $C^1$ on $u$ such that
\begin{equation}\label{eq:general-hilbert-orthogonality}
\left(u-\sum_{i=1}^k U_i,Z_j\right)_{\dot H^1}
=\left(u-\sum_{i=1}^k U_i,X_{j,\alpha}\right)_{\dot H^1}=0
\end{equation}
for $j=1,\dots,k$ and $\alpha=1,\dots,n$. They satisfy
\begin{equation}\label{eq:general-projection-estimate}
\sum_j\left(\left|\log\frac{\lambda_j}{\lambda_j^0}\right|+\frac{|z_j-z_j^0|}{\lambda_j^0}\right)
+\Big\|u-\sum_j U_j\Big\|_{\dot H^1}
\le C\Big\|u-\sum_j U_j^0\Big\|_{\dot H^1}.
\end{equation}
The solution is unique in the neighborhood where the first sum in \eqref{eq:general-projection-estimate} is smaller than a fixed positive constant depending only on $n,k$.
\end{lemma}

\begin{proof}
Write $\lambda_j=\lambda_j^0e^{\sigma_j}$ and $z_j=z_j^0+\lambda_j^0\bm{\eta}_j$.
At $(u,\bm\sigma,\bm\eta)=(\sum_j U_j^0,0,0)$, the parameter Jacobian in \eqref{eq:general-hilbert-orthogonality} is the negative of the $\dot H^1$ Gram matrix of the tangent vectors.
For $Y_i\in\{Z_i,X_{i,1},\ldots,X_{i,n}\}$ we have $(Y_i,Y_j)_{\dot H^1}=p\int U_i^{p-1}Y_iY_j$ by the linearized equation.
By \cite[Lemma A.5]{DengSunWei}, whose normalized derivatives agree with ours up to signs, the diagonal blocks of the Gram matrix are uniformly positive definite and the off-diagonal blocks are $O(q_{ij})$.
Thus its inverse is uniformly bounded for small $\mci^0$.
On a fixed ball about $(\bm\sigma,\bm\eta)=0$, the first two parameter derivatives of the bubbles and tangent vectors are uniformly bounded in $\dot H^1$.
The implicit function theorem therefore provides a unique $C^1$ solution on a ball whose radius depends only on $n,k$. Its Lipschitz bound and the triangle inequality imply \eqref{eq:general-projection-estimate}.
\end{proof}

\begin{proof}[Proof of Theorem \ref{thm:resolution-main}]
Fix any sequence $\tau_\ell\to-\infty$ as $\ell\to\infty$. By Lemma \ref{lem:dissipation} and \eqref{eq:PS-rate},
\[
\|\nabla u(\tau_\ell)\|_2^2\to nE_-\in[\msS_0,\msM),\qquad
E'(u(\tau_\ell))\to0\quad\text{in }\dot H^{-1}.
\]
After passing to a subsequence, the squared norms lie in a fixed interval $[(k-1/2)\msS_0,(k+1/2)\msS_0]$ with $k\ge1$ an integer.
Since $u(\tau_\ell)>0$, Struwe's decomposition \cite{Struwe} applies in the whole-space form of \cite[Theorem 1.1 and the following paragraph]{DengSunWei}.
Thus $u(\tau_\ell)=\sum_{j=1}^k U_j+o(1)$ along a further subsequence in $\dot H^1$, with $(U_i,U_j)_{\dot H^1}\to0$ for $i\ne j$ as $\ell\to\infty$.
Taking squared norms, we obtain $k\msS_0=nE_-$, so $k$ is independent of the sequence and both norm limits follow from \eqref{eq:finite-dissipation}.
By \eqref{eq:pair-inner-product}, $\mci(\tau_\ell)\to0$ as $\ell\to\infty$ along this subsequence. Since the original sequence was arbitrary,
\[
\inf_{\bm\Theta_1,\ldots,\bm\Theta_k}
\left(\Big\|u(\tau)-\sum_j U_j\Big\|_{\dot H^1}+\mci\right)\to0
\quad\text{as }\tau\to-\infty.
\]
Choose reference parameters at each sufficiently negative time so that the expression in parentheses is within $|\tau|^{-1}$ of the infimum.
Lemma \ref{lem:general-projection} imposes \eqref{eq:resolution-orthogonality} with an $o(1)$ change in hyperbolic distance for each bubble as $\tau\to-\infty$, preserving \eqref{eq:general-resolution} and \eqref{eq:general-separation}.

To compare two such decompositions, write $\widehat U_j=U_{\hlambda_j,\hz_j}$ for the second family.
For each $i$, choose $j$ maximizing $(U_i,\widehat U_j)_{\dot H^1}$. Then, as $\tau\to-\infty$,
\[
\sum_{j'}(U_i,\widehat U_{j'})_{\dot H^1}
=\sum_{j'}(U_i,U_{j'})_{\dot H^1}+o(1)=\msS_0+o(1).
\]
By \eqref{eq:pair-inner-product}, the maximizing pair has bounded hyperbolic distance.
Separation within each family and the triangle inequality imply that the other terms tend to zero and distinct $i$ have distinct maximizers.
Hence $(U_i,\widehat U_j)_{\dot H^1}\to\msS_0$ as $\tau\to-\infty$.
After normalizing $U_i$ to $U$, the relative parameters $(\hlambda_j/\lambda_i,(\hz_j-z_i)/\lambda_i)$ lie in a compact subset of $\HH^{n+1}$.
Equality in Cauchy--Schwarz forces every subsequential limit to be $(1,0)$. Thus, after relabeling,
\begin{equation}\label{eq:general-parameter-matching}
\max_j\left(\left|\log\frac{\hlambda_j}{\lambda_j}\right|+\frac{|\hz_j-z_j|}{\lambda_j}\right)\to0\quad\text{as }\tau\to-\infty.
\end{equation}
This argument applies along any sequence of pairs of decompositions with vanishing errors and interactions.
Consequently, once these quantities are sufficiently small, any two orthogonal choices agree up to permutation by the uniform uniqueness in Lemma \ref{lem:general-projection}.
By Lemma \ref{lem:dissipation}, $u$ is locally $C^1$ in $\dot H^1$.
Thus the parameters at any fixed time remain admissible as reference parameters in Lemma \ref{lem:general-projection} at nearby times, and the resulting scales and centers are $C^1$ functions of time.
The local $C^1$ choices in time therefore differ on overlaps by locally constant permutations, since the parameters are distinct.
Fix the labels at $\tau_*$.
On any compact subinterval ending at $\tau_*$, extend them backward along a finite chain of intervals by matching the labels on each overlap.
Uniqueness ensures that the labelings on nested intervals agree, so they define a single $C^1$ choice on $(-\infty,\tau_*]$, as in \cite[proof of Lemma 3.4, Steps 2--4]{KM2026}.

If $u$ is radial about the Euclidean origin, rotations of $\R^n$ preserve the orthogonality conditions \eqref{eq:general-hilbert-orthogonality}.
By uniqueness up to permutation, the finite set of centers is rotation invariant. A nonzero center has an infinite orbit, so $z_j(\tau)=0$ for $j=1,\ldots,k$.
Then \eqref{eq:general-separation} excludes equal scales for sufficiently negative times. By continuity, the scales can be ordered so that $\lambda_j/\lambda_{j+1}\to0$ as $\tau\to-\infty$ for $j=1,\ldots,k-1$.
\end{proof}

\subsection{Curvature and eigenvalue estimates for Type I rigidity}\label{sec:type-I-proof}
The inverse stereographic projection from $N$ and the hyperboloid coordinates of $\bm\Theta_i$ are
\be\label{sph-stereographic} \begin{gathered}
\pi^{-1}(x)=\left(\frac{2x}{1+|x|^2},\frac{|x|^2-1}{1+|x|^2}\right),\\
\mct_i:=\frac{1+|z_i|^2+\lambda_i^2}{2\lambda_i},\qquad \bm Y_i:=\left(\frac{z_i}{\lambda_i},\frac{|z_i|^2+\lambda_i^2-1}{2\lambda_i}\right),
\end{gathered}
\ee
where $\mct_i^2-|\bm Y_i|^2=1$.
By stereographic projection and continuity at $N$, the spherical bubble satisfies
\be\label{sph-profile-identity} V_{\lambda_i,z_i}(\omega)=\msK_n(\mct_i-\bm Y_i\cdot\omega)^{-\frac{n-2}2}\quad\text{for }\omega\in\Ss^n.
\ee

\begin{proposition}[Type II for $k\ge2$]\label{prop:multi-bubble-type-II}
Suppose that Assumption \ref{ass:ancient-flow} holds, and let $k\ge2$ be the number of bubbles in Theorem \ref{thm:resolution-main}. For the normalized metric $\wtg(\tau)=[\msc_Y(-t)]^{-1}g(t)=v(\tau)^{p-1}g_0$, let $0=\gamma_0(\wtg)<\gamma_1(\wtg)\le\cdots$ be the eigenvalues of $-\Delta_{\wtg}$, counted with multiplicity.
If the bubbles $U_i$ satisfy \eqref{eq:general-resolution} and \eqref{eq:general-separation}, then for all sufficiently negative $\tau$,
\[
\gamma_{k-1}(\wtg)+\|\Rm_{\wtg}\|_{L^\infty(\wtg)}^{-\frac{n-2}{2}}
\le C\left(\mci+\left\|u-\sum_i U_i\right\|_{\dot H^1}^2\right).
\]
The right-hand side tends to zero as $\tau\to-\infty$.
\end{proposition}
\begin{proof}

\medskip\noindent\textbf{Step 1. Small eigenvalues of the normalized metric.}
We adapt the variational argument in \cite[proof of Proposition 2.4]{MatthiesenEigenvalue} using
\[
f_i=\frac{U_i}{\sum_j U_j},\qquad 1\le i\le k.
\]
These functions extend smoothly to $\Ss^n$ as ratios of spherical bubbles and satisfy $0<f_i\le1$ and $\sum_i f_i=1$.
Using $-\Delta U_j=U_j^p$, integration by parts and \eqref{eq:pair-inner-product}, we obtain
\[
\begin{aligned}
\int_{\R^n}\Bigl(\sum_j U_j\Bigr)^2|\nabla f_i|^2
&=\sum_{j\ne i}\int_{\R^n}(U_j\nabla U_i-U_i\nabla U_j)\cdot\nabla f_i\\
&=\sum_{j\ne i}\int_{\R^n} f_i(U_i^p U_j-U_iU_j^p)
\le C\mci.
\end{aligned}
\]
The boundary term vanishes since $U_j=O(|x|^{2-n})$ and $|\nabla f_i|=O(|x|^{-2})$ as $|x|\to\infty$.
By \eqref{eq:bubble},
\[
|\nabla f_i|=f_i\left|\nabla\log U_i-\sum_j f_j\nabla\log U_j\right|
\le C\sum_j\frac1{|x-z_j|}.
\]
The triangle inequality and Hardy's inequality at each $z_j$ now imply
\[
\begin{aligned}
\|u\nabla f_i\|_2
&\le C\sqrt{\mci}+\left\|\Bigl(u-\sum_j U_j\Bigr)\nabla f_i\right\|_2\\
&\le C\sqrt{\mci}+C\left\|u-\sum_j U_j\right\|_{\dot H^1}.
\end{aligned}
\]

By \eqref{eq:general-resolution} and Sobolev embedding, $\|uf_i-U_i\|_{p+1}\le\|u-\sum_j U_j\|_{p+1}\to0$ as $\tau\to-\infty$.
Since $0<f_i\le1$ and $p+1>2$, it follows that
\[
\int_{\R^n}u^{p+1}f_i^2\ge\int_{\R^n}(uf_i)^{p+1}=\msS_0+o(1).
\]
By $\sum_i f_i=1$ and Theorem \ref{thm:resolution-main}, the nonnegative entries of the Gram matrix sum to $\int_{\R^n}u^{p+1}\to k\msS_0$ as $\tau\to-\infty$.
Thus
\[
\int_{\R^n}u^{p+1}f_if_j=\msS_0\delta_{ij}+o(1).
\]
For all sufficiently negative $\tau$, the smallest eigenvalue of this Gram matrix is at least $\msS_0/2$, so the $f_i$ span a $k$-dimensional space.
The matrix with entries $\int_{\R^n}u^2\nabla f_i\cdot\nabla f_j$ is positive semidefinite, so its largest eigenvalue is at most its trace.
Applying the min--max principle to this space in stereographic coordinates, we obtain
\be\label{eq:bubble-spectral-bound}
\gamma_{k-1}(\wtg)\le\frac{2}{\msS_0}\sum_{i=1}^k\int_{\R^n}u^2|\nabla f_i|^2
\le C(n,k)\left(\mci+\left\|u-\sum_i U_i\right\|_{\dot H^1}^2\right).
\ee

\medskip\noindent\textbf{Step 2. Curvature.}
At each fixed time we pull back $\wtg$ by the similarity $x\mapsto z_1+\lambda_1x$ and keep the same notation for the transformed functions.
This change of coordinates preserves $\mci$ and $\|u-\sum_i U_i\|_{\dot H^1}$. Writing $V_j=V_{\lambda_j,z_j}$ in these coordinates, we have $V_1=\msK_n$.
For $j\ge2$, \eqref{eq:pair-interaction-definition} and \eqref{sph-profile-identity} imply
\[
\left(V_j(\omega)/\msK_n\right)^{-2/(n-2)}
=\mct_j-\bm Y_j\cdot\omega,\qquad
|\bm Y_j|<\mct_j=\tfrac12 q_{1j}^{-2/(n-2)}\to\infty\quad\text{as }\tau\to-\infty.
\]
For fixed $b>0$, on $\{V_j>b\}$ we have $\bm Y_j\cdot\omega>\mct_j-C_b>0$ for sufficiently negative $\tau$.
Hence $1-\omega\cdot\bm Y_j/|\bm Y_j|\le C_b/\mct_j$, so this set lies in a cap of round volume at most $C_b\mct_j^{-n/2}\le C_b q_{1j}^{n/(n-2)}$.

Choose $0<\eta<\msK_n$ such that $\msK_n+2\eta<k^{1/(p+1)}\msK_n$.
Since $\int_{\Ss^n}v^{p+1}\to k\msS_0=k\msK_n^{p+1}\Vol_{g_0}(\Ss^n)$ as $\tau\to-\infty$, we have $\max v\ge\msK_n+2\eta$ for all sufficiently negative $\tau$.
Where $|v-\msK_n|>\eta$, either $V_j>\eta/(2k)$ for some $j\ge2$ or $|v-\sum_j V_j|>\eta/2$.
By the cap estimate, Chebyshev's inequality and Sobolev embedding,
\[
\begin{aligned}
\Vol_{g_0}\{|v-\msK_n|>\eta\}
&\le C\sum_{j=2}^k q_{1j}^{\frac n{n-2}}+C\left\|u-\sum_j U_j\right\|_{p+1}^{p+1}\\
&\le C\left(\mci+\left\|u-\sum_j U_j\right\|_{\dot H^1}^2\right)^{\frac n{n-2}}
\to0\quad\text{as }\tau\to-\infty.
\end{aligned}
\]

Set $L=\|\nabla_{g_0}(v^{-2/(n-2)})\|_\infty$.
At a maximum of $v$, the value of $v^{-2/(n-2)}$ is at most $(\msK_n+2\eta)^{-2/(n-2)}$.
It therefore stays below $(\msK_n+\eta)^{-2/(n-2)}$ on the round ball of radius $c/(1+L)$ about this point for small fixed $c>0$.
This ball lies in $\{v>\msK_n+\eta\}$, so
\[
(1+L)^{-n}\le C\Vol_{g_0}\{|v-\msK_n|>\eta\}.
\]
Thus $L\to\infty$ as $\tau\to-\infty$.
Every round ball of radius $1/2$ meets $\{|v-\msK_n|\le\eta\}$ for all sufficiently negative $\tau$. Hence
\[
\max v^{-\frac2{n-2}}\le(\msK_n-\eta)^{-\frac2{n-2}}+\tfrac12 L.
\]

At a point where $|\nabla_{g_0}(v^{-2/(n-2)})|=L$, let $e$ be the $g_0$-unit vector in the gradient direction.
Differentiating the squared gradient norm in the direction $e$, we find $\nabla_{g_0}^2(v^{-2/(n-2)})(e,e)=0$.
At this point the conformal change formula for the Schouten tensor reduces to
\[
2v^{-\frac4{n-2}}A_{\wtg}(e,e)=v^{-\frac4{n-2}}-L^2,\qquad
A_g=\frac1{n-2}\left(\Ric_g-\frac{R_g}{2(n-1)}g\right).
\]
Since $|e|_{\wtg}=v^{2/(n-2)}$, we obtain
\[
L^2\le\left(\max v^{-\frac2{n-2}}\right)^2+C\|\Rm_{\wtg}\|_{L^\infty(\wtg)}
\le C+\tfrac12L^2+C\|\Rm_{\wtg}\|_{L^\infty(\wtg)}.
\]
Consequently $\|\Rm_{\wtg}\|_{L^\infty(\wtg)}\ge cL^2$ for all sufficiently negative $\tau$.
Combining the two volume estimates and raising both sides to the power $(n-2)/n$, we obtain
\[
\|\Rm_{\wtg}\|_{L^\infty(\wtg)}^{-\frac{n-2}{2}}
\le C(1+L)^{-(n-2)}
\le C\left(\mci+\left\|u-\sum_i U_i\right\|_{\dot H^1}^2\right).\qedhere
\]
\end{proof}

\begin{proof}[Proof of Theorem \ref{thm:type-I-main}]
If $k\ge2$, Proposition \ref{prop:multi-bubble-type-II} gives
\[
\msc_Y(-t)\|\Rm_{g(t)}\|_{L^\infty(g(t))}
=\|\Rm_{\wtg(\tau)}\|_{L^\infty(\wtg(\tau))}\to\infty\quad\text{as }t\to-\infty.
\]
Suppose now that $k=1$. By Theorem \ref{thm:resolution-main} and \eqref{eq:yamabe-quotient-definition}, the backward limit of $\mcy(g(t))$ is the sharp Sobolev lower bound $\msc_Y\msS_0^{2/n}$.
By \eqref{eq:Yamabe-variance}, equality holds at every time and $R_{g(t)}=\overline R(t)$.
Thus $g(t)$ evolves by homotheties. By the characterization of the Sobolev optimizers \cite[(1.1)--(1.2)]{FigalliGlaudo}, $u(\cdot,\tau_0)$ is a positive multiple of $U_{\lambda,z}$.
In stereographic coordinates, $g(t)$ is therefore a positive multiple of the fixed metric $U_{\lambda,z}^{p-1}|\mathrm dx|^2$.
This metric has scalar curvature $\msc_Y$, and $R_g g$ is unchanged under constant rescaling. Hence
\[
\pp_t g=-\msc_Y U_{\lambda,z}^{p-1}|\mathrm dx|^2,\qquad
g(t)=\msc_Y(t_{\mathrm{ext}}-t)U_{\lambda,z}^{p-1}|\mathrm dx|^2
\]
for some $t_{\mathrm{ext}}>t_{\mathrm{end}}$, since $g(t_{\mathrm{end}})$ is positive definite.
This shrinking round flow is of Type I, and the formula for $u$ follows from \eqref{eq:time-metric-normalization} and $(t_{\mathrm{ext}}-t)/(-t)=1+t_{\mathrm{ext}}e^{(p-1)\tau/p}$.
\end{proof}

\section{Modulation equations and remainder estimates}\label{sec:common-interactions}
Throughout this section, we consider configurations of $k$ bubbles with $k\ge2$.

\subsection{Interaction estimates and nonlinear orthogonality}\label{subsec:bubble-interactions}
For $0<\epsilon<1$, let
\be\label{eq:zeta-definition}
\zeta_n(\epsilon):=\begin{cases}
\epsilon &\text{for } 3\le n\le5,\\
\epsilon\sqrt{1+|\log \epsilon|} &\text{for } n=6,\\
\epsilon^{\frac p2} &\text{for } n\ge7,
\end{cases}\qquad \zeta_n(0):=0.
\ee
Under stereographic projection, $U^{p+1}\,\mathrm dx$ is a constant multiple of the round measure.
The functions $Z/U$ and $\pp_{x^\alpha}U/U$ are, up to signs, $(n-2)/2$ times the coordinate functions on $\Ss^n$, which have mean zero and mean square $1/(n+1)$.
It follows that $U,Z,\pp_{x^1}U,\ldots,\pp_{x^n}U$ are mutually orthogonal in $L^2(\R^n,U^{p-1}\,\mathrm dx)$.
Denoting the squared norm of $Z$ in this space by $\msT_n$, we obtain
\be\label{int-tangent-mass}
\int_{\R^n}U^{p-1}Z^2\,\mathrm dx
=\int_{\R^n}U^{p-1}(\pp_{x^\alpha}U)^2\,\mathrm dx
=\msT_n=\frac{(n-2)^2\msS_0}{4(n+1)}\quad\text{for }\alpha=1,\ldots,n.
\ee
Translating and dilating these identities, we obtain the induced metric on the space of scales and centers,
\be\label{int-tangent-metric}
\int_{\R^n} U_{\lambda,z}^{p-1}(\mathrm dU_{\lambda,z})^2\,\mathrm dx=\msT_ng_{\HH}.
\ee
The linearized equation then gives $\|\mathrm dU_{\lambda,z}\|_{\dot H^1}^2=p\msT_ng_{\HH}$.
Integrating first in the center at scale $\hlambda$ and then in the logarithmic scale at center $z$, we obtain
\be\label{dyn-bubble-lipschitz} \|U_{\lambda,z}-U_{\hlambda,\hz}\|_{\dot H^1}\le C\left(\left|\log\frac{\lambda}{\hlambda}\right|+\frac{|z-\hz|}{\hlambda}\right).
\ee
We write $\mu_i:=\log\lambda_i$ for the \emph{logarithmic scale} of the $i$th bubble and $\bm\mu=(\mu_1,\ldots,\mu_k)$.
In the coordinates $(\mu_i,z_i)$, the vectors $\pp_{\mu_i}=\lambda_i\pp_{\lambda_i}$ and $\lambda_i\pp_{z_i^\alpha}$ for $\alpha=1,\ldots,n$ form a $g_{\HH}$-orthonormal basis at $\bm\Theta_i$.
The derivatives of $U_i$ in these directions are $Z_i$ and $X_{i,\alpha}$, respectively.
We write $\mcp_i=\{U_i,Z_i,X_{i,1},\ldots,X_{i,n}\}$ and $\mcp=\bigcup_{i=1}^k\mcp_i$.

\begin{proposition}[Interaction estimates]\label{int-uniform-interactions}
For amplitudes $b_i$ with $|b_i|<1/2$, set $\bm b:=(b_1,\ldots,b_k)$, $W:=\sum_i(1+b_i)U_i$ and $\msC_0:=\alpha_n\int_{\R^n}U^p>0$.
If $\mci$ is sufficiently small and $0<\delta<\min\{1,2/(n-2)\}$, then for $i=1,\ldots,k$ and $\alpha=1,\ldots,n$,
\begin{equation}\label{int-projections}
\int_{\R^n}\!\left(W^p-\sum_j(1+b_j)^pU_j^p\right)
\begin{pmatrix} U_i\\ Z_i\\ X_{i,\alpha}\end{pmatrix}
=\msC_0(1+b_i)^{p-1}\sum_{j\ne i}(1+b_j)
\begin{pmatrix}p q_{ij}\\ \pp_{\mu_i}q_{ij}\\ \lambda_i\pp_{z_i^\alpha}q_{ij}\end{pmatrix}
+O(\mci^{1+\delta}).
\end{equation}
We also have
\begin{equation}\label{int-dual-bound}
\Big\|W^p-\sum_j(1+b_j)^pU_j^p\Big\|_{\dot H^{-1}}+\max_{\substack{1\le i\le k\\P\in\mcp_i}}\big\|[W^{p-1}-((1+b_i)U_i)^{p-1}]P\big\|_{\dot H^{-1}}\le C\zeta_n(\mci).
\end{equation}
For $P\in\mcp_i$ and $Q\in\mcp_j$, we have
\be\label{int-weighted-gram}
\int_{\R^n} W^{p-1}PQ
=\delta_{ij}(1+b_i)^{p-1}\int_{\R^n}U_i^{p-1}PQ+O(\zeta_n(\mci)).
\ee
\end{proposition}

\begin{proof}
We first compute the two-bubble integral and its derivatives.
Similarities and inversion generate the isometries of the upper half-space. In particular, the Kelvin transform preserves the Dirichlet norm and sends $U_{\lambda,z}$ to the bubble with parameters $(\lambda,z)/(\lambda^2+|z|^2)$.
A hyperbolic isometry sends $\bm\Theta_i,\bm\Theta_j$ to $(\rho,0),(1,0)$, where $\rho=e^{-d_{\HH}(\bm\Theta_i,\bm\Theta_j)}$.
Then $q_{ij}=(\rho/(1+\rho^2))^{(n-2)/2}$.
The conformal change of variables preserves integrals of products of bubbles of total degree $p+1$. Thus
\[
F(\rho):=\int_{\R^n}U_i^pU_j=\int_{\R^n}U_\rho^pU
=\rho^{\frac{n-2}2}\int_{\R^n}U(y)^pU(\rho y)\,\mathrm dy.
\]
Since $\nabla U$ is bounded and $\int_{\R^n}|y|U(y)^p\,\mathrm dy<\infty$, we have
\[
\left|\rho^{-\frac{n-2}{2}}F(\rho)-\msC_0\right|+\left|\rho\partial_\rho\big(\rho^{-\frac{n-2}{2}}F(\rho)\big)\right|\le C\rho.
\]
Substituting the expression for $q_{ij}$, we find
\be\label{int-pair-moment}
|F(\rho)-\msC_0q_{ij}|+\big|\rho\partial_\rho(F(\rho)-\msC_0q_{ij})\big|\le Cq_{ij}^{1+\frac{2}{n-2}}.
\ee
Since $\log\rho=-d_{\HH}(\bm\Theta_i,\bm\Theta_j)$ has unit gradient in each hyperbolic variable, the same bound holds for the derivatives of $F(\rho)-\msC_0q_{ij}$ in the directions $\pp_{\mu_i}$ and $\lambda_i\pp_{z_i^\alpha}$.
For either such derivative $D_i$, we have $D_i F=p\int_{\R^n}U_i^{p-1}U_jD_iU_i$.

For $l\ne j$, \cite[Proposition B.2]{FigalliGlaudo} applies as in \eqref{eq:pair-inner-product} with exponents $p-\delta>1+\delta$ because $\delta<2/(n-2)$.
Since $\delta<\min\{1,p-1\}$, we obtain
\begin{equation}\label{int-truncated}
\int_{\{U_l\ge U_j\}}(U_l^{p-1}U_j^2+U_j^pU_l)
\le 2\int_{\R^n} U_l^{p-\delta}U_j^{1+\delta}\le Cq_{lj}^{1+\delta}.
\end{equation}

Fix $i$ and $P\in\mcp_i$.
We partition $\R^n$ according to which bubble is largest, breaking ties by index.
Where $U_i$ is largest, we expand about $(1+b_i)U_i$ and use $|P|\le CU_i$.
The error in the integrand after subtracting the linear term is at most
\[
C\sum_{j\ne i}\bigl(U_i^{p-1}U_j^2+U_iU_j^p\bigr).
\]
On a region where $U_l$ is largest and $l\ne i$, the mean value theorem and $|P|\le CU_i$ yield $|(W^p-\sum_j(1+b_j)^pU_j^p)P|\le CU_l^{p-1}U_i\sum_{j\ne l}U_j$.
The linear term in the expansion about $(1+b_i)U_i$, multiplied by $P$, is bounded in absolute value by $CU_i^pU_l$.
Using $2U_iU_j\le U_i^2+U_j^2$ in the first bound, we estimate each integral by \eqref{int-truncated}.
Summing over the regions, we obtain
\begin{equation}\label{int-multi-linearization}
\int_{\R^n}\!\left(W^p-\sum_j(1+b_j)^pU_j^p\right)P
=p(1+b_i)^{p-1}\sum_{j\ne i}(1+b_j)\int_{\R^n}U_i^{p-1}U_jP+O(\mci^{1+\delta}).
\end{equation}
Taking $P=U_i$ or $P=D_iU_i$ and applying \eqref{int-pair-moment} proves \eqref{int-projections}.

For $P\in\mcp_i$, use $|P|\le C(1+b_i)U_i$ and add the other nonnegative terms. For the second inequality, expand about $(1+b_l)U_l$ where $U_l=\max_j U_j$.
\[
\begin{aligned}
\big|\big[W^{p-1}-((1+b_i)U_i)^{p-1}\big]P\big|
&\le C\left(W^p-\sum_l(1+b_l)^p U_l^p\right)\\
&\le C\sum_{l\ne j}\mone_{\{U_l\ge U_j\}}U_l^{p-1}U_j.
\end{aligned}
\]
Test against $|\varphi|$ and use conformal invariance of the dual norm. In the concentric coordinates above, $\{U_l\ge U_j\}=\{|x|\le\sqrt\rho\}$. Hardy's inequality and radial rescaling yield
\[
\big\|\mone_{\{|x|\le\sqrt\rho\}}U_\rho^{p-1}U\big\|_{\dot H^{-1}}^2
\le C\rho^{n-2}\int_0^{\rho^{-1/2}}\frac{r^{n+1}}{(1+r^2)^4}\,\mathrm dr
\le C\zeta_n(q_{lj})^2.
\]
The last estimate follows from \eqref{eq:zeta-definition} since $q_{lj}\simeq\rho^{(n-2)/2}$ and the integrand is comparable to $r^{n-7}$ for $r\ge1$.
Summing over $l\ne j$ proves \eqref{int-dual-bound}.
Finally, testing the second term in \eqref{int-dual-bound} against $Q$ gives \eqref{int-weighted-gram}, since $\|Q\|_{\dot H^1}\le C$ and, for $i\ne j$,
$\int_{\R^n} U_i^{p-1}|PQ|\le C\int_{\R^n}U_i^pU_j\le Cq_{ij}$ by \eqref{eq:pair-inner-product}.
\end{proof}

The orthogonality conditions in \eqref{eq:general-hilbert-orthogonality} allow us to label the bubbles continuously in time.
Since the time derivative in \eqref{eq:flow} acts on $u^p$, we now impose orthogonality on the difference of the $p$th powers in \eqref{sp-nonlinear-orth}.
Differentiating these conditions leads to \eqref{ent-exact-projection} without an estimate for $\pp_\tau\psi$.

\begin{proposition}[Nonlinear modulation]\label{sp-coordinates}
There exists $\varepsilon>0$ with the following property.
Let $(\lambda_i^0,z_i^0)$ be a reference configuration and let $u\in\dot H^1$ be nonnegative.
Suppose $\mci+\|u-\sum_iU_{\lambda_i^0,z_i^0}\|_{\dot H^1}<\varepsilon$, where $\mci$ in \eqref{eq:total-interaction-definition} is evaluated at the reference configuration.
Then there exist locally unique parameters $b_i$, $\lambda_i$, and $z_i$ such that
\be\label{sp-nonlinear-orth}
u=W+\psi,\qquad W=\sum_i(1+b_i)U_i,\qquad \langle u^p-W^p,P\rangle=0\quad\text{for all }P\in\mcp.
\ee
The parameters depend on $u$ through a $C^1$ map $f\mapsto(b_i,\lambda_i,z_i)_{i=1}^k$ evaluated at $f=u^p$.
The map is defined on a neighborhood of $(\sum_i U_{\lambda_i^0,z_i^0})^p$ in $\Hm$.
After matching the labels to the reference bubbles, we have
\be\label{sp-coordinate-distance} |\bm b|+\sum_i\left(\left|\log\frac{\lambda_i}{\lambda_i^0}\right|+\frac{|z_i-z_i^0|}{\lambda_i^0}\right)+\|\psi\|_{\dot H^1}\le C\left\|u-\sum_iU_{\lambda_i^0,z_i^0}\right\|_{\dot H^1}.
\ee
The constants $C,\varepsilon>0$ and the radius of the neighborhood in which the normalized parameters are unique depend only on $n,k$.
\end{proposition}

\begin{proof}
Write $W^0=\sum_iU_{\lambda_i^0,z_i^0}$ and use the normalized coordinates $\sigma_i=\log(\lambda_i/\lambda_i^0)$ and $\bm\eta_i=(z_i-z_i^0)/\lambda_i^0$ of Lemma \ref{lem:general-projection}.
We apply the implicit function theorem to the map
\[
(f,\bm b,\bm\sigma,\bm\eta)\longmapsto
\bigl(\langle f-W^p,P\rangle\bigr)_{i=1,\ldots,k,\,P\in\mcp_i}
\quad\text{for }f\in\dot H^{-1}.
\]
This map is $C^1$ since the profiles are smooth in $\dot H^1$ and $v\mapsto |v|^{p-1}v$ is $C^1$ from $L^{p+1}$ to $L^{(p+1)/p}$.
At $f=(W^0)^p$ and $\bm b=\bm\sigma=\bm\eta=0$, the derivatives of the test functions are paired with zero.
The parameter derivatives of $W$ are precisely the functions in $\mcp$, so the parameter Jacobian is
\[
-p\left(\int_{\R^n}(W^0)^{p-1}PQ\right)_{P,Q\in\mcp}
=-p\bigoplus_{i=1}^k\diag(\msS_0,\msT_n\Id_{n+1})+O\bigl(\zeta_n(\mci)\bigr)
\]
by \eqref{int-tangent-mass} and \eqref{int-weighted-gram}.
Here and below, $\Id_d$ denotes the $d\times d$ identity matrix.
The inverse of the Jacobian is uniformly bounded for small $\mci$.
As in Lemma \ref{lem:general-projection}, the profile derivatives through order two are uniformly bounded in $\dot H^1$ on a fixed ball in the normalized coordinates.
The map $W\mapsto W^{p-1}$ is uniformly continuous from bounded subsets of the nonnegative cone in $L^{p+1}$ to $L^{n/2}$.
Thus the implicit function theorem gives a uniform neighborhood and Lipschitz bound.
Hence the sum of the parameter changes in \eqref{sp-coordinate-distance} is at most
$C\|u^p-(W^0)^p\|_{\dot H^{-1}}\le C'\|u-W^0\|_{\dot H^1}$.
The same bound for $\|\psi\|_{\dot H^1}$ follows from \eqref{dyn-bubble-lipschitz} and the triangle inequality.
\end{proof}

A fixed conformal pullback induces a hyperbolic isometry on the scales and centers and maps each $\operatorname{span}\mcp_i$ onto the corresponding space at the image bubble.
It preserves the Dirichlet inner product and the pairing in \eqref{sp-nonlinear-orth}, since the conformal weights in the latter sum to $n$.
By local uniqueness, the parameters in both \eqref{eq:general-hilbert-orthogonality} and \eqref{sp-nonlinear-orth} transform by this isometry, with the amplitudes unchanged.

Suppose that Assumption \ref{ass:ancient-flow} holds. Take $(\lambda_i^0,z_i^0)=(\wtlambda_i,\wtzsmall_i)$ from \eqref{eq:general-hilbert-orthogonality}.
By \eqref{eq:general-resolution}--\eqref{eq:general-separation}, this configuration satisfies the smallness condition in Proposition \ref{sp-coordinates} for all sufficiently negative $\tau$.
Once the reference bubbles are labeled, local uniqueness makes the parameter maps agree on overlapping intervals.
From this point on, $(\lambda_i,z_i)$ denote the scales and centers in \eqref{sp-nonlinear-orth}.

\begin{proposition}[Uniform coercivity]\label{sp-multi-gap}
Let $u\in\dot H^1$ be nonnegative.
There exist $c,\varepsilon_*>0$, depending only on $n,k$, such that if \eqref{sp-nonlinear-orth} holds and $|\bm b|+\mci+\|\psi\|_{\dot H^1}\le\varepsilon_*$, then
\be\label{sp-coercivity}
E''\bigl({\textstyle\sum_i U_i}\bigr)[\psi,\psi]
=\int_{\R^n}|\nabla\psi|^2\,\mathrm dx-p\int_{\R^n}\Bigl(\sum_i U_i\Bigr)^{p-1}\psi^2\,\mathrm dx
\ge c\|\psi\|_{\dot H^1}^2.
\ee
\end{proposition}
\begin{proof}
For $|\psi|\le W/2$, we use Taylor's formula, and for $|\psi|>W/2$, we use $W\le 2|\psi|$.
In either case,
\[
W\big|(W+\psi)^p-W^p-pW^{p-1}\psi\big|\le C_p\big(W^{p-1}\psi^2+|\psi|^{p+1}\big).
\]
Since $|P|\le CW$ for $P\in\mcp$, \eqref{sp-nonlinear-orth} and Sobolev's inequality now imply
\[
\left|p\int_{\R^n}W^{p-1}\psi P\right|
\le C\int_{\R^n}(W^{p-1}\psi^2+|\psi|^{p+1})\le C\|\psi\|_{\dot H^1}^2.
\]
By \eqref{int-dual-bound} and $1+b_i\ge1/2$, we deduce
\be\label{sp-approx-orth} \left|\int_{\R^n} U_i^{p-1}\psi P\right|\le C\bigl(\zeta_n(\mci)\|\psi\|_{\dot H^1}+\|\psi\|_{\dot H^1}^2\bigr)\quad\text{for }P\in\mcp_i,\ i=1,\ldots,k.
\ee

Let $\psi^\perp$ be the $\dot H^1$-orthogonal projection of $\psi$ onto $(\operatorname{span}\mcp)^{\perp_{\dot H^1}}$.
For each $i$, we have $-\Delta U_i=U_i^p$ and $-\Delta P=pU_i^{p-1}P$ for $P\in\mcp_i\setminus\{U_i\}$.
By \eqref{int-tangent-mass}, $|P|\le CU_i$ and \eqref{eq:pair-inner-product}, the Dirichlet Gram matrix of $\mcp$ is
$\bigoplus_{i=1}^k\diag(\msS_0,p\msT_n\Id_{n+1})+O(\mci)$.
Its inverse is uniformly bounded, so \eqref{sp-approx-orth} yields
\[
\|\psi-\psi^\perp\|_{\dot H^1}\le C\max_{P\in\mcp}|(\psi,P)_{\dot H^1}|
\le C\bigl(\zeta_n(\mci)+\|\psi\|_{\dot H^1}\bigr)\|\psi\|_{\dot H^1}.
\]
Since $\psi^\perp$ is orthogonal to every bubble and its scale and translation derivatives, \cite[Proposition 2.2]{CKWFractional} with $s=1$ gives
$E''(\sum_i U_i)[\psi^\perp,\psi^\perp]\ge c_0\|\psi^\perp\|_{\dot H^1}^2$ for small $\mci$, with $c_0=c_0(n,k)>0$.
As $\|(\sum_i U_i)^{p-1}\|_{n/2}\le C$, replacing $\psi^\perp$ by $\psi$ changes the quadratic form by at most $C\|\psi-\psi^\perp\|_{\dot H^1}\|\psi\|_{\dot H^1}$.
This proves \eqref{sp-coercivity} for small $\varepsilon_*$.
\end{proof}

\subsection{Parameter equations and the energy estimate}\label{subsec:remainder}
For the parameters in \eqref{sp-nonlinear-orth}, set
\[
\mcv:=|\dot{\bm b}|+|\dot{\bm\mu}|+\sum_i\frac{|\dot z_i|}{\lambda_i}.
\]

\begin{lemma}[Equations for the bubble parameters]\label{lem:local-parameter-equations}
Suppose (H1) and (H2) of Assumption \ref{ass:ancient-flow} hold on an interval $J$.
Suppose the parameters in \eqref{sp-nonlinear-orth} are continuously labeled on $J$ and satisfy
\be\label{ent-smallness}
|\bm b|+\mci+\|\psi\|_{\dot H^1}\le\varepsilon_*.
\ee
For $\varepsilon_*=\varepsilon_*(n,k)>0$ sufficiently small, the parameters are $C^1$ and, for $0<\delta<\min\{1,2/(n-2)\}$ and $i=1,\ldots,k$,
\begin{align}
\dot b_i&=\frac{p-1}{p}b_i+\frac{\msC_0}{\msS_0}\mci_i+\mcr_i^b,\label{ent-spatial-amplitude}\\
\dot\mu_i&=\frac{\msC_0}{p\msT_n}\pp_{\mu_i}\mci+\mcr_i^\mu,\notag\\
\frac{\dot z_i}{\lambda_i}&=\frac{\msC_0}{p\msT_n}\lambda_i\nabla_{z_i}\mci+\bm{\mcr}_i^z,\label{ent-spatial-center}
\end{align}
where
\be\label{ent-spatial-psi}
|\mcr_i^b|+|\mcr_i^\mu|+|\bm{\mcr}_i^z|
\le C_{n,k,\delta}\bigl(|\bm b|^2+\|\psi\|_{\dot H^1}^2+\mci^{1+\delta}\bigr).
\ee
In particular,
\be\label{ent-rough-velocity}
\mcv\le C\bigl(|\bm b|+\mci+\|\psi\|_{\dot H^1}^2\bigr),\qquad
|\dot{\mci}_i|+|\dot{\mci}|\le C\mcv\mci.
\ee
\end{lemma}
\begin{proof}
At each time, we may use the current scales and centers as reference parameters in Proposition \ref{sp-coordinates}, since $\|u-\sum_i U_i\|_{\dot H^1}\le C|\bm b|+\|\psi\|_{\dot H^1}$.
As $\tau\mapsto u^p(\tau)$ is locally $C^1$ in $\dot H^{-1}$ by \textup{(H2)}, local uniqueness implies $C^1$ dependence of the parameters on time.
Differentiating $\langle u^p-W^p,P\rangle=0$ and using \eqref{eq:flow}, we obtain
\be\label{ent-exact-projection}
\langle\pp_\tau W^p,P\rangle
=\langle\Delta W+W^p,P\rangle+\langle\Delta\psi,P\rangle+\langle u^p-W^p,\pp_\tau P\rangle
\quad\text{for }P\in\mcp_i.
\ee
The left side is $p\int_{\R^n}W^{p-1}PW_\tau$, where
\[
W_\tau=\sum_j\left(\dot b_jU_j+(1+b_j)\dot\mu_jZ_j+(1+b_j)\sum_{\alpha=1}^n\frac{\dot z_j^\alpha}{\lambda_j}X_{j,\alpha}\right).
\]
By \eqref{int-tangent-mass} and \eqref{int-weighted-gram},
\[
\langle\pp_\tau W^p,P\rangle=
\begin{cases}
p\msS_0(1+b_i)^{p-1}\dot b_i, & \text{if }P=U_i,\\
p\msT_n(1+b_i)^p\dot\mu_i, & \text{if }P=Z_i,\\
p\msT_n(1+b_i)^p\frac{\dot z_i^\alpha}{\lambda_i}, & \text{if }P=X_{i,\alpha},
\end{cases}
{}+O\!\left(\zeta_n(\mci)\mcv\right).
\]
Using $\Delta P=-U_i^p$ for $P=U_i$, $\Delta P=-pU_i^{p-1}P$ otherwise, and \eqref{sp-approx-orth}, we find
\[
\begin{aligned}
|\langle\Delta\psi,P\rangle| &\le C\bigl(\zeta_n(\mci)\|\psi\|_{\dot H^1}+\|\psi\|_{\dot H^1}^2\bigr),\\
|\langle u^p-W^p,\pp_\tau P\rangle| &\le \|u^p-W^p\|_{\frac{p+1}{p}}\,\|\pp_\tau P\|_{p+1}
\le C\|\psi\|_{\dot H^1}\mcv .
\end{aligned}
\]
We split the remaining term using
\[
\Delta W+W^p=\left(W^p-\sum_j(1+b_j)^pU_j^p\right)+\sum_j\big[(1+b_j)^p-(1+b_j)\big]U_j^p.
\]
For the first term we use \eqref{int-projections}.
In the sum, the terms with $j\ne i$ contribute $O(|\bm b|\mci)$ since $|P|\le CU_i$ and $\int_{\R^n} U_j^pU_i\le Cq_{ij}$.
By orthogonality, the term with $j=i$ contributes only when $P=U_i$.
After division by $p\msS_0(1+b_i)^{p-1}$, its contribution is
\[
\frac{(1+b_i)^p-(1+b_i)}{p(1+b_i)^{p-1}}
=\frac{p-1}{p}b_i+O(b_i^2).
\]
For the scale and center equations, we divide by $p\msT_n(1+b_i)^p$.
By \eqref{eq:pair-interaction-definition}, $|\pp_{\mu_i}q_{ij}|+\lambda_i|\nabla_{z_i}q_{ij}|\le Cq_{ij}$.
Thus replacing the amplitude factors in the interaction terms by one costs $O(|\bm b|\mci)$.
Since $\zeta_n(\mci)^2\le C_\delta\mci^{1+\delta}$ by \eqref{eq:zeta-definition}, Young's inequality bounds the sum of the three errors by
\[
C_\delta\bigl[(\zeta_n(\mci)+\|\psi\|_{\dot H^1})\mcv
+|\bm b|^2+\|\psi\|_{\dot H^1}^2+\mci^{1+\delta}\bigr].
\]
We first fix an admissible $\delta$ depending only on $n$.
Summing the estimates for the parameter derivatives in \eqref{ent-spatial-amplitude}--\eqref{ent-spatial-center}, we obtain
\[
\mcv\le C\bigl(|\bm b|+\mci+\|\psi\|_{\dot H^1}^2\bigr)
+C\bigl(\zeta_n(\mci)+\|\psi\|_{\dot H^1}\bigr)\mcv.
\]
By \eqref{ent-smallness}, we can choose $\varepsilon_*=\varepsilon_*(n,k)$ so that the coefficient of $\mcv$ on the right is at most $1/2$.
This proves the first estimate in \eqref{ent-rough-velocity}.
For any admissible $\delta$, we now use this estimate and Young's inequality to obtain
\[
\begin{aligned}
\bigl(\zeta_n(\mci)+\|\psi\|_{\dot H^1}\bigr)\mcv
&\le C\bigl(\zeta_n(\mci)^2+\|\psi\|_{\dot H^1}^2+|\bm b|^2+\mci^2\bigr)\\
&\le C_\delta\bigl(|\bm b|^2+\|\psi\|_{\dot H^1}^2+\mci^{1+\delta}\bigr).
\end{aligned}
\]
This proves \eqref{ent-spatial-psi} with the same choice of $\varepsilon_*$ for every such $\delta$.
Finally, differentiating \eqref{eq:pair-interaction-definition} gives $|\dot q_{ij}|\le C\mcv q_{ij}$, which proves the second bound in \eqref{ent-rough-velocity} by summation.
\end{proof}

\begin{proposition}[Pointwise estimate for the remainder]\label{ent-pointwise-remainder}
Assume the hypotheses of Lemma \ref{lem:local-parameter-equations} on $J=(-\infty,\tau_+]$ or on $J=[\tau_-,\tau_+]$ with $\psi(\tau_-)=0$. For sufficiently small $\varepsilon_*=\varepsilon_*(n,k)$,
\be\label{ent-energy-bound}
\|\psi\|_{\dot H^1}\le C\bigl(|\bm b|+\zeta_n(\mci)\bigr),\qquad
\mcv\le C(|\bm b|+\mci)\quad\text{on }J,
\ee
where $C=C(n,k)$.
\end{proposition}
\begin{proof}
Recall that $u=\sum_i(1+b_i)U_i+\psi$.
Throughout this proof, we write $\zeta(\tau):=\zeta_n(\mci(\tau))$.
By \eqref{int-dual-bound} and \eqref{int-weighted-gram} with $\bm b=0$ and by \eqref{eq:pair-inner-product},
\[
\|E'\bigl({\textstyle\sum_i U_i}\bigr)\|_{\dot H^{-1}}\le C\zeta,\qquad
E''\bigl({\textstyle\sum_l U_l}\bigr)[U_i,U_j]=(1-p)\msS_0\delta_{ij}+O(\zeta).
\]
Since $p>1$, the matrix in the second estimate is uniformly negative definite for small $\mci$.
We test $E'(u)$ against $\psi-\sum_i b_iU_i$. By symmetry and \eqref{sp-coercivity},
\[
\begin{aligned}
&E''\bigl({\textstyle\sum_l U_l}\bigr)
\bigl[{\textstyle\psi+\sum_i b_iU_i},\,{\textstyle\psi-\sum_i b_iU_i}\bigr]\\
&\qquad=E''\bigl({\textstyle\sum_l U_l}\bigr)[\psi,\psi]
-\sum_{i,j} b_ib_j E''\bigl({\textstyle\sum_l U_l}\bigr)[U_i,U_j]\\
&\qquad\ge 2c\bigl(\|\psi\|_{\dot H^1}^2+|\bm b|^2\bigr).
\end{aligned}
\]
For $\theta=\min\{1,p-1\}$, the map $E''$ is $\theta$-H\"older continuous on bounded subsets of $\dot H^1$ by Sobolev embedding and the corresponding continuity of $f\mapsto |f|^{p-1}$ from $L^{p+1}$ to $L^{n/2}$.
By Taylor's formula and \eqref{ent-smallness},
\[
\begin{aligned}
\Bigl\langle E'(u),\psi-\sum_i b_iU_i\Bigr\rangle
&\ge \Bigl\langle E'\bigl({\textstyle\sum_l U_l}\bigr),\psi-\sum_i b_iU_i\Bigr\rangle\\
&\quad+(2c-C\varepsilon_*^\theta)\bigl(\|\psi\|_{\dot H^1}^2+|\bm b|^2\bigr)\\
&\ge c\bigl(\|\psi\|_{\dot H^1}^2+|\bm b|^2\bigr)-C\zeta^2,
\end{aligned}
\]
where we used Young's inequality, the estimate on $E'(\sum_l U_l)$ and the smallness of $\varepsilon_*$.
On the other hand, \eqref{eq:residual-test} and $\|u\|_{p+1}\le C$ imply
\[
\left|\Bigl\langle E'(u),\psi-\sum_i b_iU_i\Bigr\rangle\right|
\le C\sqrt D\bigl(\|\psi\|_{\dot H^1}+|\bm b|\bigr).
\]
Combining the two estimates and applying Young's inequality, we obtain
\[
\|\psi\|_{\dot H^1}^2+|\bm b|^2\le C(D+\zeta^2).
\]
Taylor's formula and $\bigl|\sum_i b_i E''(\sum_l U_l)[\psi,U_i]\bigr|\le C\|\psi\|_{\dot H^1}|\bm b|$ also imply
\be\label{ent-energy-lower}
c\|\psi\|_{\dot H^1}^2-C(|\bm b|^2+\zeta^2)\le E(u)-E\bigl({\textstyle\sum_i U_i}\bigr)\le C\|\psi\|_{\dot H^1}^2-c|\bm b|^2+C\zeta^2.
\ee
By \eqref{ent-rough-velocity}, the preceding estimates and $\mci\le\zeta$,
\[
\left\|\sum_i\dot U_i\right\|_{\dot H^1}\le C\mcv\le C(\sqrt D+\zeta),\qquad
E(u)-E\bigl({\textstyle\sum_i U_i}\bigr)\le C(D+\zeta^2).
\]
Using the estimate on $E'(\sum_i U_i)$ and \eqref{eq:energy-dissipation-identity}, we obtain
\[
\begin{aligned}
\frac{\mathrm d}{\mathrm d\tau}\Bigl(E(u)-E\bigl({\textstyle\sum_i U_i}\bigr)\Bigr)
&=-D-\Bigl\langle E'\bigl({\textstyle\sum_i U_i}\bigr),\sum_i\dot U_i\Bigr\rangle\\
&\le-\tfrac12 D+C\zeta^2
\le-c_1\Bigl(E(u)-E\bigl({\textstyle\sum_i U_i}\bigr)\Bigr)+C\zeta^2
\end{aligned}
\]
for some $c_1>0$.
Since $0<\epsilon\zeta_n'(\epsilon)\le\zeta_n(\epsilon)$ on $(0,1)$, \eqref{ent-rough-velocity} implies $|\pp_\tau\log\zeta|\le C\mcv\le c_1/4$ for small $\varepsilon_*$.
For $A$ sufficiently large,
\[
\frac{\mathrm d}{\mathrm d\tau}
\left[e^{c_1\tau}\Bigl(E(u)-E\bigl({\textstyle\sum_i U_i}\bigr)-A\zeta^2\Bigr)\right]
\le e^{c_1\tau}(C-Ac_1/2)\zeta^2\le0.
\]
On a finite interval, the expression in brackets is nonpositive at $\tau_-$ by $\psi(\tau_-)=0$ and \eqref{ent-energy-lower}.
On an ancient interval, it tends to zero as $\tau\to-\infty$ since both energies and $\zeta$ are bounded.
In both cases $E(u)-E(\sum_i U_i)\le A\zeta^2$.
The first bound in \eqref{ent-energy-bound} follows from \eqref{ent-energy-lower}, and the second from \eqref{ent-rough-velocity} and $\zeta^2\le C\mci$.
\end{proof}

\subsection{Leading modulation equations and decay of the total interaction}
We define the \emph{corrected amplitudes} by
\be\label{ent-corrected-amplitude-definition}
\hb_i:=b_i+\frac{p\msC_0}{(p-1)\msS_0}\mci_i.
\ee
\begin{proposition}[Refined modulation equations]\label{ent-refined-modulation}
Fix $0<\delta<\min\{1,2/(n-2)\}$.
Consider either of the following cases.
\begin{enumerate}[label=\textup{(\alph*)}]
\item $u$ satisfies Assumption \ref{ass:ancient-flow}, with $k\ge2$ bubbles in Theorem \ref{thm:resolution-main}.
\item On $J=[\tau_-,\tau_+]$, the hypotheses of Proposition \ref{ent-pointwise-remainder} hold, including $\psi(\tau_-)=0$ and \eqref{ent-smallness}. Assume also that $|\bm b|\le\msA_b\mci$ on $J$ for some $\msA_b\ge0$.
\end{enumerate}
Then, for all sufficiently negative $\tau$ in \textup{(a)} and throughout $J$ in \textup{(b)},
\be\label{ent-pointwise-bound}
\|\psi\|_{\dot H^1}+\left\|u-\sum_iU_i\right\|_{\dot H^1}\le C\zeta_n(\mci),\qquad |\bm b|+\mcv\le C\mci.
\ee
Moreover, for $i=1,\ldots,k$,
\begin{align}
\dot\mu_i&=\frac{4\kappa}{(n-2)^2}\pp_{\mu_i}\mci+O(\mci^{1+\delta}), \label{ent-scale-equation}\\
\dot z_i&=\frac{4\kappa}{(n-2)^2}\lambda_i^2\nabla_{z_i}\mci+O(\lambda_i\mci^{1+\delta}), \label{ent-center-equation}\\
\dot{\hb}_i&=\frac{p-1}{p}\hb_i+O(\mci^{1+\delta}).\label{con-corrected-amplitudes}
\end{align}
The constants depend only on $n,k,\delta$ and, in \textup{(b)}, on $\msA_b$.
In \textup{(a)} we also have
\be\label{ent-quasistatic-amplitude} b_i=-\frac{p\msC_0}{(p-1)\msS_0}\mci_i+O(\mci^{1+\delta}).
\ee
\end{proposition}

\begin{proof}
In \textup{(a)}, $|\bm b|+\mci+\|\psi\|_{\dot H^1}\to0$ as $\tau\to-\infty$ by Theorem \ref{thm:resolution-main} and \eqref{sp-coordinate-distance}.
Thus Proposition \ref{ent-pointwise-remainder} applies in both cases.
By \eqref{ent-spatial-amplitude} and \eqref{ent-corrected-amplitude-definition},
\[
\dot{\hb}_i-\frac{p-1}{p}\hb_i
=\mcr_i^b+\frac{p\msC_0}{(p-1)\msS_0}\dot{\mci}_i.
\]
Since $|\dot{\mci}_i|\le C\mcv\mci$ by \eqref{ent-rough-velocity} and $\zeta_n(\mci)^2\le C_\delta\mci^{1+\delta}$, \eqref{ent-spatial-psi} and \eqref{ent-energy-bound} imply
\be\label{ent-uniform-error}
|\mcr_i^\mu|+|\bm{\mcr}_i^z|+
\left|\dot{\hb}_i-\frac{p-1}{p}\hb_i\right|
\le C_\delta\bigl(|\bm b|^2+\mci^{1+\delta}\bigr).
\ee

We next prove $|\bm b|\le C\mci$ in \textup{(a)}.
Put $\hat{\bm b}=(\hb_1,\ldots,\hb_k)$ and $Y=|\hat{\bm b}|/\mci^{1+\delta}$.
Since $|\bm b|\le|\hat{\bm b}|+C\mci$, \eqref{ent-uniform-error} yields
\[
\dot Y\ge\left(\frac{p-1}{p}-C_\delta|\hat{\bm b}|-(1+\delta)\frac{|\dot{\mci}|}{\mci}\right)Y-C_\delta
\quad\text{a.e.}
\]
Here $|\hat{\bm b}|+|\dot{\mci}|/\mci\to0$ as $\tau\to-\infty$ by \eqref{ent-rough-velocity}.
For $\tau\le\tau_*$ sufficiently negative, $\dot Y\ge\frac{p-1}{2p}Y-C_\delta$. Hence
\[
Y(\tau)\le e^{-\frac{p-1}{2p}(\tau_*-\tau)}Y(\tau_*)+C_\delta .
\]
With $\tau_*$ fixed, the first term tends to zero as $\tau\to-\infty$, so $Y$ is bounded by a constant depending only on $n,k,\delta$ for all sufficiently negative $\tau$. This proves \eqref{ent-quasistatic-amplitude} and hence $|\bm b|\le C\mci$.

In either case, \eqref{ent-pointwise-bound} follows from \eqref{ent-energy-bound} and $\|u-\sum_i U_i\|_{\dot H^1}\le\|\psi\|_{\dot H^1}+C|\bm b|$.
The equations follow from \eqref{ent-spatial-amplitude}--\eqref{ent-spatial-center} and \eqref{ent-uniform-error}, since $\msC_0/(p\msT_n)=4\kappa/(n-2)^2$ by \eqref{eq:dynamic-constants} and \eqref{int-tangent-mass}.
\end{proof}

For an ancient solution, take the modulated parameters as reference in Lemma \ref{lem:general-projection}.
By \eqref{sp-coordinate-distance} the projected parameters already lie in the uniqueness neighborhood with the original labeling.
Thus \eqref{ent-pointwise-bound} and \eqref{eq:general-projection-estimate} imply, for all sufficiently negative $\tau$,
\be\label{eq:common-gauge-comparison}
\max_i\left(\left|\log\frac{\wtlambda_i}{\lambda_i}\right|+\frac{|\wtzsmall_i-z_i|}{\lambda_i}\right)+\left\|u-\sum_iU_{\wtlambda_i,\wtzsmall_i}\right\|_{\dot H^1}\le C\zeta_n(\mci).
\ee
Since $\log q_{ij}$ has bounded hyperbolic gradient, the total interaction of the projected bubbles is $\mci(1+O(\zeta_n(\mci)))$, where $\mci$ is evaluated at the modulated parameters.

Write $\grad$ for the gradient with respect to $g_{\HH}$ or its product metric.
In either case of Proposition \ref{ent-refined-modulation}, $\grad_{\bm\Theta_i}=\lambda_i^2\nabla_{\bm\Theta_i}$ and $\dot\lambda_i=\lambda_i\dot\mu_i$ allow us to write \eqref{ent-scale-equation}--\eqref{ent-center-equation} as
\be\label{eq:parameter-gradient} \pp_\tau\bm\Theta_i=\frac{4\kappa}{(n-2)^2}\grad_{\bm\Theta_i}\mci+\bm{\mcr}_i,\qquad |\bm{\mcr}_i|_{g_{\HH}}\le C\mci^{1+\delta}.
\ee
Indeed, $\bm{\mcr}_i=\lambda_i(\mcr_i^\mu,\bm{\mcr}_i^z)$ and $|V|_{g_{\HH}}=\lambda_i^{-1}|V|_{\mathrm{Euc}}$ at $\bm\Theta_i$.
By the conformal invariance of \eqref{sp-nonlinear-orth}, \eqref{eq:parameter-gradient} holds in every fixed stereographic chart with the same error bound.

\begin{proposition}[Interaction rate]\label{prop:common-interaction-rate}
There exist $c,C>0$, depending only on $n,k$, such that whenever $\min_{i\ne j}d_{\HH}(\bm\Theta_i,\bm\Theta_j)\ge1$,
\be\label{eq:interaction-gradient-bound} 0<c\mci\le|\grad\mci|\le C\mci.
\ee
For the modulated parameters of an ancient solution satisfying Assumption \ref{ass:ancient-flow}, fix $0<\delta<\min\{1,2/(n-2)\}$.
For all sufficiently negative $\tau$, with positive comparison constants depending only on $n,k,\delta$,
\be\label{eq:common-inverse-time} \mci(\tau)\simeq |\tau|^{-1},\qquad |\bm{\mcr}_i(\tau)|_{g_{\HH}}\le C|\tau|^{-1-\delta}.
\ee
\end{proposition}
\begin{proof}
By \eqref{eq:pair-interaction-definition}, $|\grad_{\bm\Theta_i}q_{ij}|_{g_{\HH}}=((n-2)/2)q_{ij}\tanh d_{\HH}(\bm\Theta_i,\bm\Theta_j)$, since the hyperbolic distance from $\bm\Theta_j$ has unit gradient at $\bm\Theta_i\ne\bm\Theta_j$.
Summing over $i<j$, we obtain $|\grad\mci|\le C\mci$.
Order the scales so that $\lambda_1\le\cdots\le\lambda_k$.
For $i<j$, the distance assumption implies $\lambda_i^2+\lambda_j^2+|z_i-z_j|^2\ge2\lambda_i\lambda_j\cosh1$.
Using $\lambda_i\le\lambda_j$ and differentiating \eqref{eq:pair-interaction-definition}, we obtain
\[
\pp_{\mu_i}q_{ij}\ge\frac{n-2}{2}\bigl(1-\frac{1}{\cosh1}\bigr)q_{ij},\qquad
(\pp_{\mu_i}+\pp_{\mu_j})q_{ij}
=(n-2)q_{ij}\frac{|z_i-z_j|^2}{\lambda_i^2+\lambda_j^2+|z_i-z_j|^2}\ge0.
\]
Consequently, for $i<j$,
\[
(k-i)\pp_{\mu_i}q_{ij}+(k-j)\pp_{\mu_j}q_{ij}
=(j-i)\pp_{\mu_i}q_{ij}+(k-j)(\pp_{\mu_i}+\pp_{\mu_j})q_{ij}\ge cq_{ij}.
\]
Summing over $i<j$ and using $|\pp_{\mu_i}|_{g_{\HH}}=1$, we obtain
\[
c\mci\le\sum_{i=1}^k(k-i)\pp_{\mu_i}\mci
\le C_k|\grad\mci|.
\]

By \eqref{eq:parameter-gradient} and \eqref{eq:interaction-gradient-bound},
\[
\pp_\tau\mci=\frac{4\kappa}{(n-2)^2}|\grad\mci|^2+O(\mci^{2+\delta}),\qquad c\mci^2\le\pp_\tau\mci\le C\mci^2.
\]
Integrating $c\le-\pp_\tau(\mci^{-1})\le C$ from $\tau$ to a fixed later time and using \eqref{eq:parameter-gradient} proves \eqref{eq:common-inverse-time}.
\end{proof}

\begin{corollary}[Eigenvalue and curvature bounds]\label{cor:curvature-rate}
Suppose that Assumption \ref{ass:ancient-flow} holds and that $k\ge2$. Then for all sufficiently negative $t$,
\[
\gamma_{k-1}(\wtg(\tau))\le C|\tau|^{-1},\qquad
(-t)\|\Rm_{g(t)}\|_{L^\infty(g(t))}\ge c|\tau|^{\frac2{n-2}}.
\]
\end{corollary}
\begin{proof}
For the modulated bubbles, \eqref{ent-pointwise-bound} and \eqref{eq:common-inverse-time} yield
\[
\mci+\left\|u-\sum_i U_i\right\|_{\dot H^1}^2\le C\bigl(\mci+\zeta_n(\mci)^2\bigr)\le C|\tau|^{-1}.
\]
The result follows from Proposition \ref{prop:multi-bubble-type-II} and $\wtg=[\msc_Y(-t)]^{-1}g(t)$.
\end{proof}

\begin{remark}\label{rem:parabolic-elliptic-stability}
By \eqref{ent-pointwise-bound} and \eqref{eq:common-inverse-time}, $\|u(\tau)-\sum_i U_i(\tau)\|_{\dot H^1}\le C\zeta_n(|\tau|^{-1})$ for all sufficiently negative $\tau$.
The same function $\zeta_n$ appears in the sharp elliptic stability estimates for Struwe's decomposition.
If $f$ is sufficiently close in $\dot H^1$ to a sum of $k$ weakly interacting bubbles, its $\dot H^1$ distance to the set of sums of $k$ bubbles is at most $C\zeta_n(\|\Delta f+|f|^{p-1}f\|_{\dot H^{-1}})$.
See \cite[Theorem 3.3]{FigalliGlaudo} for $3\le n\le5$ and \cite[Theorems 1.4 and 1.5]{DengSunWei} for $n\ge6$.
\end{remark}

\section{Proofs of Theorems \ref{thm:radial-main} and \ref{thm:separated-main}}\label{sec:backward-dynamics}
We write $s=\log(-\tau)$, so that $s\to\infty$ as $\tau\to-\infty$, and use a prime for differentiation with respect to $s$.

\subsection{Scale asymptotics of radial towers}\label{sec:type-II-proof}

\begin{proof}[Proof of Theorem \ref{thm:radial-main}]

\medskip\noindent\textbf{Step 1. Modulation of the adjacent scale ratios.}
The projected centers vanish by Theorem \ref{thm:resolution-main}. Rotational invariance and local uniqueness in Proposition \ref{sp-coordinates} imply $z_j=0$ for the modulated bubbles as well. By \eqref{sp-coordinate-distance}, $\lambda_j/\lambda_{j+1}\to0$ as $\tau\to-\infty$ for $1\le j<k$.
With $\mu_j=\log\lambda_j$, we set
\[
\rho_j=\left(\frac{\lambda_j}{\lambda_{j+1}}\right)^{\frac{n-2}{2}},\qquad \rho_0=0,\quad\rho_k=0,\qquad \rho_{ij}=\prod_{i'=i}^{j-1}\rho_{i'}\quad\text{for }i<j.
\]
Fix $0<\delta<\min\{1,2/(n-2)\}$.
For $i<j$, \eqref{eq:pair-interaction-definition} reads
\[
q_{ij}=\rho_{ij}(1+\rho_{ij}^{\frac4{n-2}})^{-\frac{n-2}2},\qquad
\frac{2}{n-2}\pp_{\mu_i}q_{ij}
=-\frac{2}{n-2}\pp_{\mu_j}q_{ij}
=\rho_{ij}+O\bigl(\rho_{ij}^{1+\frac4{n-2}}\bigr).
\]
Since $\mci\simeq\sum_{j=1}^{k-1}\rho_j$ and $\sum_{j-i\ge2}\rho_{ij}=O(\mci^2)$,
\[
\frac{2}{n-2}\pp_{\mu_j}\mci
=\rho_j-\rho_{j-1}+O(\mci^{1+\delta}),\qquad 1\le j\le k.
\]
By \eqref{ent-scale-equation} and \eqref{eq:common-inverse-time},
\be\label{eq:scale-dynamic}
\dot\mu_j=\frac{2\kappa}{n-2}(\rho_j-\rho_{j-1})+O_\delta(\mci^{1+\delta}),\qquad
\mci^{1+\delta}=O_\delta(|\tau|^{-1-\delta}).
\ee

\medskip\noindent\textbf{Step 2. Asymptotics of the scale ratios.}
For $0\le j\le k$, let $y_j(s)=\kappa e^s\rho_j(-e^s)$ and $y_j^*=j(k-j)/2$.
Subtracting consecutive equations in \eqref{eq:scale-dynamic} and using $\log\rho_j=\frac{n-2}{2}(\mu_j-\mu_{j+1})$, we obtain
\be\label{eq:rescaled-lv}
y'_j=y_j\bigl(1-2y_j+y_{j-1}+y_{j+1}+O(e^{-\delta s})\bigr),\qquad 1\le j<k.
\ee
For $1\le j<k$ the ratios $\widehat y_j=y_j^*/y_j$ satisfy
\[
\widehat y'_j=-\widehat y_j+\widehat y_j(2y_j-y_{j-1}-y_{j+1})+O(e^{-\delta s}\widehat y_j).
\]
If $\widehat y_j=\max_{1\le i<k}\widehat y_i$, then $\widehat y_j y_{j\pm1}\ge y_{j\pm1}^*$, with equality when $j\pm1\in\{0,k\}$. Hence
\[
\widehat y_j(2y_j-y_{j-1}-y_{j+1})\le 2y_j^*-y_{j-1}^*-y_{j+1}^*=1.
\]
At a minimum the inequality is reversed. The locally Lipschitz function $B(s)=\max_{1\le j<k}|\widehat y_j(s)-1|$ therefore satisfies
\[
B'\le -B+Ce^{-\delta s}(1+B)\qquad\text{a.e.}
\]
For sufficiently large $s$,
\[
B'+\frac{1+\delta}{2}B\le Ce^{-\delta s}.
\]
Since $(1+\delta)/2>\delta$, it follows that $B(s)=O(e^{-\delta s})$. Returning to $\tau$, we obtain
\be\label{eq:rho-asymptotics}
\rho_j(\tau)=\frac{j(k-j)}{2\kappa|\tau|}\bigl(1+O(|\tau|^{-\delta})\bigr)\qquad\text{as }\tau\to-\infty.
\ee

\medskip\noindent\textbf{Step 3. Recovery of the scales.}
Summing \eqref{eq:scale-dynamic} and using $\rho_0=\rho_k=0$, we find
\[
\frac{\mathrm d}{\mathrm d\tau}\left(\frac1k\sum_{j=1}^k\mu_j\right)
=O_\delta(|\tau|^{-1-\delta})\qquad\text{as }\tau\to-\infty.
\]
The right-hand side is integrable at $-\infty$, so
\be\label{eq:collective-scale-tail}
\frac1k\sum_{j=1}^k\mu_j=\log L+O(|\tau|^{-\delta}),
\ee
where $L=\lim_{\tau\to-\infty}(\prod_{j=1}^k\lambda_j)^{1/k}>0$.
By \eqref{eq:Gamma-explicit}, $\prod_j\Gamma_j=1$ and $(\Gamma_j/\Gamma_{j+1})^{(n-2)/2}=j(k-j)/(2\kappa)$.
It follows from \eqref{eq:rho-asymptotics} and \eqref{eq:collective-scale-tail} that the mean and all successive differences of
\[
\log\frac{\lambda_j}{L\Gamma_j|\tau|^{\frac{2j-k-1}{n-2}}},\qquad j=1,\ldots,k,
\]
are $O(|\tau|^{-\delta})$. Each logarithm has the same bound, proving \eqref{eq:lambda-main} with $\nu=\delta$.
By \eqref{eq:common-gauge-comparison}, the projected scales $\wtlambda_j$ have the same asymptotics since $\zeta_n(\mci)=O(|\tau|^{-\delta})$.
The profile estimate follows from \eqref{dyn-bubble-lipschitz} and \eqref{ent-pointwise-bound}.
\end{proof}

\subsection{Balance equations for the limiting parameters}\label{sec:balanced-configurations}
For distinct points $p_1,\ldots,p_k\in\R^n$, $k\ge2$, the equations \eqref{eq:balance} with $L_i=e^{2w_i/(n-2)}$ are the critical point equations of
\be\label{dyn-scale-potential}
\Phi(\bm w):=\kappa\sum_{i<j}\frac{e^{w_i+w_j}}{|p_i-p_j|^{n-2}}-\frac12\sum_iw_i.
\ee

\begin{proposition}[Critical points and Hessian of $\Phi$]\label{con-scale-spectrum}
For $k\ge3$, $\Phi$ is strictly convex and coercive, and its unique critical point $\bm w_*$ determines the unique positive solution of \eqref{eq:balance} via $L_i=e^{2w_{*,i}/(n-2)}$.
For $k=2$, the critical points form the line
\[
w_1+w_2=\log\frac{|p_1-p_2|^{n-2}}{2\kappa},
\]
which corresponds to \eqref{eq:two-product}.
At a critical point $\bm w_*$, the Hessian $D^2\Phi(\bm w_*)$ is positive definite for $k\ge3$.
For $k=2$, its positive eigenspace is $\operatorname{span}\{(1,1)\}$ and its kernel is $\operatorname{span}\{(1,-1)\}$.
\end{proposition}
\begin{proof}
We have
\[
\Phi(\bm w)=\sum_{i<j} f_{ij}(w_i+w_j),\qquad
f_{ij}(x)=\kappa |p_i-p_j|^{2-n}e^x-\frac{x}{2(k-1)}.
\]
Each $f_{ij}(x)$ tends to infinity as $|x|\to\infty$, and
\be\label{eq:scale-potential-hessian}
D^2\Phi(\bm w)[\bm\eta,\bm\eta]=\sum_{i<j} f_{ij}''(w_i+w_j)(\eta_i+\eta_j)^2,\qquad f_{ij}''>0.
\ee
For $k\ge3$ the map $\bm w\mapsto(w_i+w_j)_{i<j}$ is injective, since
\[
2w_i=(w_i+w_j)+(w_i+w_{j'})-(w_j+w_{j'})
\]
for distinct $i,j,j'$. Hence $\Phi$ is coercive with positive definite Hessian and has a unique minimizer.

For $k=2$, $f_{12}$ has its minimum at $x=\log(|p_1-p_2|^{n-2}/(2\kappa))$. At this point $f_{12}''(x)=1/2$, so \eqref{eq:scale-potential-hessian} yields the stated eigenspaces.
\end{proof}

\medskip
Fix $m\ge2$ distinct points $p_1,\ldots,p_m\in\R^n$.
For $\bm\Theta=(\lambda,z)\in\HH^{n+1}$ and $\bm w\in\R^m$, we define
\be\label{loc-background-potential}
\mfb_{p_i}(\lambda,z):=\log\frac{\lambda^2+|z-p_i|^2}{\lambda},\quad
\mfF:=\sum_{i=1}^m\mfb_{p_i},\quad
\Psi(\bm\Theta,\bm w):=\kappa\sum_{i=1}^me^{w_i-\frac{n-2}{2}\mfb_{p_i}(\bm\Theta)}-\sum_{i=1}^mw_i.
\ee
Here $\mfb_{p_i}$ is the \emph{Busemann function} of the ray $\mfa\mapsto(e^{-\mfa},p_i)$,
\[
\mfb_{p_i}(\bm\Theta)=\lim_{\mfa\to\infty}\bigl(d_{\HH}(\bm\Theta,(e^{-\mfa},p_i))-\mfa\bigr).
\]
On $\HH^{n+1}\times\R^m$, we use the product metric
\[
G:=\frac{(n-2)^2}{4}\,g_{\HH}+\sum_{i=1}^m(\mathrm dw_i)^2.
\]

\begin{proposition}[Critical points and Hessian of $\Psi$]\label{con-bg-saddle}
\begin{enumerate}[label=\textup{(\roman*)},ref=\textup{(\roman*)}]
\item\label{lem:background-potential} A point $\bm\Theta_*=(\lambda_*,z_*)$ is critical for $\mfF$ if and only if it solves \eqref{eq:background-balance}.
The critical points $X_*=(\bm\Theta_*,\bm w_*)$ of $\Psi$ are in one-to-one correspondence with the critical points $\bm\Theta_*$ of $\mfF$ via
\be\label{con-bg-equilibrium}
w_{*,i}=\frac{n-2}{2}\mfb_{p_i}(\bm\Theta_*)-\log\kappa,\qquad
L_i=e^{\frac{2w_{*,i}}{n-2}}
=\kappa^{-\frac2{n-2}}\frac{\lambda_*^2+|p_i-z_*|^2}{\lambda_*}.
\ee
For $m\ge3$, $\Psi$ has a unique critical point.
For $m=2$, \eqref{con-bg-equilibrium} describes $\operatorname{Crit}(\Psi)$ as a graph over the geodesic \eqref{eq:background-geodesic} joining the boundary points $(0,p_1)$ and $(0,p_2)$.
\item\label{con-bg-hessian-part} At each critical point $X_*$, let $\msA$ be the self-adjoint operator associated with $\operatorname{Hess}_G\Psi(X_*)$.
It has exactly $m$ positive eigenvalues, counted with multiplicity, and its smallest positive eigenvalue is $1$.
Moreover,
\[
\ker\msA=T_{X_*}\operatorname{Crit}(\Psi).
\]
\end{enumerate}
\end{proposition}
\begin{proof}
\textup{(i)}\enspace In the coordinates $\widehat w_i=w_i-\frac{n-2}{2}\mfb_{p_i}(\bm\Theta)+\log\kappa$,
\[
\Psi=\sum_{i=1}^m(e^{\widehat w_i}-\widehat w_i)-\frac{n-2}{2}\mfF(\bm\Theta)+m\log\kappa.
\]
Thus $X_*$ is critical if and only if $\widehat w_i=0$ for all $i$ and $\grad_{\HH}\mfF(\bm\Theta_*)=0$.
Solving $\widehat w_i=0$ for $w_{*,i}$ yields \eqref{con-bg-equilibrium}.
The gradient follows by differentiation. For the Hessian we apply the potential formula of Cantarella and Schumacher \cite[Section 5.1]{CantarellaSchumacher} to a point mass and transfer it to the upper half-space model. With our sign convention,
\be\label{bg-busemann-gradient}
\begin{gathered}
\grad_{\HH}\mfb_{p_i}
=\lambda\left(\frac{\lambda^2-|z-p_i|^2}{\lambda^2+|z-p_i|^2},\frac{2\lambda(z-p_i)}{\lambda^2+|z-p_i|^2}\right),\\
|\grad_{\HH}\mfb_{p_i}|_{g_{\HH}}=1,\qquad
\operatorname{Hess}_{\HH}\mfb_{p_i}=g_{\HH}-\mathrm d\mfb_{p_i}\otimes\mathrm d\mfb_{p_i}.
\end{gathered}
\ee
Summing the gradients in \eqref{bg-busemann-gradient}, we see that $\grad_{\HH}\mfF=0$ is equivalent to \eqref{eq:background-balance}.

For $m\ge3$, the sum of the signed distances to horospheres based at the distinct points $(0,p_i)$ has a unique minimum by \cite[Lemma 2]{Springborn}. This sum agrees with $\mfF$ up to a constant.
By \eqref{bg-busemann-gradient}, each summand has nonnegative Hessian with kernel the line toward its endpoint. No geodesic has three distinct endpoints, so $\operatorname{Hess}_{\HH}\mfF$ is positive definite everywhere. This proves uniqueness of the critical point.

For $m=2$, $-\grad_{\HH}\mfb_{p_i}$ is the unit tangent to the ray toward $(0,p_i)$.
The two gradients cancel precisely on the geodesic \eqref{eq:background-geodesic} joining $(0,p_1)$ and $(0,p_2)$.

In the coordinates $\hx=(x-z_*)/\lambda_*$, the round metric determined by $U_{\lambda_*,z_*}$ is $U_{1,0}^{p-1}|\mathrm d\hx|^2$, and the normalized concentration points have spherical coordinates
\[
\hP_i=\pi^{-1}\!\left(\frac{p_i-z_*}{\lambda_*}\right)
=\left(\frac{2\lambda_*(p_i-z_*)}{\lambda_*^2+|p_i-z_*|^2},
\frac{|p_i-z_*|^2-\lambda_*^2}{\lambda_*^2+|p_i-z_*|^2}\right).
\]
Thus, \eqref{eq:background-balance} is equivalent to $\sum_i\hP_i=0$.
In particular, $\hP_2=-\hP_1$ when $m=2$.

\medskip\noindent \textup{(ii)}\enspace To count the signs of the eigenvalues, we use the coordinates $(\bm\Theta,\widehat{\bm w})$, in which the second variation at $X_*$ is
\[
-\frac{n-2}{2}\operatorname{Hess}_{\HH}\mfF(\bm\Theta_*)\oplus\Id_m.
\]
For $m\ge3$, the first block is negative definite. For $m=2$, its kernel is the tangent line to \eqref{eq:background-geodesic} by \eqref{bg-busemann-gradient}. Thus $\msA$ has exactly $m$ positive eigenvalues and $\ker\msA=T_{X_*}\operatorname{Crit}(\Psi)$.

The change of coordinates preserves the signature of the quadratic form.
To estimate the eigenvalues of $\msA$, we return to the product metric $G$ in the original coordinates $(\bm\Theta,\bm w)$.
Since $\widehat w_i(X_*)=0$, differentiation of $\widehat w_i$ in the direction $(\bm\xi,\bm\eta)$ gives
\[
\begin{aligned}
&\operatorname{Hess}_G\Psi(X_*)[(\bm\xi,\bm\eta),(\bm\xi,\bm\eta)]\\
&\qquad=\sum_{i=1}^m\left(\eta_i-\frac{n-2}{2}\,\mathrm d\mfb_{p_i}(\bm\Theta_*)[\bm\xi]\right)^2
-\frac{n-2}{2}\operatorname{Hess}_{\HH}\mfF(\bm\Theta_*)[\bm\xi,\bm\xi].
\end{aligned}
\]
For $\bm\xi=0$ the right-hand side equals $|\bm\eta|^2=G((0,\bm\eta),(0,\bm\eta))$.
Thus the Rayleigh quotient is one on this $m$-dimensional subspace, and the min--max principle implies that all $m$ positive eigenvalues are at least one.
For $\mone=(1,\ldots,1)$ and any tangent vector $(\bm{\xi},\bm\eta)$,
\[
\operatorname{Hess}_G\Psi(X_*)[(0,\mone),(\bm{\xi},\bm\eta)]
=\sum_i\eta_i-\frac{n-2}{2}\,\mathrm d\mfF(\bm\Theta_*)[\bm{\xi}]
=G((0,\mone),(\bm{\xi},\bm\eta)).
\]
Thus $\msA(0,\mone)=(0,\mone)$, proving equality.
\end{proof}

\subsection{Localization when the centers are separated along a sequence}\label{sec:euclidean-localization}
Throughout this subsection, let $u$ satisfy Assumption \ref{ass:ancient-flow}, and let $k\ge2$ be the number of bubbles in Theorem \ref{thm:resolution-main}.
Fix $0<\delta<\min\{1,2/(n-2)\}$.
For all sufficiently negative $\tau$, we use the modulated parameters of Proposition \ref{sp-coordinates}.
We use the gradient equation \eqref{eq:parameter-gradient} with $\mci\simeq|\tau|^{-1}$ and $|\bm{\mcr}_i|_{g_{\HH}}\le C|\tau|^{-1-\delta}$ by \eqref{eq:common-inverse-time}.
Here $c,C>0$ may depend on $n,k,\msM,\delta,u$ and, under \eqref{eq:SC}, on $\msK_\sharp,\msd_\sharp$. Constants in Euclidean coordinates may also depend on the chosen stereographic pole.

Recall the hyperboloid coordinates $(\mct_i,\bm Y_i)$ and the spherical profile in \eqref{sph-stereographic}--\eqref{sph-profile-identity}.
Write $\vrh_i=d_{\HH}((1,0),\bm\Theta_i)=\arsinh|\bm Y_i|$ for the hyperbolic distance from $(1,0)$.
We define the \emph{spherical scale} by $\Lambda_i:=(\mct_i+|\bm Y_i|)^{-1}=e^{-\vrh_i}\in(0,1]$.
For $\Lambda_i<1$, set $\varsigma_i=\bm Y_i/|\bm Y_i|\in\Ss^n$.
Since $\mct_i=\cosh\vrh_i$ and $|\bm Y_i|=\sinh\vrh_i$, the maximum is $\msK_n\Lambda_i^{-\frac{n-2}{2}}$.
For $\Lambda_i<1$ it is attained only at $\varsigma_i$, and for $\Lambda_i=1$ the bubble is constant.
For $\omega,\omega'\in\Ss^n$, we define the \emph{chordal distance} by
\[ \delta_{\ch}(\omega,\omega')=|\omega-\omega'|=2\sin\!\left(\frac{d_{g_0}(\omega,\omega')}2\right). \]

Let $\widetilde\vrh_i$ be the hyperbolic distance from $(1,0)$ to the projected parameters $(\wtlambda_i,\wtzsmall_i)$ in \eqref{eq:general-hilbert-orthogonality}.
The triangle inequality and \eqref{eq:common-gauge-comparison} imply
\[
\left|\widetilde\vrh_i-\vrh_i\right|
\le d_{\HH}\bigl(\bm\Theta_i,(\wtlambda_i,\wtzsmall_i)\bigr)
\le C\zeta_n(\mci)\to0\quad\text{as }\tau\to-\infty.
\]
If $\Lambda_i\le1/2$, then $\vrh_i\ge\log 2$, so for all sufficiently negative $\tau$ the projected center $\wtp_i$ is defined and
$\sinh\widetilde\vrh_i\simeq\sinh\vrh_i=(1-\Lambda_i^2)/(2\Lambda_i)\simeq\Lambda_i^{-1}$.
By the hyperbolic law of cosines and the preceding estimate,
\[
\begin{aligned}
&\sinh\vrh_i\,\sinh\widetilde\vrh_i\,\delta_{\ch}(\varsigma_i,\wtp_i)^2\\
&\quad=2\left[\cosh d_{\HH}\bigl(\bm\Theta_i,(\wtlambda_i,\wtzsmall_i)\bigr)
-\cosh(\vrh_i-\widetilde\vrh_i)\right]\le C\zeta_n(\mci)^2.
\end{aligned}
\]
Consequently,
\be\label{eq:spherical-gauge-comparison}
\delta_{\ch}(\varsigma_i,\wtp_i)\le C\Lambda_i\zeta_n(\mci)\quad\text{for }\Lambda_i\le\tfrac12.
\ee

We denote the hyperbolic distance between the $i$th and $j$th bubble parameters by $\vrh_{ij}=d_{\HH}(\bm\Theta_i,\bm\Theta_j)$.

\begin{lemma}[Limits of the two spherical centers]\label{lem:two-profile-separation}
Suppose that Assumption \ref{ass:ancient-flow} holds and that $k=2$.
There exist distinct $P_1,P_2\in\Ss^n$ such that both projected spherical bubbles concentrate and their centers satisfy
\be\label{eq:two-profile-uniform-separation}
\wtp_i(\tau)\to P_i\qquad\text{as }\tau\to-\infty\quad\text{for }i=1,2.
\ee
In particular, \eqref{eq:SC} holds.
The hyperbolic midpoints of the modulated pair and of the projected pair converge as $\tau\to-\infty$ to the same point $\bm\Theta_{c,*}=(\lambda_c,z_c)$.
In the fixed coordinates $\hx=(x-z_c)/\lambda_c$, the limiting spherical centers $\hP_i$ satisfy $\hP_1+\hP_2=0$, and the ratio of the two spherical scales tends to one as $\tau\to-\infty$.
\end{lemma}
\begin{proof}
Let $\bm\Theta_c(\tau)$ denote the midpoint of the geodesic segment joining $\bm\Theta_1(\tau)$ and $\bm\Theta_2(\tau)$.
Since $q_{12}=(2\cosh\vrh_{12})^{-(n-2)/2}=\mci\simeq|\tau|^{-1}$, we have $\vrh_{12}\to\infty$ as $\tau\to-\infty$.
By \eqref{eq:parameter-gradient}, the leading velocity of $\bm\Theta_i$ is $-2\kappa q_{12}\tanh(\vrh_{12})\,\grad_{\bm\Theta_i}\vrh_{12}/(n-2)$ for $i=1,2$.
These terms move $\bm\Theta_1$ and $\bm\Theta_2$ toward each other at the same speed along their geodesic, fixing its midpoint.
With $\bm\Theta_1$ fixed, the midpoint map sends $(r,\omega)$ to $(r/2,\omega)$ in polar coordinates about $\bm\Theta_1$.
Its differential has norm at most $1/2$ since the polar metric is $\mathrm dr^2+\sinh^2r\,g_0$ and $\sinh(r/2)\le(\sinh r)/2$.
The same estimate holds with $\bm\Theta_2$ fixed.
Hence,
\[
|(\bm\Theta_c)_\tau|_{g_{\HH}}
\le\frac12\bigl(|\bm{\mcr}_1|_{g_{\HH}}+|\bm{\mcr}_2|_{g_{\HH}}\bigr)
\le C|\tau|^{-1-\delta},\qquad
\int_{-\infty}^{\tau}|(\bm\Theta_c)_{\tau'}|_{g_{\HH}}\,\mathrm d\tau'\le C|\tau|^{-\delta}.
\]
By completeness of $\HH^{n+1}$, $\bm\Theta_c(\tau)\to\bm\Theta_{c,*}=(\lambda_c,z_c)$ as $\tau\to-\infty$, with $d_{\HH}(\bm\Theta_c(\tau),\bm\Theta_{c,*})\le C|\tau|^{-\delta}$.

The fixed change of coordinates $\hx=(x-z_c)/\lambda_c$ takes $\bm\Theta_{c,*}$ to $(1,0)$ in parameter space.
In these coordinates, we again write $\vrh_i,\Lambda_i,\varsigma_i$ for the distance from $(1,0)$, the spherical scale, and the direction, respectively.
By the triangle inequality,
\[
\left|\vrh_i-\frac{\vrh_{12}}{2}\right|\le d_{\HH}(\bm\Theta_c(\tau),\bm\Theta_{c,*})=o(1)\qquad\text{as }\tau\to-\infty.
\]
Thus, as $\tau\to-\infty$, $\Lambda_1/\Lambda_2\to1$ and $\Lambda_i\simeq e^{-\vrh_{12}/2}\simeq|\tau|^{-1/(n-2)}$ for $i=1,2$.
The polar metric and \eqref{eq:parameter-gradient} imply $|(\varsigma_i)_\tau|_{g_0}\le |(\bm\Theta_i)_\tau|_{g_{\HH}}/\sinh\vrh_i\le C|\tau|^{-1-1/(n-2)}$, so $\varsigma_i(\tau)\to\hP_i$ as $\tau\to-\infty$ for some $\hP_i\in\Ss^n$.
Applying the hyperbolic law of cosines to the triangle with side lengths $\vrh_1,\vrh_2,\vrh_{12}$, we obtain
\[
\frac{|\varsigma_1-\varsigma_2|^2}{4}
=\frac{\cosh\vrh_{12}-\cosh(\vrh_1-\vrh_2)}{2\sinh\vrh_1\sinh\vrh_2}\to1\qquad\text{as }\tau\to-\infty.
\]
Consequently, $\hP_1+\hP_2=0$.

As $\tau\to-\infty$, \eqref{eq:common-gauge-comparison} and the half-space metric imply $d_{\HH}\bigl(\bm\Theta_i,(\wtlambda_i,\wtzsmall_i)\bigr)=o(1)$ for each $i$.
Since the midpoint map is $1/2$-Lipschitz in each argument, the projected midpoint also converges to $\bm\Theta_{c,*}$.
The radial distances change by $o(1)$, and $\Lambda_i\to0$ allows us to apply \eqref{eq:spherical-gauge-comparison} to conclude that $\wtp_i\to\hP_i$ in these coordinates.
In hyperbolic polar coordinates, as $\tau\to-\infty$, $\vrh_i\to\infty$ and $\varsigma_i\to\hP_i$ mean that $\bm\Theta_i$ tends to $\hP_i$ on the ideal boundary.
The inverse isometry carries these two distinct limits to the limiting spherical centers $P_1,P_2$ in the original chart.
\end{proof}

\begin{lemma}[Separation for three bubbles]\label{lem:three-profile-separation}
If $k=3$, there exist $\msK_\sharp>\msK_n$ and $\msd_\sharp>0$ such that the inequality in \eqref{eq:SC} holds at every sufficiently negative time $\tau$.
\end{lemma}
\begin{proof}
We first prove that $\mci_i\simeq e^{-s}$ for each $i=1,2,3$. By \eqref{eq:pair-interaction-definition}--\eqref{eq:total-interaction-definition} and \eqref{eq:common-inverse-time},
\[
q_{12}+\mci_3=\mci\simeq e^{-s},\qquad
\vrh_{ij}\ge\frac{2s}{n-2}-C\quad(i\ne j).
\]
Since $\tau=-e^s$, equation \eqref{eq:parameter-gradient} becomes
\[
\bm\Theta_i'=\frac{2\kappa e^s}{n-2}\sum_{j\ne i}q_{ij}\tanh\vrh_{ij}\,\grad_{\bm\Theta_i}\vrh_{ij}+O(e^{-\delta s}),
\]
with the error measured in $g_{\HH}$. The distance has unit gradient in each variable. Thus the terms involving $q_{12}$ contribute to $\vrh_{12}'$ through both variables, and to $\vrh_{13}'$ and $\vrh_{23}'$ through only one. Using
\[
(\log q_{ij})'=-\frac{n-2}{2}\tanh\vrh_{ij}\,\vrh_{ij}',\qquad
1-\tanh^2\vrh_{12}=O(e^{-4s/(n-2)}),
\]
we obtain
\[
\begin{aligned}
(\log q_{12})'&=-2\kappa e^s q_{12}+O(e^s\mci_3+e^{-\delta s}),\\
(\log q_{i3})'&\ge-\kappa e^s q_{12}-C(e^s\mci_3+e^{-\delta s})\qquad(i=1,2).
\end{aligned}
\]
Since $\mci_3=q_{13}+q_{23}$, its logarithmic derivative is a weighted average of those of $q_{13}$ and $q_{23}$. Hence
\[
\frac{\mathrm d}{\mathrm ds}\log\frac{\mci_3}{q_{12}}
\ge\kappa e^s q_{12}-C(e^s\mci_3+e^{-\delta s}).
\]
For large $s$, whenever $\mci_3/q_{12}$ is sufficiently small, $e^s q_{12}\ge c$ and the right-hand side is bounded below by a positive constant. The ratio must therefore reach a fixed positive threshold if initially below it and cannot cross it from above. This proves $\mci_3\simeq e^{-s}$ and, by symmetry, the same estimate for $\mci_1$ and $\mci_2$.

Suppose the assertion fails. Letting the height threshold tend to infinity and the distance threshold to zero, we find, after relabeling, a sequence $s_\ell\to\infty$ along which two projected bubbles have diverging heights and their centers converge to the same point. By \eqref{eq:common-gauge-comparison} and \eqref{eq:spherical-gauge-comparison}, the same holds for the modulated bubbles $1$ and $2$. After a fixed rotation, the common limit is the north pole $N$. By \eqref{sph-stereographic}, for $i=1,2$,
\[
\frac{\lambda_i^2+|z_i|^2-1}{\lambda_i^2+|z_i|^2+1}
=\tanh\vrh_i\,(\varsigma_i\cdot N)\to1
\qquad\text{along }s_\ell.
\]
Thus $\lambda_i^2+|z_i|^2\to\infty$ for $i=1,2$. Passing to a subsequence, either $\lambda_3^2+|z_3|^2\to\infty$ or $\bm\Theta_3$ has a finite limit in the closed half-space. In the latter case, a fixed translation ensures $z_3\to0$ along $s_\ell$.

We show that $|z_i|=o(\lambda_i)$ for $i=1,2$. Consider any fixed dilation of this chart and use the same notation for the transformed parameters. For the first $n$ components of $\bm Y_i$, \eqref{sph-stereographic} implies
\[
\frac{Y_i^\alpha}{\mct_i}=\frac{2z_i^\alpha}{1+\lambda_i^2+|z_i|^2}\to0
\qquad\text{along }s_\ell,\quad 1\le\alpha\le n,\quad i=1,2,3.
\]
To obtain an estimate uniform in the dilation, use $\cosh\vrh_{ij}=\mct_i\mct_j-\bm Y_i\cdot\bm Y_j$. Its gradient in the first variable is the Lorentz orthogonal projection of $-(\mct_j,\bm Y_j)$ onto the tangent space at $(\mct_i,\bm Y_i)$. Dividing by $\cosh\vrh_{ij}$, we obtain
\[
\tanh\vrh_{ij}\,\grad_{\bm\Theta_i}\vrh_{ij}
=(\mct_i,\bm Y_i)-\frac{(\mct_j,\bm Y_j)}{\cosh\vrh_{ij}}.
\]
The equation for $\bm\Theta_i'$ now implies
\[
\left(\frac{\bm Y_i}{\mct_i}\right)'
=\frac{2\kappa e^s}{n-2}\sum_{j\ne i}
\frac{q_{ij}\mct_j}{\mct_i\cosh\vrh_{ij}}
\left(\frac{\bm Y_i}{\mct_i}-\frac{\bm Y_j}{\mct_j}\right)+O(e^{-\delta s}).
\]
Dilations preserve the error estimate in \eqref{eq:parameter-gradient}. By the polar metric, the differential of $\bm Y_i/\mct_i=\tanh\vrh_i\,\varsigma_i$ has norm at most one, also at the origin by continuity. For each $\alpha\le n$, the coefficients in the sum are positive, so at an index maximizing $|Y_i^\alpha/\mct_i|$ the sum cannot decrease this absolute value. Hence
\[
\frac{\mathrm d}{\mathrm ds}\max_i\frac{|Y_i^\alpha|}{\mct_i}
\ge-Ce^{-\delta s}\qquad\text{a.e.}
\]
Integrating up to $s_\ell$ and letting $\ell\to\infty$, we obtain $\max_i|Y_i^\alpha|/\mct_i\le Ce^{-\delta s}$ for every fixed dilation, with the same constant. Only now, for fixed $s$ and $i$, dilate so that $\lambda_i^2+|z_i|^2=1$ at this time. Returning to the fixed chart before dilation and summing the squares over $\alpha$, we find
\[
\frac{|z_i|}{\sqrt{\lambda_i^2+|z_i|^2}}\le Ce^{-\delta s}.
\]
In particular, along $s_\ell$ we have $\lambda_i\to\infty$ and $|z_i|=o(\lambda_i)$ for $i=1,2$.

In this fixed chart, summing \eqref{ent-scale-equation} over the three bubbles and using \eqref{eq:pair-interaction-definition} yields
\[
\bigl(\log(\lambda_1\lambda_2\lambda_3)\bigr)'
=-\frac{4\kappa e^s}{n-2}\sum_{i<j}q_{ij}
\frac{|z_i-z_j|^2}{\lambda_i^2+\lambda_j^2+|z_i-z_j|^2}+O(e^{-\delta s}).
\]
Thus $\lambda_1\lambda_2\lambda_3\le C$ for all large $s$. Along $s_\ell$, \eqref{sph-stereographic} implies $\lambda_i\simeq e^{\vrh_i}$ for $i=1,2$. Since $\vrh_{12}\le\vrh_1+\vrh_2$,
\[
\lambda_1\lambda_2\ge c e^{\vrh_{12}}\ge c e^{2s/(n-2)},\qquad
\lambda_3\le C e^{-2s/(n-2)}.
\]
For $i=1,2$ we conclude that
\[
q_{i3}\le\left(\frac{\lambda_3}{\lambda_i}\right)^{\frac{n-2}{2}}
\le Ce^{-s}\lambda_i^{-\frac{n-2}{2}}=o(e^{-s}),
\]
contradicting $\mci_3\simeq e^{-s}$.
\end{proof}

By Lemmas \ref{lem:two-profile-separation} and \ref{lem:three-profile-separation}, we need only assume \eqref{eq:SC} for $k\ge4$.
Pass to a subsequence of the times in \eqref{eq:SC} along which each $\Lambda_i(\tau_\ell)$ has a limit as $\ell\to\infty$.
Set $\mcs=\{i:\lim_{\ell\to\infty}\Lambda_i(\tau_\ell)=0\}$.
For $i\in\mcs$, the projected peak height tends to infinity and $\delta_{\ch}(\varsigma_i(\tau_\ell),\wtp_i(\tau_\ell))\to0$ as $\ell\to\infty$ by \eqref{eq:spherical-gauge-comparison}.
Hence, if $|\mcs|\ge2$,
\be\label{loc-sequential-separation} \liminf_{\ell\to\infty}\min_{\substack{i\ne j\\i,j\in\mcs}}\delta_{\ch}(\varsigma_i(\tau_\ell),\varsigma_j(\tau_\ell))>0. \ee

For $\Lambda_i<1$, $\mct_i=(\Lambda_i^{-1}+\Lambda_i)/2$ and $\bm Y_i=(\Lambda_i^{-1}-\Lambda_i)\varsigma_i/2$.
Since $\delta_{\ch}(\varsigma_i,\varsigma_j)^2=2(1-\varsigma_i\cdot \varsigma_j)$, the interaction satisfies
\be\label{sph-interaction-identity} q_{ij}^{-\frac2{n-2}}=2(\mct_i\mct_j-\bm Y_i\cdot \bm Y_j)=\frac{\Lambda_i}{\Lambda_j}+\frac{\Lambda_j}{\Lambda_i}+\frac{(1-\Lambda_i^2)(1-\Lambda_j^2)}{4\Lambda_i\Lambda_j}\delta_{\ch}(\varsigma_i,\varsigma_j)^2, \ee
where the last expression is used when both centers are defined.

\begin{proposition}[Localization when the centers are separated along a sequence]\label{prop:sequential-localization}
Under \eqref{eq:SC}, $|\mcs|\ge k-1$.
If $|\mcs|=k-1$, then $k\ge3$ and the remaining bubble, labeled $0$, satisfies $\sup_\ell d_{\HH}((1,0),\bm\Theta_0(\tau_\ell))<\infty$.

For each $i\in\mcs$, the scale $\Lambda_i(\tau)$ tends to zero and the center $\varsigma_i(\tau)$ tends to a point $P_i\in\Ss^n$ along the full trajectory as $\tau\to-\infty$.
The points $P_i$ are distinct.
For any fixed stereographic pole outside $\{P_i:i\in\mcs\}$, let $p_i$ be the image of $P_i$ in the corresponding chart.
For $i\in\mcs$ and all sufficiently negative $\tau$,
\be\label{dyn-chart-concentration}
\sup_{\tau'\le\tau}\lambda_i(\tau')
+\int_{-\infty}^{\tau}\lambda_i(\tau')\mci_i(\tau')\,\mathrm d\tau'
+|z_i(\tau)-p_i|\le C\lambda_i(\tau),\qquad
\lambda_i(\tau)\simeq\Lambda_i(\tau).
\ee
\end{proposition}

\begin{lemma}\label{lem:spherical-velocities}
Suppose $V_{\lambda_i,z_i}$ is nonconstant.
For $j\ne i$, define $h_{ij}=-2\pp_{\vrh_i}\log q_{ij}/(n-2)$, differentiating at fixed $\varsigma_i$ and $\bm\Theta_j$.
Then
\be\label{sph-radial-sign}
(\log \Lambda_i)_\tau=\frac{2\kappa}{n-2}\sum_{j\ne i}h_{ij}q_{ij}+\mathfrak R_i(\tau),\qquad |\mathfrak R_i(\tau)|\le C|\tau|^{-1-\delta}.
\ee
The speed of the spherical center satisfies
\be\label{loc-spherical-center-speed} |\partial_\tau\varsigma_i|_{g_0}\le C\Lambda_i(\mci_i+|\tau|^{-1-\delta})\quad\text{if }\Lambda_i\le\frac14.
\ee
For $j\ne i$, we also have
\be\label{loc-radial-bounds}
\begin{aligned}
1-h_{ij}&\le\frac{8\Lambda_i^2}{\delta_{\ch}(\varsigma_i,\varsigma_j)^2} &&\text{if }\Lambda_j<1\text{ and }\varsigma_i\ne\varsigma_j,\\
1-h_{ij}&\le2q_{ij}^{\frac2{n-2}} &&\text{if }\Lambda_j\ge\Lambda_i.
\end{aligned}
\ee
\end{lemma}
\begin{proof}
Since $\log\Lambda_i=-\vrh_i$, the radial component of \eqref{eq:parameter-gradient} yields \eqref{sph-radial-sign} with $\mathfrak R_i=-\langle\bm{\mcr}_i,\partial_{\vrh_i}\rangle_{g_{\HH}}$.
The polar metric and $|\grad_{\bm\Theta_i}\mci|_{g_{\HH}}\le(n-2)\mci_i/2$ imply
\[
\sinh\vrh_i\,|\partial_\tau\varsigma_i|_{g_0}\le |(\bm\Theta_i)_\tau|_{g_{\HH}}\le C(\mci_i+|\tau|^{-1-\delta}).
\]
This proves \eqref{loc-spherical-center-speed} since $(\sinh\vrh_i)^{-1}=2\Lambda_i/(1-\Lambda_i^2)$.
For $A_\pm=\mct_j\pm\bm Y_j\cdot\varsigma_i$, \eqref{sph-interaction-identity} and differentiation in $\vrh_i$ yield
\[
q_{ij}^{-\frac2{n-2}}=\Lambda_i^{-1}A_-+\Lambda_i A_+,\qquad
1-h_{ij}=2\Lambda_i A_+q_{ij}^{\frac2{n-2}}.
\]
Since $A_+\le\Lambda_j^{-1}$, the second bound in \eqref{loc-radial-bounds} follows even for $\Lambda_j=1$.
For the first bound we also use
\[
A_-=\frac{1-\varsigma_i\cdot\varsigma_j}{2\Lambda_j}
+\frac{\Lambda_j}{2}(1+\varsigma_i\cdot\varsigma_j)
\ge\frac{\delta_{\ch}(\varsigma_i,\varsigma_j)^2}{4\Lambda_j},
\qquad
1-h_{ij}\le 2\Lambda_i^2 A_+/A_-.\qedhere
\]
\end{proof}

Both localization arguments use the following estimate. Suppose that on $[\tau,\tau_+]$ we have $\Lambda_i\le1/4$ and $h_{ij}\ge1/2$ for every $j\ne i$. Then \eqref{sph-radial-sign} implies
\[
(\log\Lambda_i)_{\tau'}\ge\frac{\kappa}{n-2}\mci_i-|\mathfrak R_i|.
\]
Dropping the nonnegative interaction term and integrating up to $\tau_+$, we obtain, for $\tau_+$ sufficiently negative,
\[
\log\frac{\Lambda_i(\tau)}{\Lambda_i(\tau_+)}
\le\int_\tau^{\tau_+}|\mathfrak R_i(\tau')|\,\mathrm d\tau'
\le C_\delta|\tau_+|^{-\delta}<\log\frac32.
\]
The same argument on each subinterval $[\tau',\tau_+]$ yields $\Lambda_i(\tau')\le\frac32\Lambda_i(\tau_+)$ throughout $[\tau,\tau_+]$.
Multiplying the differential inequality by $\Lambda_i$ and integrating from $\tau$ to $\tau_+$, we find
\[
\begin{aligned}
\frac{\kappa}{n-2}\int_\tau^{\tau_+}\Lambda_i\mci_i\,\mathrm d\tau'
&\le\Lambda_i(\tau_+)-\Lambda_i(\tau)
+\int_\tau^{\tau_+}\Lambda_i|\mathfrak R_i|\,\mathrm d\tau'\\
&\le\left(1+\frac32\log\frac32\right)\Lambda_i(\tau_+).
\end{aligned}
\]
The same uniform estimate for $\Lambda_i$ controls the integral of $\Lambda_i|\tau'|^{-1-\delta}$ in \eqref{loc-spherical-center-speed}.
We conclude that
\be\label{loc-relative-capture-bounds}
\sup_{[\tau,\tau_+]}\Lambda_i\le\frac32\Lambda_i(\tau_+),\qquad
\int_{\tau}^{\tau_+}\bigl(\Lambda_i\mci_i+|\partial_{\tau'}\varsigma_i|_{g_0}\bigr)\,\mathrm d\tau'
\le C\Lambda_i(\tau_+).
\ee

\begin{lemma}[Backward bounds for separated bubbles]\label{lem:loc-relative-capture}
There exist $\tau_{\mathrm{sep}}<0$ and $\vep_{\mathrm{sep}},C>0$ with the following property.
Suppose $\tau_+\le\tau_{\mathrm{sep}}$, all $k$ spherical bubbles are nonconstant at $\tau_+$, and
\be\label{loc-relative-separation} \max\{\Lambda_i(\tau_+),\Lambda_j(\tau_+)\}\le\vep_{\mathrm{sep}}\delta_{\ch}(\varsigma_i(\tau_+),\varsigma_j(\tau_+))\quad\text{for all distinct }i,j\in\{1,\ldots,k\}. \ee
Then \eqref{loc-relative-capture-bounds} holds for every $\tau\le\tau_+$ and every $i$.
The constants are independent of the minimum distance between distinct centers at $\tau_+$.
\end{lemma}
\begin{proof}
Let $B_{\mathrm{sep}}>1$.
Consider the maximal interval extending backward from $\tau_+$ on which $\Lambda_i<2\Lambda_i(\tau_+)$ and $\delta_{\ch}(\varsigma_i,\varsigma_i(\tau_+))<B_{\mathrm{sep}}\Lambda_i(\tau_+)$ for every $i$.
For $i\ne j$, the triangle inequality and \eqref{loc-relative-separation} imply
\[
\delta_{\ch}(\varsigma_i(\tau),\varsigma_j(\tau))\ge
(1-2B_{\mathrm{sep}}\vep_{\mathrm{sep}})\delta_{\ch}(\varsigma_i(\tau_+),\varsigma_j(\tau_+)).
\]
Choose $\vep_{\mathrm{sep}}$ small in terms of $B_{\mathrm{sep}}$.
Then $\Lambda_i<4\vep_{\mathrm{sep}}<1/4$ and $\Lambda_i/\delta_{\ch}(\varsigma_i,\varsigma_j)\le2\vep_{\mathrm{sep}}/(1-2B_{\mathrm{sep}}\vep_{\mathrm{sep}})$, so \eqref{loc-radial-bounds} implies $h_{ij}\ge1/2$ for all $i\ne j$.
Thus \eqref{loc-relative-capture-bounds} holds on this interval with a constant $C$ independent of $B_{\mathrm{sep}}$ and of the distances at $\tau_+$.
Fix $B_{\mathrm{sep}}>\max\{1,2C\}$ and then choose $\vep_{\mathrm{sep}}$ as above. Both defining inequalities improve strictly, so the interval extends to $-\infty$.
\end{proof}

If $|\mcs|=k-1$, we label the remaining index by $0$ and write $\mcs=\{1,\ldots,m\}$.
By Lemma \ref{lem:two-profile-separation}, $m\ge2$.
For some $c_\Lambda,\rho_*>0$ and all sufficiently large $\ell$, we have
\be\label{loc-recurring-sequence}
\begin{gathered}
\Lambda_0(\tau_\ell)\ge c_\Lambda,\qquad \delta_{\ch}(\varsigma_i(\tau_\ell),\varsigma_j(\tau_\ell))\ge 8\rho_*\quad\text{for distinct }i,j\in\{1,\ldots,m\},\\
\Lambda_i(\tau_\ell)\to0\quad\text{as }\ell\to\infty\quad\text{for }i=1,\ldots,m.
\end{gathered}
\ee

\begin{lemma}[Backward bounds with one remaining bubble]\label{lem:loc-recurring-capture}
Under \eqref{loc-recurring-sequence}, the bounds \eqref{loc-relative-capture-bounds} hold for $1\le i\le m$, $\tau_+=\tau_\ell$ and all $\tau\le\tau_\ell$ once $\ell$ is sufficiently large.
For $\rho_*$ as in \eqref{loc-recurring-sequence} and all sufficiently negative $\tau$, whenever $\varsigma_0$ is defined,
\be\label{loc-relative-background-scale}
\delta_{\ch}(\varsigma_0(\tau),\varsigma_i(\tau))\le\rho_*\quad\Rightarrow\quad \Lambda_0(\tau)\ge\Lambda_i(\tau)
\quad\text{for }i=1,\ldots,m.
\ee
\end{lemma}
\begin{proof}
Choose $\vep>0$ small enough that $3\vep<c_\Lambda$, $2\vep\le\vep_{\mathrm{sep}}\rho_*$ and $2\vep<1/4$. We will decrease $\vep$ further if necessary.
Fix $\tau_+=\tau_\ell$ with $\ell$ sufficiently large that $\Lambda_i(\tau_+)<\vep$ for $i=1,\ldots,m$.
Consider the maximal interval extending backward from $\tau_+$ on which the bootstrap bounds $\Lambda_i<2\vep$ and $\delta_{\ch}(\varsigma_i,\varsigma_i(\tau_+))<\rho_*$ hold for $i=1,\ldots,m$.
Then $\delta_{\ch}(\varsigma_i,\varsigma_j)\ge6\rho_*$ for $1\le i<j\le m$.

At $\tau_+$, we have $\Lambda_0\ge c_\Lambda>2\vep>\Lambda_i$.
Suppose that, going backward from $\tau_+$, we first reach a time $\tau_-$ at which $\Lambda_0\le\Lambda_i$ and $\delta_{\ch}(\varsigma_0,\varsigma_i)\le\rho_*$ for some $i$.
Since $\Lambda_0\le2\vep<1$ there, $\varsigma_0$ is defined and continuous near $\tau_-$.
Hence, at $\tau_-$, either $\Lambda_0=\Lambda_i$ or $\delta_{\ch}(\varsigma_0,\varsigma_i)=\rho_*$.

If $\Lambda_0=\Lambda_i$ at $\tau_-$, then \eqref{sph-interaction-identity} implies
\[ q_{0i}^{-\frac2{n-2}}=2+\frac{(1-\Lambda_i^2)^2}{4\Lambda_i^2}\delta_{\ch}(\varsigma_0,\varsigma_i)^2,\qquad \frac{\Lambda_i}{\delta_{\ch}(\varsigma_0,\varsigma_i)}=\frac{1-\Lambda_i^2}{2\sqrt{q_{0i}^{-\frac2{n-2}}-2}}\le\vep_{\mathrm{sep}} \]
for sufficiently negative $\tau_+$, since $q_{0i}(\tau_-)\le C|\tau_-|^{-1}\le C|\tau_+|^{-1}$.
Every other concentrating center satisfies $\delta_{\ch}(\varsigma_0,\varsigma_j)\ge6\rho_*-\rho_*=5\rho_*$.
If instead $\delta_{\ch}(\varsigma_0,\varsigma_i)=\rho_*$ and $\Lambda_0\le \Lambda_i$, the distance from $\varsigma_0$ to the center of every concentrating bubble is at least $\rho_*$.
In either case all scales are at most $2\vep$, so \eqref{loc-relative-separation} holds for every pair at $\tau_-$. The time threshold in Lemma \ref{lem:loc-relative-capture} is independent of the minimum distance. Applying the lemma at $\tau_-$ yields
\[
\sup_{\tau\le\tau_-}\Lambda_0(\tau)\le\frac32\Lambda_0(\tau_-)\le3\vep<c_\Lambda,
\]
contradicting \eqref{loc-recurring-sequence} since $\Lambda_0\ge c_\Lambda$ at arbitrarily negative times. Thus \eqref{loc-relative-background-scale} holds throughout the interval.

For each $i\in\mcs$ the first bound in \eqref{loc-radial-bounds} yields $h_{ij}\ge1/2$ for $j\in\mcs\setminus\{i\}$ and also for $j=0$ when $\delta_{\ch}(\varsigma_0,\varsigma_i)\ge\rho_*$. Otherwise $\Lambda_0\ge\Lambda_i$ by \eqref{loc-relative-background-scale} or $\Lambda_0=1$, so the second bound yields $h_{i0}\ge1/2$.
We can now apply \eqref{loc-relative-capture-bounds} on $[\tau,\tau_+]$ for every $\tau$ in the interval. Since $\Lambda_i\le3\vep/2$ and the center travels at most $C\vep<\rho_*/2$ for small $\vep$, the interval extends to $-\infty$.
This proves both assertions for every sufficiently large $\ell$.
\end{proof}

\begin{proof}[Proof of Proposition \ref{prop:sequential-localization}]
Two positive limiting scales along the sequence would imply $q_{ij}^{-2/(n-2)}\le4\mct_i\mct_j\le C$, contrary to $q_{ij}(\tau_\ell)\to0$ as $\ell\to\infty$. Thus $|\mcs|\ge k-1$.
When $|\mcs|=k$, \eqref{loc-sequential-separation} implies \eqref{loc-relative-separation} at every sufficiently negative $\tau_\ell$, so Lemma \ref{lem:loc-relative-capture} applies.
When $|\mcs|=k-1$, Lemma \ref{lem:two-profile-separation} implies $k\ge3$. By \eqref{loc-recurring-sequence}, $d_{\HH}((1,0),\bm\Theta_0(\tau_\ell))\le-\log c_\Lambda$ for all large $\ell$, and we apply Lemma \ref{lem:loc-recurring-capture}.
In both cases \eqref{loc-relative-capture-bounds} implies, for $i\in\mcs$ as $\ell\to\infty$,
\[
\sup_{\tau\le\tau_\ell}\Lambda_i(\tau)\le\tfrac32\Lambda_i(\tau_\ell)\to0,\qquad
\int_{-\infty}^{\tau_\ell}|\partial_\tau\varsigma_i|_{g_0}\,\mathrm d\tau\le C\Lambda_i(\tau_\ell)\to0.
\]
The first estimate shows that $\Lambda_i(\tau)\to0$ as $\tau\to-\infty$. The second shows that $\varsigma_i(\tau)$ is Cauchy as $\tau\to-\infty$ and hence converges to a point $P_i$. The limits are distinct by \eqref{loc-sequential-separation}.

Now \eqref{loc-radial-bounds} and, when needed, \eqref{loc-relative-background-scale} imply $h_{ij}\ge1/2$ for $i\in\mcs$, $j\ne i$, at all sufficiently negative times. Applying \eqref{loc-relative-capture-bounds} with any such time $\tau$ as upper endpoint and sending the lower endpoint to $-\infty$, we obtain
\[
\sup_{\tau'\le\tau}\Lambda_i(\tau')+
\int_{-\infty}^{\tau}\Lambda_i\mci_i\,\mathrm d\tau'
+\delta_{\ch}(\varsigma_i(\tau),P_i)\le C\Lambda_i(\tau).
\]
In a chart whose pole avoids the $P_i$, we invert \eqref{sph-stereographic} to find
\be\label{sph-inverse-coordinates} \lambda_i=\frac{2\Lambda_i}{1+\Lambda_i^2-(1-\Lambda_i^2)\varsigma_i^{n+1}},\qquad z_i=\frac{(1-\Lambda_i^2)(\varsigma_i^1,\ldots,\varsigma_i^n)}{1+\Lambda_i^2-(1-\Lambda_i^2)\varsigma_i^{n+1}}.
\ee
The denominators stay bounded away from zero. Hence $\lambda_i\simeq\Lambda_i$ and
\[
|z_i-p_i|\le |z_i-\pi(\varsigma_i)|+|\pi(\varsigma_i)-\pi(P_i)|
\le C\bigl(\Lambda_i^2+\delta_{\ch}(\varsigma_i,P_i)\bigr)\le C\Lambda_i .
\]
This proves \eqref{dyn-chart-concentration}.
\end{proof}

\subsection{Asymptotics for separated configurations}\label{sec:separated-cases}
Fix a stereographic chart as in Proposition \ref{prop:sequential-localization} and label the concentrating bubbles by $1,\ldots,m$.
Here \textup{(i)} and \textup{(ii)} refer only to the cases $m=|\mcs|=k$ and $m=|\mcs|=k-1$, respectively. In \textup{(ii)}, Proposition \ref{prop:sequential-localization} places $\bm\Theta_0(\tau_\ell)$ in a fixed compact subset of $\HH^{n+1}$ only along the chosen sequence.
Set
\[
(\sigma,X,F)=
\begin{cases}
(1/2,\bm w,\Phi) &\text{in \textup{(i)}},\\
(1,(\bm\Theta_0,\bm w),\Psi)&\text{in \textup{(ii)}},
\end{cases}
\qquad
\begin{aligned}
a&=\frac{2\sigma}{n-2},\qquad 0<\delta<\min\{1,a\},\\
w_i&=\sigma s+\frac{n-2}{2}\log\lambda_i(-e^s),\quad 1\le i\le m .
\end{aligned}
\]
We use the Euclidean metric $G$ in case \textup{(i)} and the product metric $G$ of Proposition \ref{con-bg-saddle} in case \textup{(ii)}.

To identify the potential for the rescaled equations, recall that $\tau=-e^s$ and $\mu_i=\log\lambda_i$.
With $s$, the centers and the background parameters fixed, we have $\pp_{w_i}\mci=\frac{2}{n-2}\pp_{\mu_i}\mci$.
Since $e^s\mci^{1+\delta}=O(e^{-\delta s})$ by \eqref{eq:common-inverse-time}, \eqref{ent-scale-equation} gives
\[
\begin{aligned}
w_i'&=\sigma-\frac{n-2}{2}e^s\dot\mu_i
=\sigma-\frac{2\kappa}{n-2}e^s\pp_{\mu_i}\mci+O(e^{-\delta s})\\
&=-\pp_{w_i}\left(\kappa e^s\mci-\sigma\sum_{j=1}^m w_j\right)+O(e^{-\delta s}).
\end{aligned}
\]
The linear term in the potential thus accounts for the drift $\sigma$ due to the rescaling.
With $z=(z_1,\ldots,z_m)$, define
\be\label{loc-rescaled-energy}
\mscE(s,X,z)=\kappa e^s\mci-\sigma\sum_{i=1}^m w_i,\qquad
\mcd=|\grad_G\mscE|_G^2+\frac{4}{(n-2)^2}\sum_{i=1}^m\lambda_i^2|\nabla_{z_i}\mscE|^2,
\ee
where $\lambda_i=e^{\frac{2w_i}{n-2}-as}$ and $\grad_G$ acts on $X$ at fixed $s,z$.
Combining the equation for $w_i$ with the equations for the centers and, in \textup{(ii)}, the background parameters in \eqref{eq:parameter-gradient}, we obtain
\be\label{loc-rescaled-system}
X'=-\grad_G\mscE+O_G(e^{-\delta s}),\qquad
z_i'=-\frac{4\lambda_i^2}{(n-2)^2}\nabla_{z_i}\mscE+O(\lambda_i e^{-\delta s}).
\ee
The equations hold for all sufficiently large $s$, with no compactness assumption on $X(s)$. Here $O_G$ denotes an error measured in the $G$-norm.

To compare $\mscE$ with $F$, fix a compact set $K$ in the space of the rescaled parameters.
For $X\in K$ and $z_i$ near $p_i$, the denominators in \eqref{eq:pair-interaction-definition} are bounded away from zero and $\lambda_i=O_K(e^{-as})$ for $1\le i\le m$.
Expanding the interactions, we obtain
\begin{align}
\textup{(i)}\quad e^sq_{ij}
&=\frac{e^{w_i+w_j}}{|p_i-p_j|^{n-2}}+
O_K\bigl(e^{-2as}+|z_i-p_i|+|z_j-p_j|\bigr),\label{dyn-separated-expansion}\\
\textup{(ii)}\quad e^sq_{0i}
&=e^{w_i-\frac{n-2}{2}\mfb_{p_i}(\bm\Theta_0)}+
O_K\bigl(e^{-2as}+|z_i-p_i|\bigr),\qquad e^s q_{ij}=O_K(e^{-s})\quad (1\le i<j\le m).\notag
\end{align}
The same error bounds hold after one differentiation in $X$, since $\pp_{w_i}\lambda_i^2=\frac{4\lambda_i^2}{n-2}$ and the denominators are smooth and uniformly positive near $K$.
Consequently,
\be\label{loc-compact-comparison}
|\mscE-F|+|\grad_G(\mscE-F)|_G\le C_K\left(e^{-2as}+\max_{1\le i\le m}|z_i-p_i|+e^{-s}\right).
\ee
On the same compact set, $|\nabla_{z_i}\log q_{ij}|\le C_K$ for $1\le i\le m$, $j\ne i$. Since $e^s\mci$ is bounded, \eqref{loc-rescaled-system} yields
\be\label{eq:local-center-speed}
|z_i'|\le C_K(\lambda_i^2+\lambda_i e^{-\delta s})\le C_K e^{-(a+\delta)s}.
\ee
The comparison \eqref{loc-compact-comparison} and the speed bound \eqref{eq:local-center-speed} also apply on finite intervals under Proposition \ref{ent-refined-modulation}\textup{(b)} when $\mci\simeq|\tau|^{-1}$.

\begin{lemma}[Dissipation of the rescaled potential]\label{lem:loc-rescaled-dissipation}
There exists a continuous function $h_{\rm err}\ge0$ such that, for all sufficiently large $s$,
\be\label{loc-energy-inequality}
\frac{\mathrm d}{\mathrm ds}\mscE(s,X(s),z(s))\le-\mcd(s)+h_{\rm err}(s),\qquad
\int_s^\infty h_{\rm err}(s')\,\mathrm ds'\le C\left(e^{-\delta s}+\sum_{i=1}^m\lambda_i(-e^s)^2\right).
\ee
\end{lemma}
\begin{proof}
Since $|\grad_{\bm\Theta_i}\mci|_{g_{\HH}}\le \frac{n-2}{2}\mci_i$ and $e^s\mci\le C$, we have $\mcd\le C$.
By \eqref{loc-rescaled-system},
\[
\frac{\mathrm d}{\mathrm ds}\mscE=-\mcd+\pp_s\mscE+O(e^{-\delta s}).
\]
For $1\le i<j\le m$, differentiation at fixed $X,z$ yields
\[
\pp_s\log(e^s q_{ij})
=1-2\sigma+2\sigma\frac{\lambda_i^2+\lambda_j^2}{\lambda_i^2+\lambda_j^2+|z_i-z_j|^2}
\le C(\lambda_i^2+\lambda_j^2)
\]
since $2\sigma\ge1$ and $|z_i-z_j|\ge c$ by separation of the concentrating centers.
In case \textup{(ii)}, $\sigma=1$ and $\bm\Theta_0$ is held fixed in the partial derivative, so
\[
\pp_s\log(e^s q_{i0})
=\frac{2\lambda_i^2}{\lambda_i^2+\lambda_0^2+|z_i-z_0|^2}
=2\frac{\lambda_i}{\lambda_0}q_{i0}^{\frac{2}{n-2}}.
\]
To estimate this term even when $\bm\Theta_0$ leaves a compact set, decrease $\rho_*$ in \eqref{loc-relative-background-scale} so that the caps of radius $\rho_*$ about $\varsigma_i$ stay away from the pole.
If $\varsigma_0$ lies in the cap about $\varsigma_i$, then by \eqref{loc-relative-background-scale} and \eqref{sph-inverse-coordinates},
\[
\frac{\lambda_i}{\lambda_0}q_{i0}^{\frac{2}{n-2}}
\le C\frac{\Lambda_i}{\Lambda_0}q_{i0}^{\frac{2}{n-2}}\le Ce^{-\frac{2s}{n-2}}.
\]
Outside the cap, $\lambda_0^2+|z_i-z_0|^2\ge c$. Otherwise, along a sequence $s\to\infty$ we would have $\lambda_0\to0$ and $z_0\to p_i$, hence $\varsigma_0\to P_i$ by \eqref{sph-stereographic}, contradicting $\delta_{\ch}(\varsigma_0,\varsigma_i)>\rho_*$ since $\varsigma_i\to P_i$.
If $\varsigma_0$ is undefined, then $\lambda_0=1$. In both situations the derivative is at most $C\lambda_i^2$.

Since $\delta<a\le\frac{2}{n-2}$, we may take
\[
h_{\rm err}(s)=C\left(e^{-\delta s}+e^s\sum_{i=1}^m\lambda_i^2\mci_i\right).
\]
By \eqref{dyn-chart-concentration},
\[
\int_s^\infty e^{s'}\lambda_i^2\mci_i\,\mathrm ds'
=\int_{-\infty}^{-e^s}\lambda_i^2\mci_i\,\mathrm d\tau
\le\left(\sup_{\tau\le-e^s}\lambda_i(\tau)\right)
\int_{-\infty}^{-e^s}\lambda_i\mci_i\,\mathrm d\tau
\le C\lambda_i(-e^s)^2.\qedhere
\]
\end{proof}

\begin{lemma}[Convergence of the rescaled parameters]\label{lem:perturbed-gradient-limit}
There are a critical point $X_*$ of $F$ and a constant $\nu>0$ such that $d_G(X(s),X_*)\le Ce^{-\nu s}$ for all sufficiently large $s$.
\end{lemma}
\begin{proof}
\textbf{Step 1. A convergent subsequence.}
Set
\[
\mathcal{J}(s)=\mscE(s,X(s),z(s))+\int_s^\infty h_{\rm err}(s')\,\mathrm ds'+e^{-\delta s}.
\]
By \eqref{loc-energy-inequality}, $-\mathcal{J}'\ge\mcd+\delta e^{-\delta s}$.
Thus $\mscE$ is bounded above and $\sum_iw_i\ge-C$.
Let $s_\ell=\log(-\tau_\ell)$, so $s_\ell\to\infty$ as $\ell\to\infty$.

In case \textup{(i)}, the centers converge to distinct points and the scales tend to zero as $\tau\to-\infty$. Thus \eqref{eq:pair-interaction-definition} and \eqref{eq:common-inverse-time} imply $e^{w_i+w_j}\simeq e^s q_{ij}\le C$ for $i\ne j$.
Since $\sum_{i<j}(w_i+w_j)=(k-1)\sum_iw_i\ge-C$, each $w_i+w_j$ is bounded below as well.
For $k\ge3$, these bounds control each $w_i$ as in the proof of Proposition \ref{con-scale-spectrum}.
For $k=2$, the midpoint in Lemma \ref{lem:two-profile-separation} satisfies
$|\vrh_1-\vrh_2|\le2d_{\HH}((1,0),\bm\Theta_c)\le C$.
Since $\lambda_i\simeq e^{-\vrh_i}$, this bounds $w_1-w_2$.

In case \textup{(ii)}, $c\le\lambda_0(\tau_\ell)\le C$ and $|z_0(\tau_\ell)|\le C$ by Proposition \ref{prop:sequential-localization}.
At these times, \eqref{eq:pair-interaction-definition} and \eqref{eq:common-inverse-time} imply
\[
e^{w_i(s_\ell)}\simeq e^{s_\ell}q_{0i}(\tau_\ell)\le C.
\]
Since $\sum_i w_i\ge-C$, each $w_i(s_\ell)$ is also bounded below. This argument requires compactness of $\bm\Theta_0$ only along the sequence.

In either case, after passing to a subsequence, $X(s_\ell)\to X_*$ as $\ell\to\infty$.
For each large $s$, choose $s_\ell\ge s$. The monotonicity of $\mathcal{J}$ implies
\[
\mathcal{J}(s)\ge \mathcal{J}(s_\ell)\ge-\sigma\sum_iw_i(s_\ell)\ge-C .
\]
Thus
\[
\mathcal{J}(s)\to \mathcal{J}_\infty>-\infty\quad\text{as }s\to\infty,\qquad
\int_s^\infty\mcd(s')\,\mathrm ds'\le \mathcal{J}(s)-\mathcal{J}_\infty\to0\quad\text{as }s\to\infty.
\]

\medskip\noindent\textbf{Step 2. Criticality of the limit.}
At times with $X(s)$ in a fixed compact neighborhood $K$ of $X_*$, \eqref{dyn-chart-concentration} implies $|z_i-p_i|\le C\lambda_i\le C_K e^{-as}$. Since $\delta<\min\{1,a\}$, \eqref{loc-energy-inequality} and \eqref{loc-compact-comparison} yield
\be\label{loc-compact-energy}
|\mathcal{J}(s)-F(X(s))|+|\grad_G(\mscE-F)|_G\le C_Ke^{-\delta s}.
\ee
Applying \eqref{loc-compact-energy} at $s_\ell$ and letting $\ell\to\infty$, we obtain $F(X_*)=\mathcal{J}_\infty$.
By Cauchy--Schwarz and \eqref{loc-rescaled-system},
\[
\sup_{s_\ell\le s\le s_\ell+1}d_G(X(s),X(s_\ell))^2
\le\int_{s_\ell}^{s_\ell+1}|X'(s')|_G^2\,\mathrm ds'
\le C\int_{s_\ell}^{s_\ell+1}\mcd(s')\,\mathrm ds'+Ce^{-2\delta s_\ell}\to0
\]
as $\ell\to\infty$. Hence $X(s)\in K$ on these unit intervals for all large $\ell$.
Since $X(s)$ converges uniformly to $X_*$ on these intervals as $\ell\to\infty$, \eqref{loc-compact-energy} and $|\grad_G\mscE|_G^2\le\mcd$ imply
\[
|\grad_G F(X_*)|_G^2
=\lim_{\ell\to\infty}\int_{s_\ell}^{s_\ell+1}|\grad_G F(X(s))|_G^2\,\mathrm ds
\le\lim_{\ell\to\infty}\left(2\int_{s_\ell}^{s_\ell+1}\mcd(s)\,\mathrm ds+Ce^{-2\delta s_\ell}\right)=0 .
\]

\medskip\noindent\textbf{Step 3. Length of the trajectory.}
By Propositions \ref{con-scale-spectrum} and \ref{con-bg-saddle}, the critical set of $F$ is smooth and its tangent space is the kernel of the Hessian.
Applying the Morse--Bott gradient inequality \cite[Theorem 2.1]{FeehanGradient} in local coordinates and using the local equivalence of the Euclidean and $G$-norms, we obtain
\[
|F(X)-F(X_*)|\le C|\grad_G F(X)|_G^2
\quad\text{on some closed ball }K=\overline B_G(X_*,R_*).
\]
Set $H=\mathcal{J}-\mathcal{J}_\infty$. Integrating $-\mathcal{J}'\ge\mcd+\delta e^{-\delta s}$ from $s$ to infinity, we obtain $H(s)\ge e^{-\delta s}$. For $X(s)\in K$, \eqref{loc-compact-energy} implies
\[
H(s)\le |F(X(s))-F(X_*)|+C_Ke^{-\delta s}
\le C\bigl(|\grad_G\mscE|_G^2+e^{-\delta s}\bigr).
\]
Together with \eqref{loc-rescaled-system} and the bound on $-\mathcal{J}'$, this implies
\[
H+|X'|_G^2\le C(\mcd+e^{-\delta s})\le-C'H'.
\]
Since $2\sqrt H\,|X'|_G\le H+|X'|_G^2$, we obtain
\[
-\frac{\mathrm d}{\mathrm ds}\sqrt H
=\frac{-H'}{2\sqrt H}\ge c\bigl(\sqrt H+|X'|_G\bigr).
\]
This inequality holds as long as $X(s)\in K$.
Since $X(s_\ell)\to X_*$ and $H(s_\ell)\to0$ as $\ell\to\infty$, for all sufficiently large $\ell$ we have
\[
d_G(X(s_\ell),X_*)<R_*/2,\qquad c^{-1}\sqrt{H(s_\ell)}<R_*/2.
\]
If $X$ first reaches $\partial K$ at some $s>s_\ell$, the whole arc up to that time lies in $K$. Integrating the preceding inequality along this arc yields
\[
\frac{R_*}{2}\le\int_{s_\ell}^{s}|X'(s')|_G\,\mathrm ds'
\le c^{-1}\bigl(\sqrt{H(s_\ell)}-\sqrt{H(s)}\bigr)<\frac{R_*}{2},
\]
a contradiction. Thus $X(s)\in K$ for every $s\ge s_\ell$.
The same differential inequality now implies $\sqrt{H(s)}\le C e^{-\nu s}$ for some $\nu>0$.
For each fixed sufficiently large $s$, we can now let $\ell\to\infty$ with $s_\ell>s$ to obtain
\[
d_G(X(s),X_*)=\lim_{\ell\to\infty}d_G(X(s),X(s_\ell))
\le\int_s^\infty |X'(s')|_G\,\mathrm ds'\le c^{-1}\sqrt{H(s)}\le Ce^{-\nu s}.
\]
In particular, $X(s)\to X_*$ as $s\to\infty$ along the full trajectory.
\end{proof}

\begin{proof}[Proof of Theorem \ref{thm:separated-main}]
Let $X_*$ be the limit in Lemma \ref{lem:perturbed-gradient-limit} and decrease $\nu$ so that $0<\nu<\delta$.
In either case, as $\tau\to-\infty$,
\[
\lambda_i=L_i|\tau|^{-a}\bigl(1+O(|\tau|^{-\nu})\bigr),\qquad
L_i=e^{\frac{2w_{*,i}}{n-2}},\qquad i=1,\ldots,m.
\]
In case \textup{(i)}, $\nabla\Phi(\bm w_*)=0$ is equivalent to \eqref{eq:balance}. By Proposition \ref{con-scale-spectrum}, the solution is unique for $k\ge3$, while for $k=2$ only the product \eqref{eq:two-product} is fixed.

In case \textup{(ii)}, write $X_*=(\bm\Theta_*,\bm w_*)$ with $\bm\Theta_*=(\lambda_*,z_*)$.
The product metric $G$ and Lemma \ref{lem:perturbed-gradient-limit} imply, for all sufficiently large $s$,
\[
\left|\log\frac{\lambda_0}{\lambda_*}\right|
\le d_{\HH}(\bm\Theta_0,\bm\Theta_*)
\le \frac{2}{n-2}d_G(X(s),X_*)\le Ce^{-\nu s}.
\]
Thus $\lambda_0\simeq\lambda_*$. By \eqref{eq:pair-interaction-definition},
\[
(\lambda_0-\lambda_*)^2+|z_0-z_*|^2
=2\lambda_0\lambda_*\bigl(\cosh d_{\HH}(\bm\Theta_0,\bm\Theta_*)-1\bigr)
\le Ce^{-2\nu s}.
\]
Taking square roots and using $s=\log|\tau|$ proves \eqref{eq:background-limit} as $\tau\to-\infty$.
By Proposition \ref{con-bg-saddle}, the limit satisfies \eqref{eq:background-widths} and \eqref{eq:background-balance}.
For $m=2$, it follows from \eqref{eq:background-geodesic} that
\be\label{eq:geodesic-denominators}
\frac{\lambda_*^2+|p_1-z_*|^2}{\lambda_*}=|p_1-p_2|e^{-\sigma_*},\qquad
\frac{\lambda_*^2+|p_2-z_*|^2}{\lambda_*}=|p_1-p_2|e^{\sigma_*}.
\ee
By \eqref{con-bg-equilibrium}, the limiting scale ratio determines the point on the geodesic through the identity
\[
\sigma_*=\frac{w_{*,2}-w_{*,1}}{n-2}=\frac12\lim_{\tau\to-\infty}\log\frac{\lambda_2(\tau)}{\lambda_1(\tau)}.
\]

As $s\to\infty$, $X(s)\to X_*$ and $z_i(-e^s)\to p_i$ for $1\le i\le m$. We may therefore integrate \eqref{eq:local-center-speed} from $s$ to infinity to obtain $|z_i-p_i|\le C|\tau|^{-a-\delta}$.
Substitution of the limiting parameters in \eqref{dyn-bubble-lipschitz} changes each bubble by $O(|\tau|^{-\nu})$ in $\dot H^1$.
Together with \eqref{ent-pointwise-bound}, this proves \eqref{eq:fixed-resolution} and \eqref{eq:background-resolution}.
Finally, by \eqref{eq:common-gauge-comparison}, for each $i$ we have
\[
\left|\log\frac{\wtlambda_i}{\lambda_i}\right|+\frac{|\wtzsmall_i-z_i|}{\lambda_i}
\le C\zeta_n(\mci)=O(|\tau|^{-\delta})\qquad\text{as }\tau\to-\infty.
\]
Since $\nu<\delta$, the same asymptotics hold for the projected parameters. In particular, in \textup{(ii)} we have $\lambda_0\simeq\lambda_*$, so \eqref{eq:background-limit} also holds for $(\wtlambda_0,\wtzsmall_0)$.
\end{proof}

\begin{corollary}[Energy and normalized volume for three bubbles]\label{cor:three-energy}
Suppose that Assumption \ref{ass:ancient-flow} holds and that $k=3$. The two alternatives in Theorem \ref{thm:separated-main} have different energy asymptotics. As $\tau\to-\infty$,
\[
|\tau|\bigl(3E(U)-E(u(\tau))\bigr)\to\frac{p\msS_0}{n+1}
\begin{cases}
3/4 &\text{in \textup{(i)}},\\
2 &\text{in \textup{(ii)}}.
\end{cases}
\]
The same limits hold with $E(u)$ replaced by $\|\nabla u\|_2^2/n$ or $\|u\|_{p+1}^{p+1}/n$.
\end{corollary}
\begin{proof}
We use the modulated bubbles $U_i$. By \eqref{int-pair-moment} and the sum of the first components in \eqref{int-projections} with $\bm b=0$,
\[
\begin{aligned}
&\ \Big\|\nabla\sum_iU_i\Big\|_2^2=3\msS_0+2\msC_0\mci+o(\mci),\\
&\int_{\R^n}\Big(\sum_iU_i\Big)^{p+1}-\Big\|\nabla\sum_iU_i\Big\|_2^2=2p\msC_0\mci+o(\mci).
\end{aligned}
\]
Thus $E\bigl({\textstyle\sum_i U_i}\bigr)=3E(U)-\msC_0\mci+o(\mci)$. By \eqref{int-dual-bound} and \eqref{ent-pointwise-bound}, Taylor's formula yields $E(u)-E\bigl({\textstyle\sum_i U_i}\bigr)=O(\zeta_n(\mci)^2)=o(\mci)$.
Moreover, \eqref{sp-approx-orth} with $P=U_i$ implies $(U_i,\psi)_{\dot H^1}=o(\mci)$. Using \eqref{ent-quasistatic-amplitude} and $\sum_i\mci_i=2\mci$, we find
\[
\|\nabla u\|_2^2=\Big\|\nabla\sum_iU_i\Big\|_2^2+2\msS_0\sum_i b_i+o(\mci)
=3\msS_0-n\msC_0\mci+o(\mci).
\]
The same expansion holds for $\|u\|_{p+1}^{p+1}$ by \eqref{eq:energy-functional}.

In \textup{(i)}, $z_i\to p_i$, \eqref{eq:main-scale} and \eqref{eq:balance} imply that $\kappa|\tau|(q_{ij}+q_{il})\to1/2$ for every permutation $(i,j,l)$ of $(1,2,3)$. Hence $\kappa|\tau|q_{ij}\to1/4$ for each $i\ne j$. In \textup{(ii)}, \eqref{eq:background-limit}--\eqref{eq:background-scales} and \eqref{eq:background-widths} imply $\kappa|\tau|q_{0i}\to1$ for $i=1,2$ and $|\tau|q_{12}\to0$. Thus $\kappa|\tau|\mci$ tends to $3/4$ in \textup{(i)} and to $2$ in \textup{(ii)}. This proves the result since $\msC_0/\kappa=p\msS_0/(n+1)$.
\end{proof}

\section{Existence of flows with prescribed concentration parameters}\label{sec:construction}
\subsection{Continuation and compactness on the sphere}\label{con-spherical-compactness}
On the round sphere, write $\mcl=-\Delta_{g_0}+n(n-2)/4$ for the \emph{normalized conformal Laplacian}.
By conformal covariance, the rescaled spherical conformal factor $v=(u/\phi)\circ\pi$ satisfies
\be\label{con-spherical-equation}
\pp_\tau(v^p)=-\mcl v+v^p.
\ee
The spherical bubbles satisfy $\mcl V_{\lambda,z}=V_{\lambda,z}^p$.
For the decomposition in \eqref{sp-nonlinear-orth}, we write
\[
\mcw=\left(\frac W\phi\right)\circ\pi,\qquad v-\mcw=\left(\frac\psi\phi\right)\circ\pi.
\]
By conformal covariance and Sobolev embedding,
\be\label{con-spherical-error}
\|v-\mcw\|_{p+1}\le C(n)\|\psi\|_{\dot H^1}.
\ee
Smooth positive initial data determine a unique short-time solution depending continuously on the data in $C^\infty$ by \cite[Theorem 1.1]{MantegazzaMartinazzi}.
Indeed, in $p v_\tau=v-v^{1-p}\mcl v$ one may smoothly truncate the coefficients outside a compact positive interval containing the initial range in its interior.
When $0<c\le v\le C$, the equation is uniformly parabolic.
The interior Krylov--Safonov estimate bounds the H\"older norm of $v$. The coefficients are then H\"older continuous, so successive interior Schauder estimates bound all derivatives away from the initial time \cite[Corollary 7.41 and Theorem 4.9]{Lieberman}.
Thus a two-sided bound suffices for smooth continuation past a finite endpoint.

Conformal covariance transforms the Newtonian kernel into the Green kernel $c(n)|\omega-\omega'|^{2-n}$ of $\mcl$.
Its positive lower bound implies
\be\label{con-positive-L}
\min_{\Ss^n}v\ge c\int_{\Ss^n}\mcl v=c\,\frac{n(n-2)}4\int_{\Ss^n}v
\qquad\text{if }\mcl v\ge0.
\ee

\begin{lemma}[Bounds on the sphere]\label{con-compactness}
Let $-T<\tau_+\le-1$ and let $v$ be a smooth positive solution of \eqref{con-spherical-equation} on $\Ss^n\times[-T,\tau_+]$ with $v(-T)=\mcw(-T)$.
Suppose that throughout this interval,
\[
\mcw=\sum_{i=1}^k(1+b_i)V_{\lambda_i,z_i},\qquad
|b_i|\le\tfrac12,\qquad \|\mcw(\tau)\|_\infty\le A|\tau|,\qquad
\|\psi(\tau)\|_{\dot H^1}\le\vep_0.
\]
For $\vep_0=\vep_0(n,k)>0$ sufficiently small, there exist $c,C>0$ depending only on $n,k,A$ such that
\be\label{con-spherical-bounds}
c|\tau|^{-p}\le v(\omega,\tau)\le C|\tau|\qquad (\omega\in\Ss^n,\ -T\le\tau\le\tau_+).
\ee
\end{lemma}
\begin{proof}
The positive initial coefficients imply $\mcl v(-T)>0$.
The maximum principle applied to $p(\mcl v)_\tau=\mcl v-\mcl(v^{1-p}\mcl v)$ preserves this sign.
In particular, $pv_\tau\le v$. On each unit interval $[\tau,\tau+1]\subset[-T,\tau_+]$, this implies
\[
v(\tau')\ge e^{-(\tau+1-\tau')/p}v(\tau+1)\qquad\text{for }\tau\le\tau'\le\tau+1.
\]
It follows that
\[
c\,v(\tau+1)\le\int_\tau^{\tau+1}e^{\tau-\tau'}v(\tau')\,\mathrm d\tau'
=\mcl^{-1}\bigl(v(\tau)^p-e^{-1}v(\tau+1)^p\bigr)
\le\mcl^{-1}\bigl(v(\tau)^p\bigr),
\]
where the identity follows by integrating \eqref{con-spherical-equation} with the factor $e^{\tau-\tau'}$.

Set $M=M(\tau)=\|v(\tau)\|_\infty$ and $f=\max\{v(\tau)-\mcw(\tau),0\}$.
Then $f\le M$ and $\|f\|_{p+1}\le C\vep_0$ by \eqref{con-spherical-error}.
We split the Green integral at $|\omega-\omega'|=(\vep_0/M)^{2/(n-2)}$.
Inside the cap we use $f\le M$. On its complement we apply H\"older's inequality with exponents $p+1$ and $(p+1)/p$.
Since $(n-2)(p+1)=2n$, we obtain
\[
\|\mcl^{-1}(f^p)\|_\infty
\le CM^p\left(\frac{\vep_0}{M}\right)^{\frac{4}{n-2}}
+C\vep_0^p\frac{M}{\vep_0}
\le C\vep_0^{p-1}M.
\]
Since $v^p\le C(\mcw^p+f^p)$ and $\mcw^p\le C(n,k)\mcl\mcw$ at time $\tau$,
\[
M(\tau+1)\le C\|\mcw(\tau)\|_\infty+C\vep_0^{p-1}M(\tau)
\le CA|\tau|+\tfrac14 M(\tau).
\]
Let $M_*=\sup_{-T\le\tau\le\tau_+}M(\tau)/|\tau|$.
For $\tau\le-T+1$, we have $M(\tau)\le e^{1/p}AT\le2e^{1/p}A|\tau|$.
For later times the estimate on $[\tau-1,\tau]$ yields $M(\tau)/|\tau|\le2CA+M_*/2$.
Hence $M_*\le C A$.
Finally, $\|v\|_{p+1}\ge\tfrac12\msS_0^{1/(p+1)}-C\vep_0\ge c>0$ by \eqref{con-spherical-error}, and \eqref{con-positive-L} yields
\[
\min_{\Ss^n}v(\cdot,\tau)\ge c\int_{\Ss^n}v\ge cM(\tau)^{-p}\int_{\Ss^n}v^{p+1}\ge c|\tau|^{-p}.\qedhere
\]
\end{proof}

\subsection{Shooting and passage to the limit}\label{con-construction-cases}

\begin{proof}[Proof of Theorem \ref{thm:existence}]
Set $s=\log|\tau|$. We label the concentrating bubbles by $1,\ldots,m$ and, in \textup{(ii)}, the background bubble by $0$.
With the notation of Section \ref{sec:separated-cases}, we have
\[
(m,a)=
\begin{cases}
(k,1/(n-2))&\text{in \textup{(i)}},\\
(k-1,2/(n-2))&\text{in \textup{(ii)}},
\end{cases}
\qquad
\begin{aligned}
w_i&=\frac{n-2}{2}\log\bigl(|\tau|^a\lambda_i\bigr),\\
w_{*,i}&=\frac{n-2}{2}\log L_i
\end{aligned}
\quad(1\le i\le m).
\]
In \textup{(i)} we take $X=\bm w$, $F=\Phi$ and the Euclidean metric $G$.
In \textup{(ii)} we take $X=(\bm\Theta_0,\bm w)$, $F=\Psi$ and the product metric $G$ of Proposition \ref{con-bg-saddle}.
By Propositions \ref{con-scale-spectrum} and \ref{con-bg-saddle}, the prescribed data determine a critical point $X_*$ of $F$, namely $\bm w_*$ in \textup{(i)} and $((\lambda_*,z_*),\bm w_*)$ in \textup{(ii)}.
In $G$-normal coordinates at $X_*$, denote the coordinate vector of $X$ by $\bm\Xi$ and the Hessian of $F$ at $X_*$ by $\msA$.

\medskip\noindent\textbf{Step 1. Initial data and finite-interval estimates.}
Let $\mce_+$ be the sum of the positive eigenspaces of $\msA$.
We denote the orthogonal projections onto $\mce_+$ and $\mce_+^\perp$ by $\msP_+$ and $\msP_\perp=\Id-\msP_+$, respectively.
Let $\chi_*>0$ be the smallest positive eigenvalue of $\msA$. It exists by Proposition \ref{con-scale-spectrum} in \textup{(i)} and equals $1$ by Proposition \ref{con-bg-saddle} in \textup{(ii)}.
Choose
\be\label{con-bg-exponents}
0<\delta<\min\{1,a\},\qquad
0<\nu<\min\{\chi_*,\delta\}.
\ee
Take $T>T_0>1$, with $T_0$ to be fixed independently of $T$.
For $\tau\in[-T,-T_0]$, set $\mathfrak{x}=|\tau|^\nu\bm\Xi$ and $\mathfrak y_i=|\tau|\hb_i$, where $\hb_i$ is the corrected amplitude in \eqref{ent-corrected-amplitude-definition}.
Write $\mathfrak y=(\mathfrak y_i)_i\in\R^k$, with indices $i=1,\ldots,k$ in \textup{(i)} and $i=0,\ldots,m$ in \textup{(ii)}.

To see which initial parameters must be chosen by shooting, note that $s$ decreases as $\tau$ increases from $-T$ to $-T_0$.
Since $|\tau|\pp_\tau=-\pp_s$, the weight $|\tau|^\nu$ shifts the linear operator in \eqref{con-pure-weighted} from $\msA$ to $\msA-\nu\Id$.
By \eqref{con-bg-exponents},
\[
\msA-\nu\Id\ge(\chi_*-\nu)\Id>0\quad\text{on }\mce_+,\qquad
\msA-\nu\Id\le-\nu\Id<0\quad\text{on }\mce_+^\perp.
\]
In particular, the weight shifts the zero eigenvalue, when present, to $-\nu$.
We therefore vary only the components in $\mce_+$ together with the corrected amplitudes and set the $\mce_+^\perp$ component to zero initially.

For $\bm d$ in the product of closed unit balls $\mck=\overline B_{\mce_+}(0,1)\times\overline B_{\R^k}(0,1)$, we prescribe
\be\label{con-bg-initial-data}
\begin{gathered}
(\msP_+\mathfrak{x}(-T),\mathfrak{y}(-T))=\bm d,\qquad \msP_\perp\mathfrak{x}(-T)=0,\\
z_i(-T)=p_i\quad\text{for }i=1,\ldots,m,\qquad \psi(-T)=0.
\end{gathered}
\ee
The vector $\bm\Xi(-T)=T^{-\nu}\mathfrak x(-T)$ determines the initial scales and, in \textup{(ii)}, the background center.
Since the $p_i$ are distinct and the background scale in \textup{(ii)} stays bounded above and away from zero, \eqref{eq:pair-interaction-definition} implies $\mci_i(-T)=O(T^{-1})$ uniformly in $\bm d\in\mck$. By \eqref{ent-corrected-amplitude-definition},
\[
b_i(-T)=T^{-1}\mathfrak y_i(-T)-\frac{p\msC_0}{(p-1)\msS_0}\mci_i(-T)=O(T^{-1}).
\]
Thus for large $T_0$, $u(-T)=\sum_i(1+b_i)U_i$ has positive coefficients and depends smoothly on $\bm d$.
Section \ref{con-spherical-compactness} and Proposition \ref{sp-coordinates} yield a local solution with continuously labeled parameters.

Fix $0<R_0<\min_{1\le i<j\le m}|p_i-p_j|/10$ and consider the region
\be\label{con-pure-tube}
\max\{|\msP_+\mathfrak{x}|,|\mathfrak y|\}\le2,\qquad |\msP_\perp\mathfrak{x}|\le1,\qquad
\max_{1\le i\le m}|z_i-p_i|\le R_0,\qquad \|\psi\|_{\dot H^1}\le\vep.
\ee
The initial data satisfy all four inequalities strictly for every $\vep>0$. The following estimates on this region are uniform in $T$ and $\bm d\in\mck$.
As long as \eqref{con-pure-tube} holds, $\lambda_i\simeq|\tau|^{-a}$ for $i=1,\ldots,m$ and $|z_i-z_j|\ge8R_0$ for distinct concentrating bubbles.
Since $X$ stays in a compact neighborhood of $X_*$, the denominators in \eqref{eq:pair-interaction-definition} are bounded above and away from zero, also for pairs involving the background.
Hence $q_{ij}\simeq|\tau|^{-1}$ in \textup{(i)}, while in \textup{(ii)} we have $q_{0i}\simeq|\tau|^{-1}$ and $q_{ij}=O(|\tau|^{-2})$ for distinct $i,j\ge1$.
Thus $\mci\simeq|\tau|^{-1}$ in both cases.
By \eqref{ent-corrected-amplitude-definition}, $|\mathfrak y|\le2$ implies $|\bm b|\le\msA_b\mci$ with $\msA_b$ independent of $T$.
Choose $0<\vep\le\min\{\vep_0,\vep_*/2\}$ as in Lemma \ref{con-compactness} and \eqref{ent-smallness}.
Increase $T_0$ so that $(1+\msA_b)\mci\le\vep_*/2$.
Then \eqref{ent-smallness} holds, and $\psi(-T)=0$ allows us to apply Proposition \ref{ent-refined-modulation}\textup{(b)}.
By \eqref{ent-pointwise-bound},
\be\label{con-pure-error}
\|\psi\|_{\dot H^1}\le C\zeta_n(|\tau|^{-1})<\frac{\vep}{2},\qquad \mcv\le\frac{C}{|\tau|}.
\ee

By \eqref{eq:parameter-gradient}, both \eqref{loc-rescaled-system} and the local estimate \eqref{eq:local-center-speed} apply on this finite interval.
Integrating $|z_i'|\le Ce^{-(a+\delta)s}$ from $s$ to $\log T$ and using $z_i(-T)=p_i$, we obtain
\be\label{con-pure-centers}
|z_i-p_i|\le C|\tau|^{-a-\delta}<\frac{R_0}{2}\quad\text{for }i=1,\ldots,m.
\ee

\medskip\noindent\textbf{Step 2. Spectral directions and continuation.}
By \eqref{loc-compact-comparison} and \eqref{con-pure-centers}, the first equation of \eqref{loc-rescaled-system} reduces to $X_s=-\grad_G F(X)+O_G(e^{-\delta s})$.
Taylor expansion in normal coordinates yields
\[
\pp_s\bm\Xi=-\msA\bm\Xi+O(|\bm\Xi|^2+e^{-\delta s}).
\]
Since $|\tau|\partial_\tau=-\partial_s$,
\be\label{con-pure-weighted}
|\tau|\dot{\mathfrak{x}}=(\msA-\nu\Id)\mathfrak{x}+O(|\tau|^{-\nu}+|\tau|^{\nu-\delta}).
\ee
On $|\msP_+\mathfrak x|=1$, taking the inner product with $\msP_+\mathfrak x$ yields $|\tau|\dot{\mathfrak x}\cdot\msP_+\mathfrak x\ge(\chi_*-\nu)/2$.
On $|\msP_\perp\mathfrak x|=1$, the nonpositivity of $\msA$ on $\mce_+^\perp$ implies
\[
\frac{|\tau|}{2}\frac{\mathrm d}{\mathrm d\tau}|\msP_\perp\mathfrak x|^2
=|\tau|\dot{\mathfrak x}\cdot\msP_\perp\mathfrak x\le-\frac{\nu}{2}.
\]
Since $\msP_\perp\mathfrak x(-T)=0$, the squared norm would have a nonnegative left derivative at the first time it reached one. Thus $|\msP_\perp\mathfrak x|<1$.
This also controls the kernel when $m=2$, namely the direction varying $L_1/L_2$ in \textup{(i)} and the tangent to the critical curve over \eqref{eq:background-geodesic} in \textup{(ii)}.

For the amplitudes, \eqref{con-corrected-amplitudes} becomes
\be\label{con-pure-amplitude-shooting}
\dot{\mathfrak y}=\left(\frac{p-1}{p}-\frac{1}{|\tau|}\right)\mathfrak y+O(|\tau|^{-\delta}).
\ee
Thus, $\mathfrak y\cdot\dot{\mathfrak y}\ge(p-1)/(2p)$ on $|\mathfrak y|=1$ for all sufficiently large $T_0$.

For $1\le i\le m$, we have by \eqref{sph-stereographic}--\eqref{sph-profile-identity}
\[
\|V_{\lambda_i,z_i}\|_\infty=\msK_n(\mct_i+|\bm Y_i|)^{\frac{n-2}2}
\le C\lambda_i^{-\frac{n-2}2}\le C|\tau|.
\]
In \textup{(ii)}, $\|V_{\lambda_0,z_0}\|_\infty\le C$.
Since $|\bm b|\le\msA_b\mci\le1/2$, the bounds \eqref{con-spherical-bounds} hold throughout \eqref{con-pure-tube} by Lemma \ref{con-compactness}.
For fixed $T$, \eqref{con-spherical-bounds} and Section \ref{con-spherical-compactness} allow us to extend the spherical solution smoothly past any finite right endpoint while \eqref{con-pure-tube} holds.
On the interval of existence, \eqref{con-pure-error} implies
\[
\int_{-T}^{\tau}\mcv(\tau')\,\mathrm d\tau'
\le C\log\frac{T}{|\tau|}\le C\log\frac{T}{T_0}.
\]
Hence $b_i$ and $\log\lambda_i$ have finite limits as $\tau$ approaches that endpoint from below. The scales therefore have positive finite limits, so the same integral estimate ensures convergence of the centers.
Proposition \ref{sp-coordinates} then extends the decomposition with the same labels.

\medskip\noindent\textbf{Step 3. Choice of initial data and passage to the limit.}
The radius $2$ in \eqref{con-pure-tube} allows us to continue the solution past its first contact with $\partial\mck$.
Indeed, while $(\msP_+\mathfrak x,\mathfrak y)\in\mck$, the first quantity in \eqref{con-pure-tube} is at most $1$, and the other three inequalities are strict by the estimate on $|\msP_\perp\mathfrak x|$, \eqref{con-pure-centers} and \eqref{con-pure-error}.
Thus each solution either reaches $-T_0$ or continues past its first contact with $\partial\mck$.

We follow the shooting argument of C\^ote, Martel, and Merle \cite[Lemma 6]{CMM11} and Kim and Merle \cite[Lemma 9.7]{KM2026}.
Write $Y_{\bm d}=(\msP_+\mathfrak x,\mathfrak y)$.
Suppose that for every $\bm d\in\mck$ the first contact time $\tau_{\bm d}$ with $\partial\mck$ is less than $-T_0$.
Each component norm equal to one at contact has positive derivative by \eqref{con-pure-weighted} and \eqref{con-pure-amplitude-shooting}.
Thus $Y_{\bm d}(\tau)\notin\mck$ for every $\tau\in(\tau_{\bm d},-T_0)$ sufficiently close to $\tau_{\bm d}$, even if both norms reach one at the same time.
Fix any such $\tau$. Finitely many local parameter charts cover $[-T,\tau]$, and local uniqueness preserves the labels on their overlaps.
By continuous dependence in Section \ref{con-spherical-compactness} and Proposition \ref{sp-coordinates}, $Y_{\bm d'}(\tau)\notin\mck$ for all $\bm d'\in\mck$ sufficiently close to $\bm d$. Hence $\tau_{\bm d'}<\tau$.

Conversely, for any $-T\le\tau<\tau_{\bm d}$, the trajectory $Y_{\bm d}$ stays a positive distance from $\partial\mck$ on $[-T,\tau]$.
Nearby trajectories remain in the interior throughout this interval, so $\tau_{\bm d'}>\tau$.
If $\tau_{\bm d}=-T$, the lower estimate $\tau_{\bm d'}\ge-T$ is automatic.
These estimates hold for $\tau$ arbitrarily close to $\tau_{\bm d}$. Therefore,
\[
\tau_{\bm d'}\to\tau_{\bm d}\qquad\text{as }\bm d'\to\bm d\text{ in }\mck.
\]

It follows that $\bm d\mapsto Y_{\bm d}(\tau_{\bm d})$ is a continuous map from $\mck$ to $\partial\mck$.
For $\bm d\in\partial\mck$, \eqref{con-bg-initial-data} implies
\[
\tau_{\bm d}=-T,\qquad Y_{\bm d}(\tau_{\bm d})=Y_{\bm d}(-T)=\bm d.
\]
Thus this map is a retraction of $\mck$ onto $\partial\mck$.
This contradicts Brouwer's no-retraction theorem since the product of closed balls is homeomorphic to a closed ball.
For some $\bm d$, therefore, \eqref{con-pure-tube} holds and $Y_{\bm d}\in\mck$ throughout $[-T,-T_0]$.

Let $B_*(\tau)$ denote the prescribed bubble sum in \eqref{eq:fixed-resolution} or \eqref{eq:background-resolution}.
The bound $|\bm\Xi|\le C|\tau|^{-\nu}$ controls the logarithmic scale errors and, in \textup{(ii)}, the background parameters.
By \eqref{con-pure-centers}, $|z_i-p_i|/\lambda_i\le C|\tau|^{-\delta}$ for $i\ge1$.
Hence \eqref{ent-pointwise-bound} and \eqref{dyn-bubble-lipschitz} imply, uniformly in $T$,
\[
\|u(\tau)-B_*(\tau)\|_{\dot H^1}\le C\bigl(\zeta_n(|\tau|^{-1})+|\tau|^{-\delta}+|\tau|^{-\nu}\bigr)
\le C|\tau|^{-\nu},\qquad -T\le\tau\le-T_0.
\]

Take a sequence $T_j\to\infty$ as $j\to\infty$ and let $v_j$ be the spherical lifts of the corresponding solutions.
For each $R>T_0$, \eqref{con-spherical-bounds} bounds $v_j$ above and away from zero on $[-R-1,-T_0]$ for large $j$.
The interior estimates in Section \ref{con-spherical-compactness} bound all derivatives on $[-R,-T_0]$.
Passing to a diagonal subsequence, we obtain a positive solution $v$ on $(-\infty,-T_0]$ such that $v_j\to v$ smoothly on compact time intervals as $j\to\infty$.
By conformal covariance, $u=\phi(v\circ\pi^{-1})$ satisfies \textup{(H1)} and \textup{(H2)}.
For each fixed $\tau\le-T_0$, \eqref{eq:stereographic-isometry} applied to $v_j-v$ yields
\[
\phi\bigl(v_j(\cdot,\tau)\circ\pi^{-1}\bigr)\to u(\cdot,\tau)
\quad\text{strongly in }\dot H^1\quad\text{as }j\to\infty.
\]
Thus $\|u(\tau)-B_*(\tau)\|_{\dot H^1}\le C|\tau|^{-\nu}$.
Since $\|B_*(\tau)\|_{\dot H^1}\le k\|U\|_{\dot H^1}$, Sobolev embedding implies \textup{(H3)}.

The total interaction of $B_*(\tau)$ is $O(|\tau|^{-1})$ as $\tau\to-\infty$.
For all sufficiently negative $\tau$, applying \eqref{eq:general-projection-estimate} and \eqref{sp-coordinate-distance} with these reference bubbles yields, for both choices of parameters,
\[
\left|\log\frac{\lambda_i}{L_i|\tau|^{-a}}\right|+|\tau|^a|z_i-p_i|\le C|\tau|^{-\nu}
\quad (1\le i\le m).
\]
In \textup{(ii)}, $|\lambda_0-\lambda_*|+|z_0-z_*|\le C|\tau|^{-\nu}$.
By \eqref{eq:pair-inner-product}, $\|\nabla B_*(\tau)\|_2^2\to k\msS_0$ as $\tau\to-\infty$.
Hence the bubble count is $k\ge2$ and the flow is of Type II by Theorems \ref{thm:resolution-main} and \ref{thm:type-I-main}.
By \eqref{sph-stereographic}--\eqref{sph-profile-identity}, as $\tau\to-\infty$ the centers of the concentrating spherical bubbles converge to the distinct points $\pi^{-1}(p_i)$, and their peak heights tend to infinity.
This proves \eqref{eq:SC}, with $\msK_\sharp>\max\{\msK_n,\|V_{\lambda_*,z_*}\|_\infty\}$ in part \textup{(ii)}.
\end{proof}

\appendix

\section{Concentration points and leading scale coefficients}\label{sec:classification-appendix}

\begin{corollary}[Two concentration points]\label{geo-two-points}
Let $p_1,p_2\in\R^n$ be distinct.
In Theorem \ref{thm:separated-main}\textup{(i)} with $k=2$, \eqref{eq:two-product} determines the product $L_1L_2$.
The limiting hyperbolic midpoint of the two bubble parameters in Lemma \ref{lem:two-profile-separation} has coordinates
\[
\lambda_c=\frac{|p_1-p_2|\sqrt{L_1L_2}}{L_1+L_2},\qquad
z_c=\frac{L_2p_1+L_1p_2}{L_1+L_2}.
\]
After the change of coordinates $x\mapsto(x-z_c)/\lambda_c$, the limiting spherical centers are antipodal and both spherical scales are asymptotic to $(2\kappa|\tau|)^{-1/(n-2)}$ as $\tau\to-\infty$.

In part \textup{(ii)} with $m=2$, a third bubble remains at finite scale.
The normalized points $\hP_i=\pi^{-1}((p_i-z_*)/\lambda_*)$, $i=1,2$, are antipodal.
In the original chart, the coefficients of the two concentrating scales in \eqref{eq:background-scales} are
\[
L_1=|p_1-p_2|\kappa^{-\frac{2}{n-2}}e^{-\sigma_*},\qquad
L_2=|p_1-p_2|\kappa^{-\frac{2}{n-2}}e^{\sigma_*},
\]
where $\sigma_*$ is the coordinate of $(\lambda_*,z_*)$ on the geodesic \eqref{eq:background-geodesic}.
\end{corollary}
\begin{proof}
Under $x\mapsto(x-z)/\lambda$ with $\lambda>0$, the new bubble parameters are $(\lambda_i/\lambda,(z_i-z)/\lambda)$.
For each concentrating bubble in \textup{(i)}, \eqref{sph-stereographic} and $2\mct_i\Lambda_i=1+\Lambda_i^2\to1$ as $\tau\to-\infty$ in this chart yield
\be\label{geo-transformed-spherical-scale}
\Lambda_i(\tau)=\frac{\lambda L_i}{\lambda^2+|p_i-z|^2}\,|\tau|^{-\frac1{n-2}}(1+o(1))\quad\text{as }\tau\to-\infty.
\ee
By Lemma \ref{lem:two-profile-separation}, the limiting midpoint normalizes the two points to an antipodal pair, so it solves \eqref{eq:background-balance} and lies on \eqref{eq:background-geodesic}.
At its coordinate $\sigma_c$, the two coefficients in \eqref{geo-transformed-spherical-scale} are $L_1e^{\sigma_c}/|p_1-p_2|$ and $L_2e^{-\sigma_c}/|p_1-p_2|$ by \eqref{eq:geodesic-denominators}.
The same lemma asserts $\Lambda_1/\Lambda_2\to1$ as $\tau\to-\infty$.
Hence $e^{2\sigma_c}=L_2/L_1$, which determines the stated midpoint, and the common coefficient is $\sqrt{L_1L_2}/|p_1-p_2|=(2\kappa)^{-1/(n-2)}$ by \eqref{eq:two-product}.

In \textup{(ii)}, antipodality is exactly \eqref{eq:background-balance}, and substituting \eqref{eq:geodesic-denominators} into \eqref{eq:background-widths} proves the two formulas.
\end{proof}

For $m\ge3$ distinct points $p_1,\ldots,p_m$ in a fixed chart, denote the coefficients in Theorem \ref{thm:separated-main}\textup{(i)} and \textup{(ii)} by $L_i^{(1)}$ and $L_i^{(2)}$, respectively.
Let $(\lambda_*,z_*)$ be the unique solution of \eqref{eq:background-balance} and set
\[
\hx=\frac{x-z_*}{\lambda_*},\qquad \hP_i=\pi^{-1}\left(\frac{p_i-z_*}{\lambda_*}\right),\qquad
d_{ij}=|p_i-p_j|,\qquad \widehat d_{ij}=|\hP_i-\hP_j|.
\]
By \eqref{eq:background-widths}, \eqref{eq:background-balance} and \eqref{sph-stereographic},
\be\label{geo-centered-chords}
\sum_{i=1}^m\hP_i=0,\qquad \widehat d_{ij}^2=\frac{4\kappa^{-\frac4{n-2}}d_{ij}^2}{L_i^{(2)}L_j^{(2)}}\quad(i\ne j).
\ee
Substituting \eqref{eq:background-widths} into \eqref{eq:background-balance}, we also have
\be\label{geo-normal-params}
z_*=\frac{\sum_i p_i/L_i^{(2)}}{\sum_i 1/L_i^{(2)}},\qquad
\lambda_*=\frac{m\kappa^{\frac2{n-2}}}{2\sum_i 1/L_i^{(2)}}.
\ee

\begin{corollary}[Comparison of the leading scale coefficients]\label{geo-many-points}
For $m\ge3$, the ratios $L_i^{(1)}/L_i^{(2)}$ are all equal if and only if $\sum_{j\ne i}\widehat d_{ij}^{2-n}$ is independent of $i$.
For every configuration,
\be\label{geo-scale-geometric-mean}
\left(\prod_{i=1}^m\frac{L_i^{(1)}}{L_i^{(2)}}\right)^{\frac1m}
\le \frac12\sqrt{\frac{2m}{m-1}}
\left(\frac{\kappa}{2(m-1)}\right)^{\frac1{n-2}}.
\ee
Equality holds precisely when $\hP_1,\ldots,\hP_m$ are the vertices of a regular $(m-1)$-simplex.
It is attained for $m=3,\ldots,n+2$.
\end{corollary}
\begin{proof}
Write $\beta_i=L_i^{(1)}/L_i^{(2)}$.
Using \eqref{geo-centered-chords} in the balance equations \eqref{eq:balance}, we find
\be\label{geo-ratio-balance}
\sum_{j\ne i}(\beta_i\beta_j)^{\frac{n-2}{2}}\widehat d_{ij}^{2-n}=\frac{\kappa}{2^{n-1}}
\quad\text{for }i=1,\ldots,m.
\ee
A positive constant solution exists if and only if $\sum_{j\ne i}\widehat d_{ij}^{2-n}$ is independent of $i$.
Uniqueness in Theorem \ref{thm:separated-main}\textup{(i)} proves the equivalence.

The arithmetic mean of $(\beta_i\beta_j)^{(n-2)/2}\widehat d_{ij}^{2-n}$ over unordered pairs equals $\kappa/[2^{n-1}(m-1)]$ by \eqref{geo-ratio-balance}.
Since each vertex occurs in $m-1$ pairs, the arithmetic--geometric mean inequality yields
\[
\left(\prod_i \beta_i\right)^{\frac1m}
\le \frac12\left(\frac{\kappa}{2(m-1)}\right)^{\frac1{n-2}}
\left(\prod_{i<j}\widehat d_{ij}\right)^{\frac{2}{m(m-1)}}.
\]
By \eqref{geo-centered-chords}, $\sum_{j\ne i}\widehat d_{ij}^2=2m$ for each $i$, so the mean squared chord length is $2m/(m-1)$.
Applying the same inequality to the squared lengths proves \eqref{geo-scale-geometric-mean}.
Equality requires all chords to have the same length, and then the first assertion ensures equality in both steps.
Such a simplex spans an $(m-1)$-dimensional space.
For $m\le n+2$, embed $\mone^\perp\subset\R^m$ isometrically in $\R^{n+1}$ and take the vertices $\sqrt{m/(m-1)}(e_i-\mone/m)$, where $\mone=(1,\ldots,1)$ and $e_i$ are the standard basis vectors.
Stereographic projection from any other point realizes this configuration.
\end{proof}

For three or four points, each vertex has the same multiset of incident chord lengths, as verified below.
In this situation Corollary \ref{geo-many-points} implies proportionality.
Multiplying \eqref{geo-centered-chords} over $j\ne i$ and using $\prod_{j\ne i}(L_i^{(2)}L_j^{(2)})=(L_i^{(2)})^{m-2}\prod_jL_j^{(2)}$, we obtain
\[
L_i^{(1)}\propto L_i^{(2)}\propto
\left(\prod_{j\ne i} d_{ij}\right)^{\frac{2}{m-2}},
\]
with constants independent of $i$.

\begin{corollary}[Three concentration points]\label{geo-three-points}
For $m=3$, set $d_1=d_{23}$, $d_2=d_{13}$ and $d_3=d_{12}$. Then
\be\label{geo-pure-triple-scales}
L_i^{(1)}=(4\kappa)^{-\frac1{n-2}}\frac{d_1d_2d_3}{d_i^2},\qquad
L_i^{(2)}=\frac{2\kappa^{-\frac2{n-2}}}{\sqrt3}\frac{d_1d_2d_3}{d_i^2},
\qquad i=1,2,3,
\ee
\be\label{geo-three-background-formula}
z_*=\frac{\sum_{i=1}^3d_i^2p_i}{\sum_{i=1}^3d_i^2},\qquad
\lambda_*=\frac{\sqrt3\,d_1d_2d_3}{\sum_{i=1}^3d_i^2}.
\ee
The points $\hP_1,\hP_2,\hP_3$ form an equilateral triangle on a great circle, even when the $p_i$ are collinear.
\end{corollary}
\begin{proof}
Since $\hP_1+\hP_2+\hP_3=0$, the three unit vectors lie in a plane and $\hP_i\cdot\hP_j=-1/2$ for $i\ne j$.
Thus $\widehat d_{ij}^2=3$ for $i\ne j$, and both coefficient vectors are proportional to $(d_1d_2d_3/d_i^2)_{i=1}^3$.
Since $(d_1d_2d_3)^2/(d_i^2d_j^2)=d_{ij}^2$ for $i\ne j$, one equation in \eqref{eq:balance} and one in \eqref{geo-centered-chords} determine the two constants in \eqref{geo-pure-triple-scales}.
Substitution into \eqref{geo-normal-params} yields \eqref{geo-three-background-formula}.
\end{proof}

For $k=3$, the leading data in each alternative of Theorem \ref{thm:separated-main} are unique up to a fixed conformal change of coordinates.
In \textup{(i)}, take the auxiliary parameters $(\lambda_*,z_*)$ determined by the three points in \eqref{geo-three-background-formula}. In \textup{(ii)}, take the limiting background parameters of the flow in \eqref{eq:background-limit}.
As in \eqref{geo-transformed-spherical-scale}, we write $\Lambda_i$ for the spherical scale in the new coordinates $\hx=(x-z_*)/\lambda_*$ and keep $\lambda_i$ for the scale in the original chart. By \eqref{sph-stereographic}, for each concentrating bubble,
\[
\Lambda_i=\frac{\lambda_*\lambda_i}{\lambda_*^2+|p_i-z_*|^2}(1+o(1))=
\begin{cases}
\displaystyle\frac{\sqrt3}{2}(4\kappa|\tau|)^{-\frac1{n-2}}(1+o(1)) &\text{in \textup{(i)}},\\[3pt]
\displaystyle(\kappa|\tau|)^{-\frac2{n-2}}(1+o(1)) &\text{in \textup{(ii)}}.
\end{cases}
\]
Here we used \eqref{eq:background-widths} in both cases and the ratio $L_i^{(1)}/L_i^{(2)}$ in \eqref{geo-pure-triple-scales} in \textup{(i)}.
By Corollaries \ref{geo-three-points} and \ref{geo-two-points}, the normalized points form an equilateral triangle on a great circle in \textup{(i)} and an antipodal pair in \textup{(ii)}, where the limiting background is constant. In each case a rotation carries any such configuration to any other.

\begin{corollary}[Four concentration points]\label{geo-four-points}
For $m=4$, set
\[
\Pi_i=\frac{\prod_{j\ne i}d_{ij}}{\sqrt{\prod_{j<k}d_{jk}}}\quad\text{for }i=1,\ldots,4.
\]
The leading coefficients are $L_i^{(1)}=\msc_1\Pi_i$ and $L_i^{(2)}=\kappa^{-2/(n-2)}\msc_2\Pi_i$, where $\msc_1,\msc_2>0$ satisfy
\[
\begin{aligned}
\msc_1^{2-n}&=2\kappa\left((d_{12}d_{34})^{-\frac{n-2}{2}}+(d_{13}d_{24})^{-\frac{n-2}{2}}+(d_{14}d_{23})^{-\frac{n-2}{2}}\right),\\
2\msc_2^2&=d_{12}d_{34}+d_{13}d_{24}+d_{14}d_{23}.
\end{aligned}
\]
The limiting center and scale of the background bubble are
\[
z_*=\frac{\sum_{i=1}^4 \Pi_i^{-1}p_i}{\sum_{i=1}^4 \Pi_i^{-1}},\qquad
\lambda_*=\frac{2\msc_2}{\sum_{i=1}^4 \Pi_i^{-1}}.
\]
For each partition of $\{1,2,3,4\}$ into pairs $\{i,j\}$ and $\{k,l\}$, the normalized points satisfy
\be\label{geo-opposite-chords}
\widehat d_{ij}^2=\widehat d_{kl}^2=\frac{4d_{ij}d_{kl}}{\msc_2^2}.
\ee
The normalized points form a regular tetrahedron precisely when the three products $d_{12}d_{34}$, $d_{13}d_{24}$, and $d_{14}d_{23}$ are equal.
If one product is the sum of the other two, the normalized points form a rectangle on a great circle.
These formulas also hold when the original points are collinear or concyclic.
In the coordinates $\hx$, all four spherical scales in \textup{(i)} are asymptotic to $(\msc_1/\msc_2)|\tau|^{-1/(n-2)}$ as $\tau\to-\infty$.
\end{corollary}
\begin{proof}
Taking norms in $\hP_i+\hP_j=-(\hP_k+\hP_l)$ shows that opposite chords have equal lengths.
Each vertex therefore has the same three incident lengths, so both coefficient vectors are proportional to $(\Pi_i)$.
For complementary pairs $d_{ij}^2/(\Pi_i\Pi_j)=d_{ij}d_{kl}$.
Inserting this identity into \eqref{eq:balance} for $i=1$ determines $\msc_1$, and \eqref{geo-centered-chords} yields \eqref{geo-opposite-chords}.
Summing the latter over $j\ne i$ and using $\sum_{j\ne i}\widehat d_{ij}^2=8$ determines $\msc_2$.
The six chord lengths in \eqref{geo-opposite-chords} are equal precisely when the three products are equal.
If, for instance, $d_{12}d_{34}=d_{13}d_{24}+d_{14}d_{23}$, then $\widehat d_{12}=\widehat d_{34}=2$.
The four vertices are the endpoints of two diameters of the same great circle and hence form a rectangle.

Substituting $L_i^{(2)}=\kappa^{-2/(n-2)}\msc_2\Pi_i$ into \eqref{geo-normal-params} yields the formulas for $z_*$ and $\lambda_*$.
In the coordinates $\hx$, the leading coefficient of each spherical scale in part \textup{(i)} is $\lambda_*L_i^{(1)}/(\lambda_*^2+|p_i-z_*|^2)=\msc_1/\msc_2$ by \eqref{geo-transformed-spherical-scale}.
\end{proof}

For a regular $m$-gon on a great circle, the chord lengths from any vertex are the same up to permutation, so the ratios $L_i^{(1)}/L_i^{(2)}$ are equal for every $m\ge3$.
For $m=5$, these ratios can already differ.
On a great $2$-sphere in $\Ss^n$, take the two poles and the vertices of an equilateral triangle on the equator.
These five unit vectors sum to zero and hence satisfy the normalization in \eqref{geo-centered-chords}.
The difference between $\sum_{j\ne i}\widehat d_{ij}^{2-n}$ at a pole and at an equatorial vertex is
\[
4^{-\frac{n-2}{2}}+2^{-\frac{n-2}{2}}-2\cdot3^{-\frac{n-2}{2}}>0
\]
by strict convexity of $x\mapsto x^{-(n-2)/2}$ on $(0,\infty)$.

\bigskip \noindent \textbf{Acknowledgements.}
H. Chen and S. Kim were supported by the Basic Science Research Program through the National Research Foundation of Korea (NRF) funded by the Ministry of Science and ICT (RS2025-00558417).
S. Kim was also supported by the Samsung Science and Technology Foundation under Project Number SSTF-BA2601-01.

\medskip\noindent\textbf{Disclosure of AI assistance.}
The authors formulated the research topics and objectives, then used AI tools to perform several computations, identify relevant references, and help draft and revise the exposition. They retain full responsibility for the accuracy and integrity of all mathematical content.

\end{document}